\documentclass[10pt, leqno]{article}
\usepackage{amsmath,amsfonts,amsthm,amscd,amssymb}
\numberwithin{equation}{section}
\theoremstyle{plain}
\newtheorem{theo}{Theorem}[section]
\newtheorem{prop}[theo]{Proposition}
\newtheorem{coro}[theo]{Corollary}
\newtheorem{lemm}[theo]{Lemma}
\theoremstyle{definition}
\newtheorem{defi}[theo]{Definition}
\newtheorem{rema}[theo]{Remark}
\newtheorem{theo-defi}[theo]{Theorem-Definition}
\newtheorem{prop-defi}[theo]{Proposition-Definition}
\newtheorem{lemm-defi}[theo]{Lemma-Definition}
\newtheorem{rem-defi}[theo]{Remark-Definition}

\def \al{\alpha}
\def \bet{\beta}
\def \bul{\bullet}
\def \col{\colon}

\def \eps{\epsilon}

\def \kap{\kappa}
\def \Lam{\Lambda}

\def \Lo{\Longrightarrow}
\def \lo{\longrightarrow}
\def \lom{\longmapsto}
\def \mab{\mathbb}

\def \Om{\Omega}
\def \om{\omega}
\def \ol{\overline}
\def \os{\overset}
\def \parno{\par\noindent}

\def \ul{\underline}
\def \us{\underset}

\def \vil{\varinjlim}

\def \vpl{\varprojlim}

\def \wh{\widehat}

\bigskip

\newcommand{\getsfrom}{\ensuremath{
\longleftarrow\kern-.25em\lower.0ex\hbox%
{$\shortmid\,$}}}

\begin{document}

\title{Monodromies and weight filtrations, 
and  simple normal crossing log surfaces with 
torsion canonical sheaves}
\author{Yukiyoshi Nakkajima\date{}\thanks{   \endgraf}}
\maketitle
\begin{abstract}We show some fundamental properties of 
$p$-adic and $l$-adic monodromies and weight 
filtrations on  $p$-adic and $l$-adic log  cohomologies of 
a simple normal crossing log variety over a field of finite characteristic 
and for certain simple normal crossing log surfaces over it.   
We also discuss the case where the base field is the complex number field.
\end{abstract}

$${\rm {\bf Contents}}$$
\parno
\quad \S 1. Introduction.
\smallskip
\parno
Chapter 1. Monodromies and weight filtrations. 
\parno 
\quad \S 2. Normal crossing log schemes.
\parno
\quad \S 3. $p$-adic and $l$-adic weight spectral sequences.
\parno
\quad \S 4. Weight filtrations of the sheaves of log differential forms.
\parno
\quad \S 5. Dualities of log cohomologies of a simple normal crossing log  
variety.
\parno
\quad \S 6. $p$-adic and $l$-adic generalized Clemens-Schmid exact 
sequences.
\parno
\quad \S 7. Geometric genus criterion.
\smallskip
\parno
Chapter 2. Simple normal crossing log surfaces with torsion canonical 
sheaves.
\parno
\quad \S 8. Log $K3$ surfaces.
\parno
\quad \S 9. Log Enriques surfaces.
\parno
\quad \S 10. Log abelian surfaces.
\parno
\quad \S 11. Log hyperelliptic surfaces and log quasi-hyperelliptic surfaces.
\parno
\quad \S 12. Log Hodge-de Rham spectral sequences of degenerate surfaces.
\parno
\quad \S 13. Log Hodge numbers.
\parno
\quad \S 14. Log Betti numbers.
\parno
\quad \S 15. Zeta functions.
\parno
\quad \S 16. Conductors.
\parno
\quad \S 17. The numbers of triple points and  exceptional curves.
\smallskip
\parno
Chapter 3. Over the complex number field.
\parno 
\quad \S 18. Over the complex number field.
\smallskip
\parno
\quad \S 19. Appendix.
\smallskip
\parno
References

\section{Introduction}
It is believed that many natural objects in arithmetic and algebraic 
geometry are motivic and hence they have 
characteristic-free properties (except slight differences). 
In this paper we discuss the properties 
of monodromies and weight filtrations. K.\ Kato has recently proposed that 
the monodromies are motivic and they should be  elements of certain $K_0$-groups
(cf.\ [CoB]).
\par
The main results of this paper are the following four:
\par
1): Under a certain  not so strong 
condition on liftings, the $p$-adic and $l$-adic 
monodromy-weight  conjectures hold (see (3.3) below for the precise 
statement).
\par
2) (Analogues of Kulikov's result [Ku]): 
The depths of the nilpotencies 
of the monodromies on the log crystalline and the log 
etale cohomologies of the simple 
normal crossing log $K3$ surfaces and 
the log abelian surfaces (see \S8 and (10.1) for the definitions) 
over an algebraically closed field of finite characteristic, 
determine the types of them. In fact we prove the coincidences of the 
monodromy filtrations and the weight ones for the log 
$K3$-surfaces, and for the log abelian surfaces of Type II and projective 
ones of Type III. 
We also show that  the coincidences for the log 
Enriques surfaces and for the log (quasi-)hyperelliptic surfaces 
(see \S9 and (11.1) for the definitions). 
\par
3): A generalization of the geometric genus criterion of Kulikov and Morrison 
[Ku], [Morr] for a projective simple normal crossing log variety is obtained
by assuming (resp.\ using) the monodromy-weight conjectures 
(resp.\  theorem) over a perfect 
field of finite characteristic (resp.\  the complex number field).
We need  not suppose that it is the special fiber of a semistable family, 
though it is supposed in [Ku] and [Morr]. 
\par
4): The ``virtual" lower 
semi-continuity of the (log) plurigenera 
of a proper simple normal crossing log variety over a 
field of any characteristic  
is obtained. See (4.6) 4) and (18.7) 2) below for the precise formula
(cf.\ [NN1], [NN2]). 
\par
We explain the more detailed contents of 1), 2), 3), 4).
\par
1): In [NC3] Nakayama has proved  the degenerations at $E_2$ of 
the $l$-adic weight spectral sequences of the proper simple normal 
crossing log varieties over any field. He has reduced the degenerations 
to those of the varieties above over finite fields. He has also shown that the 
coincidences of the monodromy filtrations and the weight ones for the projective 
varieties above over a field are obtained from those over finite fields.
On the other hand Mokrane has shown the degenerations at $E_2$ of 
the $p$-adic weight spectral sequences when the base field is a finite 
field [Mok]. In [Na5] the degenerations at $E_2$ of 
the $p$-adic weight spectral sequences for  any perfect base field of  
characteristic $p$ has been shown. In [G2] Gros has shown 
the coincidence of the the $p$-adic and $l$-adic 
monodromy filtrations and the weight ones 
for a projective simple normal crossing log variety which 
has a projective admissible lifting over a polynomial ring in one variable over 
a complete discrete valuation ring of mixed characteristics. 
In this paper we show the coincidences
of the $p$-adic  and $l$-adic monodromy filtrations and the weight ones
if a simple normal crossing log variety 
has a projective lifting only as a simple normal crossing (not 
necessarily log) scheme over a complete discrete valuation ring of mixed 
characteristics. We do not assume the existence of an admissible lifting. 
The proof uses a theorem of Saito [SaM]. The author hopes that theory of 
log geometry is very useful for solving the monodromy-weight conjectures. 
This philosophy  has been firstly noticed by Fujiwara [Fu].
\par
2): In order to determine the possible 
types of a proper simple normal crossing log abelian surface over a field 
of finite characteristic by the property of the monodromy operator, we  assume 
a weaker assumption (see $(3.0.3;p)$ or
$(3.0.3;l)$ below) than the coincidences of the monodromy filtrations and 
weight ones. In the case for a log $K3$ surface, 
$(3.0.3;p)$ and $(3.0.3;l)$ are automatically correct and in fact, the 
coincidences hold for it.
(Certain degenerate proper algebraic surfaces 
do not satisfy $(3.0.3;p)$ and $(3.0.3;l)$ [Na6].)
Once the types are determined, we can show the coincidences
for a proper log abelian surface of Type II and a projective one of 
Type III without using 1).
(By using 1) we can also prove the coincidences for a projective
log $K3$ surface and a projective log abelian surface.)
We also discuss the monodromies of a simple normal crossing 
log classical Enriques surface and a log (quasi-)hyperelliptic surface.
The monodromy-type theorems for the log $K3$ surfaces and the log abelian 
surfaces over a field of finite characteristic
are  analogues of Kulikov's and Persson's result [Ku], [P]
on such surfaces over the complex number field.
In the case where the log varieties above are projective,
the  monodromy-type theorems  are
obtained easily by the monodromy-weight theorems for them.
However there are cases (non-projective cases) where it is not so.
Our argument is applicable to  varieties over the complex number field. 
We use the weight spectral sequences directly [St1], [SaM], [St2] (without 
using  Clemens-Schmid exact sequences). 
\par
3): In [Morr] and [Cl] the geometric genus criterion and the lower 
semi-continuity of geometric genera have been obtained as an application 
of the Clemens-Schmid exact sequence. They are also directly obtained by the 
monodromy-weight theorem. If the base field is the complex number field, 
the lower semi-continuity  has been easily obtained by considering 
the highest Hodge filtration of log de Rham cohomologies and de Rham 
cohomologies appearing in the weight spectral sequence of the log de Rham 
cohomologies. However it is more essential to consider the global sections 
of the determinant of the sheaves of the log differential forms
if one wishes to obtain the lower semi-continuity 
in the case where the characteristic 
of the base field is not necessarily $0$. 
The cohomology of the determinant has the weight filtration and the lower 
semi-continuity  
is obtained easily by the spectral sequence associated to the 
weight filtration. 
In fact we have a complete expression of the log geometric 
genera of  any dimensional simple normal crossing log
variety over a field of any characteristic. 
This spectral sequence is generalized to the cohomologies of 
the lower wedge products of the sheaves of log 
differential forms. 
\par
4): In [NN1] Nakayama's formula  has been obtained for a 
semistable family over a nonsingular curve over the complex number field
by  assuming the flipping conjecture and the existence of the good minimal model 
conjecture. In [NN2] the formula has been obtained for a semistable 
relative minimal model.
Our ``virtual" formula is obtained without the assumptions.
As a result we have an inequality that the log Kodaira dimension of a 
proper simple normal crossing log variety is equal or greater than the maximum of 
those of the irreducible components (cf.\ [U1]). 
It is a very important  problem to determine whether the log Kodaira 
dimension of a 
projective 
simple normal crossing log variety over the complex number field is the 
same as those of the general fibers when the log variety is a special 
fiber of a semistable family over a disk. We can also raise an 
analogous problem for cases where the bases are the spectrums of  
complete valuation rings of mixed characteristics  and equal positive 
characteristic (cf.\ [U2]).
\par 
In the rest of the Introduction we state some other results of this paper.
We  check a conjecture of Fontaine for the abelian surfaces 
over a 
local field of mixed characteristics if the characteristic of the residue 
perfect field is not equal to  $2$ nor $3$. 
Our this result in this paper is a very special case of a
general result of the criterion 
which says that an abelian variety over a local field of mixed 
characteristics has good reduction if 
and only if the 
$p$-adic representation of its 
first $p$-adic etale cohomology is crystalline [CI] Th.\ 1.
However we prove it in this paper because
we use theory of minimal 
models in mixed characteristics [Kaw1], which is interesting (at least for 
the author). (In [Na6] we have proved  [CI] Th.\ 1 in a different way.)
By using (8.3) below,  the existences of minimal models of the 
arithmetic semistable threefolds [Kaw1], 
the argument of our proof of (10.14) below and the (maybe) conjectural
semistable reduction 
theorem for the arithmetic threefolds in mixed characteristics (cf.\ [KoM]), 
it is possible to obtain the  Neron-Ogg-Shafarevich criterion 
for the $K3$ surfaces over a local field of characteristic $0$ if one makes
a finite extension of the local field.
In \S15 we calculate the zeta functions and the conductors
of certain degenerate 
surfaces  over a finite field.
In \S18 we consider projective simple normal crossing log varieties
over the complex number field. 
Among other things, by using the monodromy-weight 
theorem and without using the minus one theorem of Miranda and 
Morrison [MM], we have a simple another proof of a result of Friedmann [Fr],
which 
says that the global sections of the log cotangent bundle of a projective
simple 
normal crossing log $K3$ surface over the complex number field
vanish, though  the projectivity is not assumed in loc.\ cit.
We also have an analogous result for a projective simple normal crossing log 
abelian surface over the complex number field.

\bigskip
\parno
{\bf Acknowledgment.}
The author would like to express his sincere 
gratitude to K.\ Fujiwara,  L.\ Illusie,
K.\ Kato, Y.\ Kawamata, C.\ Nakayama, N.\ Nakayama, K.\ Sato, T.\ Saito
and T.\ Tsuji for giving him useful information. 
He also thanks to my  grandmother for her encouragement.

\bigskip
\par\noindent
{\bf Notation.} 1) Following  Friedman [Fr],  
for a morphism $X^{\rm log} \lo S^{\rm log}$ of log 
schemes, we denote 
by $\Lambda^i_{X/S}$ ($\om^i_{X/S}$ in the notation of [KK1]) 
the sheaf of logarithmic differential forms of 
degree $i$ $(\,i\in {\mab N}\,)$.
\parno
2) NC=normal crossing, NCL=normal crossing log,
SNC=simple normal crossing, SNCL=simple normal crossing log.

\bigskip
\parno
{\bf \LARGE 
Chapter 1. Monodromies and weight filtrations}

\section{Normal crossing log schemes}
First we recall the definition of a NCL scheme [KwN, \S1], [KF1, \S11], [KF2]
(cf.\ [Na1, \S2]). 
Let $S$ be a connected scheme and $X/S$ a {\it NC scheme}, i.e., 
\parno
1) the fibers of $X/S$ are geometrically connected,
\parno
2) the irreducible components of the fibers of $X/S$ at all points of 
$S$ are geometrically irreducible and they are
of the same dimension $d$,
\parno
and
\parno
3) the underlying scheme $X$ is a scheme over $S$ which is, etale 
locally on $X$, isomorphic to 
$\ul{{\rm Spec}}\,{\cal O}_S[x_0, \ldots, x_d]/(x_0\cdots x_r)$, 
where $0\leq r\leq d$ 
is a natural number which depends on  etale local neighborhoods.
Let $X_{\rm sing}$ be the non-smooth locus
of $X$ over $S$ and let  $X_{\rm sing}:=D_1\coprod D_2 \coprod \cdots 
\coprod D_m$ be the sum of the connected components.
We assume that the fibers of each $D_i$ $(\, 1\leq i \leq m\,)$ 
are geometrically connected. 
\par
If $S$ is a spectrum of a field, then 
a NC scheme is called a {\it NC variety}.
Obviously we can also give the definition of a {\it NC 
formal scheme over a formal scheme}. 
\par 
Let $X$ be a $d$-semistable NC 
variety over a field $\kap$; 
${\cal E}{\it xt}^1_{{\cal O}_X}(\Om_{X/\kap}^{1}, {\cal O}_X) 
\simeq {\cal 
O}_{X_{\rm sing}}$ [Fr] (1.13) and (2.3). 
Let us put a log structure on ${\rm 
Spec}\,\kap$ with the association of the pre-log structure
$${\mab N}^{{\oplus}\,m}\owns e_i :=(0, \ldots, 
0,\os{i}{1},0,\ldots, 0)  \lom 0\in \kap.$$ 
We put a log structure on $X$ as in [KF2]:
\parno
1) etale locally on a smooth point of $X$, the log structure on $X$ is 
the pull back of the log structure of ${\rm Spec}\,\kap^{\rm log}:=
({\rm Spec}\,\kap, {\mab N}^m\oplus \kap^*)$,
\parno
and 
\parno
2) etale locally on a neighborhood of a  point of $D_i$, 
the log structure on $X$ is 
the pull back of the log structure of 
${\rm Spec}\,\kap[x_0, \ldots, x_d]/(x_0\cdots x_r)$ which is associated to 
a pre-log structure given by a commutative diagram  

\begin{equation*}
\begin{CD}
 {\mab N}^{\oplus i-1}\oplus{\mab N}\oplus {\mab N}^{\oplus m-i}  @>{}>> \kap \\ 
 @V{{\rm id}\oplus {\rm diag}.\oplus{\rm id}}VV  @VV{}V \\
  {\mab N}^{\oplus i-1}\oplus{\mab N}^{{\oplus}r+1}
  \oplus {\mab N}^{\oplus m-i}  @>{}>> \kap[x_0, \ldots, x_d]/(x_0\cdots x_r).
\end{CD}
\tag{2.0.1}
\end{equation*}

\par\noindent
Here the restriction of the lower horizontal morphism to the middle component 
is given  by ${\mab N}^{\oplus r+1}\owns e_j\lom x_{j-1}\in 
\kap [x_0, \ldots, x_d]/(x_0\cdots x_r)$.
We denote by $X^{\rm log}/{\rm Spec}\,\kap^{\, {\rm log}}$ the log scheme 
endowed with the log structure above. We call 
$X^{\rm log}/{\rm Spec}\,\kap^{\, {\rm log}}$ a {\it NCL  
variety}.
Let $s \col {\mab N}^m \lo {\mab N}$ be the morphism of the summation.
Then the  log scheme $X^{'{\rm log}}$ with the log structure of [KF1, 
(11.7)] is 
obtained as follows:
  $$  X^{'{\rm log}}=X^{\rm log}\us{({\rm Spec}\,\kap, {\mab N}^m),s}{\times}
 ({\rm Spec}\,\kap, {\mab N}). \leqno{(2.0.2)}$$

\parno
Two log structures of [KF1, (11.7)] and [KF2]  give the same 
sheaf of the relative log differential forms $\Lambda_{X/\kap}^{1}$.
As in the classical case we use the following notation:
$H^i_{{\rm log}{\textrm -}{\rm 
dR}}(X/\kap):=H^i(X,\Lambda_{X/\kap}^{\bullet})$.
We call a NCL variety  $X^{{\rm log}}
/{\rm Spec}\,\kap^{\, {\rm log}}$ {\it simple} if
the underlying scheme $X$ is a SNC  variety.
\par
Let $\kap$ be a field of  characteristic $p\geq 0$ and 
$X^{\rm log}/{\rm  Spec}\,\kap^{\rm log}$ a NCL  
variety whose underlying scheme is proper. Let $l\not=p$ be a fixed prime number.
Put $({\mab N}^m)^{\frac{1}{h}}:= h^{-1}{\mab N}^m \subset {\mab Q}^m$ $(\, 
h\in {\mab Z}_{>0}\,)$. 
Let us denote
the inductive limit of the
log etale cohomology 
$\us{(h,p)=1}{\varinjlim}\,H^i
((\ol{X}\us{{\mab Z}[{\mab N}^m]}{\otimes}{\mab Z}
[({\mab N}^m)^{\frac{1}{h}}])^{\rm log}_{\rm et}, {\mab Z}/n{\mab Z})$ [NC1] 
by 
$H^i_{{\rm log}{\textrm -}{\rm 
et}}(\ol{X}, {\mab Z}/n{\mab Z})$ $(\,i,n\in{\mab Z})$.
Put $H^i_{{\rm log}{\textrm -}{\rm 
et}}(\ol{X},{\mab Q}_l):=\us{n}{\vpl}\,
H^i_{{\rm log}{\textrm -}{\rm 
et}}(\ol{X}, {\mab Z}/l^n{\mab Z})\us{{\mab 
Z}_l}{\otimes}{\mab Q}_l$
and we call it the $l$-{\it adic log etale cohomology} of $X^{\rm log}$.
Let $c\geq 0$ be a non-negative integer and let 
$\Lambda$ be a ${\mab Z}/l^c{\mab Z}$-algebra.
Then we have the following canonical isomorphism:
$$\us{h}{\vil}\,H^i
((\ol{X}\us{{\mab Z}[{\mab N}^m]}{\otimes}{\mab Z}
[({\mab N}^m)^{\frac{1}{h}}])^{\rm log}_{\rm et}, \Lambda)
\os{\simeq}{\lo} \us{h}{\vil}\,H^i
((\ol{X}'\us{{\mab Z}[{\mab N}]}{\otimes}{\mab Z}
[({\mab N})^{\frac{1}{h}}])^{\rm log}_{\rm et}, \Lambda). \leqno{(2.0.3)}$$
\parno
The proof of this fact shall be proved in the Appendix (19.1) below.
(The author  made a mistake in the proof in the earlier version of the 
preprint. The proof has been corrected by C.\ Nakayama. 
He has obtained a more general result.)
\par
Assume that 
$p>0$ and that $\kap$ is  perfect. Let  $W$ be the Witt ring of $\kap$. 
Let ${\mab N}^m\underset{m\,{\rm pieces}}{\underbrace{(0, \ldots ,0)}}$ (resp.\ 
${\mab N}(0)$)
be the log structure on ${\rm Spf}\,W$
given by  a morphism 
${\mab N}^{{m}}\owns e_i \lom 0 \in W$. 
(resp.\ ${\mab N}\owns 1 \lom 0 \in W$).
By [Na1] Appendix two log crystalline cohomologies 
$H^i(X/(W,{\mab N}^m\underset{m\,{\rm pieces}}{\underbrace{(0, \ldots 
,0)}}))$ and $H^i(X'/(W,{\mab N}(0)))$ are canonically isomorphic. 
We denote $H^i
(X/(W,{\mab N}^m\underset{m\,{\rm pieces}}{\underbrace{(0, \ldots 
,0)}}))$ by $H^i_{{\rm log}{\textrm -}{\rm crys}}(X/W)$
and the fraction field of $W$ by $K_0$.
\bigskip
\parno
{\bf Notation.} 1) $H^i_{\rm log}(X):=H^i_{{\rm log}{\textrm -}{\rm 
et}}(\ol{X},{\mab Q}_l)$ or 
$:=H^i_{{\rm log}{\textrm -}{\rm crys}}(X/W)\us{W}{\otimes} K_0$
\parno
$\quad \quad \quad \,\, \quad \quad 2) \, 
H^i(Y):=H^i_{\rm et}(\ol{Y},
{\mab Q}_l)$ or $:=H^i_{\rm crys}(Y/W)\us{W}{\otimes} K_0$ 
for a proper smooth variety $Y$ over $\kap$.
\medskip
\parno
Henceforth we always assume that the base field $\kap$ is a perfect 
field of characteristic $p> 0$ when $H^i_{\rm log}(X)$ and $H^i(Y)$
mean the latter cases of 1) and 2), respectively.
For a proper smooth variety $Y$ over a field $\kap$,
let us put $h^i_l(Y)={\rm dim}_{{\mab Q}_l}H^i_{\rm et}(\ol{Y},{\mab Q}_l)$.
Then $h^i_l(Y)$ is independent of $l$ by [D2] (3.3.9) (cf.\ 
[KaM] Cor.\ 1) and the standard
specialization argument (cf.\ [NC3] (2.3)).
If $\kap$ is a perfect field of finite characteristic $p>0$, let 
us put
$h^i_p(Y)=
{\rm dim}_{K_{0}}H^i_{\rm crys}(Y/W) \otimes K_0$.
Then  $h^i_p(Y)=h^i_l(Y)$ by the  specialization argument [Il1] (3.10) and 
by [D2] (3.3.9), [dJ] (4.1), [KaM] and
[Kl] (1.2.4) (cf.\ [CL] (1.2)).
We put $h^i(Y):=h^i_p(Y)=h^i_l(Y)$.
For a proper log smooth  scheme over $({\rm Spec}\,\kap, {\mab N}^m)$, we put
$h^i_l(X^{\rm log}):={\rm dim}_{{\mab Q}_l}H^i_{{\rm log}{\textrm -}{\rm 
et}}(\ol{X},{\mab Q}_l)$
and 
$h^i_p(X^{\rm log}):={\rm dim}_{K_{0}}H^i_{{\rm log}{\textrm -}{\rm crys}}(X/W)
\us{W}{\otimes} K_0$.
In [SaT] Saito has proved the $l$-adic log Lefschez trace formula. In 
particular 
$\sum_{i=0}^{\infty}(-1)^ih^i_l(X^{\rm log})$ is independent of $l$ (cf.\ 
(3.12), (3.14) below).

\section{$p$-adic and $l$-adic weight spectral sequences}
Let $\kap$ be a  field of characteristic $p\geq 0$.
As in the last section,  when 
we consider (log) crystalline cohomologies,
we assume that $\kap$ is  a perfect field of characteristic $p> 0$.
Let $X$ be a proper 
$d$-semistable SNC variety over $\kap$ of dimension $d$.
We put a log structure on $X$ and 
${\rm Spec}\,\kap$ as in [KF2]  (see \S2), 
or in [KF1, \S11] and [Mok, 2.4.1].
The two log structures give the same log crystalline 
cohomologies (resp.\  log etale cohomologies) (see \S2).
Let $W$ be the Witt ring of $\kap$ and let
$X^{(j)}$ be the disjoint union of  all $j$-fold intersections  
of the distinct irreducible components of $X$ $(\, j\in{\mab Z}_{\geq 
1}\,)$.
Let us recall the $p$-adic weight spectral sequence constructed by 
Mokrane [Mok] 3.23.
It is the following spectral sequence
$$ E_1^{-k, i+k}= \us{\us{j\geq -k}{j\geq 0}}{\oplus}
H_{\rm crys}^{i-2j-k}(X^{(2j+k+1)}/W)(-j-k)\otimes K_0 \Lo 
H^i_{{\rm log}{\textrm -}{\rm crys}}(X/W)\otimes K_0.
\leqno{(3.0.1;p)}$$
\parno
Here $(-j-k)$ means the Tate twist and  $K_0$  the fraction field of $W$.
This spectral sequence induces the 
weight filtration $P_{\bullet}$ 
on $H^i_{{\rm log}{\textrm -}{\rm crys}}(X/W)\otimes K_0$ as in [St1] (3.6):
${\rm gr}^P_jH^i_{{\rm log}{\textrm -}{\rm crys}}(X/W)\otimes K_0=
E_{\infty}^{i-j,j}$.
On the other hand there is an operator $N$ on 
$H^i_{{\rm log}{\textrm -}{\rm crys}}(X/W)\otimes K_0$ [HK, (3.5), (3.6)], 
which is called a $p$-adic monodromy operator. 
It has been shown by Mokrane [Mok] 3.18 that $N$ is equal to the morphism 
$\nu \col H^i_{{\rm log}{\textrm -}{\rm crys}}(X/W)\otimes K_0 \lo 
H^i_{{\rm log}{\textrm -}{\rm crys}}(X/W)(-1)\otimes K_0$ induced by a canonical 
morphism of the $p$-adic Steenbrink complex $WA^{\bul}_X$ loc.\ cit.\ 3.11.
By this fact it is easy to see that 
$N^{i+1} = 0$ on $H^i_{{\rm log}{\textrm -}{\rm crys}}(X/W)$.
Since $N$ on $H^i_{{\rm log}{\textrm -}{\rm crys}}(X/W)\otimes K_0$ is nilpotent, there is a 
monodromy filtration $\{M_j\}_{j\in{\mab Z}}$ on 
$H^i_{{\rm log}{\textrm -}{\rm crys}}(X/W)\otimes K_0$, that is, a unique 
filtration such that
$$N \col M_jH^i_{{\rm log}{\textrm -}{\rm crys}}(X/W)\otimes K_0 \lo M_{j-2}
H^i_{{\rm log}{\textrm -}{\rm crys}}(X/W)(-1)\otimes K_0$$
\parno
and that the induced morphism
$$N^e \col {\rm gr}^M_{i+e}
H^i_{{\rm log}{\textrm -}{\rm crys}}(X/W)\otimes K_0
\lo {\rm gr}^M_{i-e}H^i_{{\rm log}{\textrm -}{\rm crys}}(X/W)(-e)
\otimes K_0 \; (\, e\in {\mab Z}_{\geq 0}\,)$$
\parno
is an isomorphism.
By the construction of  $M_j$ [D2] (1.6.1), $N^{e}=0\quad(\,e\in{\mab Z}_{\geq 
0})$ on 
$H^i_{{\rm log}{\textrm -}{\rm crys}}(X/W)\otimes K_0$ if and only if $M_{i-e}
(H^i_{{\rm log}{\textrm -}{\rm crys}}(X/W)\otimes K_0)=0$.
The following conjectures are essentially stated in 
[Mok] 3.24, 3.27:
\bigskip
\parno
$(3.0.\frac{3}{2};p)$: The spectral sequence $(3.0.1;p)$ degenerates at $E_2$.
\medskip
\parno
$(3.0.2;p)'$:
If $X$ is the special fiber of a proper semistable 
family ${\cal X}$ over a discrete valuation ring, 
the weight filtration $P_{\bul}$
on $H^i_{{\rm log}{\textrm -}{\rm crys}}(X/W)\otimes K_0$ and the monodromy 
one $M_{\bul}$ on $H^i_{{\rm log}{\textrm -}{\rm crys}}(X/W)\otimes K_0$ coincide.
\medskip
\parno
K.\ Kato has conjectured the following 
(cf.\ loc.\ cit. 3.27):
\medskip
\parno
$(3.0.2;p)$: If $X$ is projective,
the weight filtration $P_{\bul}$
on $H^i_{{\rm log}{\textrm -}{\rm crys}}(X/W)\otimes K_0$ and the monodromy 
one $M_{\bul}$ on $H^i_{{\rm log}{\textrm -}{\rm crys}}(X/W)\otimes K_0$
coincide.
\bigskip
\parno
If $\kap$ is a finite field, $(3.0.\frac{3}{2};p)$ can  be shown as in 
[Mok] 3.32 by using  [dJ] (4.1), [KaM] and
[Kl] (1.2.4) (cf.\ [CL] (1.2)). 
In [Na5] this is generalized for a general perfect field of 
characteristic $p$ by using  a specialization argument.
By de Jong's work [dJ] (4.1) we may assume that ${\cal X}$ is 
projective in order to show $(3.0.2;p)'$ (and hence $(3.0.2;p)$ implies 
$(3.0.2;p)'$).
In [Mok] 6.2.4, it is claimed that $(3.0.2;p)$ holds when 
${\rm dim}\,X\leq 2$ and $\kap$ is a finite field. 
However it seems that, unfortunately, 
the proof of [Mok] 6.2.1 is  incomplete (cf.\ (3.2) e) below);
in [Na6] a proper, but a non-projective 
SNCL surface such that 
$E_2^{-1,2}=0,$ but $E_2^{1,0}=K_0$, has been given. 
Hence, in order to deduce that 
the monodromy  operator induces an isomorphism $E_2^{-1,2} \lo 
E_2^{1,0}$, we must use the projectivity. 
It is claimed that
[Mok] 6.2.1 is obtained by the argument of [Mok] 5.3.
It seems that the projectivity is not used in loc.\ cit.
Accordingly  we sometimes assume the following in this paper; 
$N$ induces an isomorphism:
$$N(=\nu) \col E_{2}^{-1,2} \os{\simeq}{\lo} 
E_{2}^{1,0}(-1). \leqno{(3.0.3;p)}$$ 
\parno
By the conjecture $(3.0.2;p)$, 
it is natural to expect that $(3.0.3;p)$ holds for a 
projective SNCL  variety. (In [Na6] the injectivity of $(3.0.3;p)$ and 
$(3.0.3;l)$ below for it have been shown.)
\par

Now let us turn to the $l$-adic case. 
Nakayama has constructed the following
spectral sequence [NC3] (1.8.3).
$$ E_1^{-k, i+k}= \us{\us{j\geq -k}{j\geq 0}}{\oplus}
H_{\rm et}^{i-2j-k}(\ol{X}^{(2j+k+1)}, {\mab Q}_l)(-j-k) \Lo 
H^i_{{\rm log}{\textrm -}{\rm 
et}}(\ol{X},{\mab Q}_l).
\leqno{(3.0.1;l)}$$
He has  shown the degeneration of $(3.0.1;l)$ 
at $E_2$ for a proper SNCL variety loc.\ cit.\ (2.1) and he has 
reduced the coincidence of the 
monodromy filtration and the weight one on $H^i_{{\rm log}{\textrm -}{\rm 
et}}(\ol{X}, 
{\mab Q}_l)$ for an arbitrary base field $\kap$ to that for a finite field
loc.\ cit.\  (2.4) (4). 
The following conjecture of K.\ Kato is stated in loc.\ cit.\  (2.4) (2):

\bigskip
\parno
$(3.0.2;l)$: If $X$ is projective, 
the weight filtration 
on $H^i_{{\rm log}{\textrm -}{\rm 
et}}(\ol{X},{\mab Q}_l)$ and the monodromy one on $H^i_{{\rm log}{\textrm -}{\rm 
et}}(\ol{X},{\mab Q}_l)$ coincide.
\bigskip
\par
As in the $p$-adic case we sometimes assume the following; 
the $l$-adic monodromy operator $N$ induces an isomorphism:
$$N \col E_{2}^{-1,2} \os{\simeq}{\lo} 
E_{2}^{1,0}(-1). \leqno{(3.0.3;l)}$$ 
Note that, since
$N^2=0$ on $H^1_{{\rm log}{\textrm -}{\rm et}}(\ol{X},{\mab Q}_l)$, 
$N \col E_{2}^{-1,2} {\lo} 
E_{2}^{1,0}(-1)$ is equal to a canonical morphism $\nu$ induced from 
$l$-adic Steenbrink complex $A^{\bul}_X$ [RZ] \S1 
(cf.\ [Il4, pp.\ 39-40]).
\begin{prop}
The statement $(3.0.3;l)$ is independent of $l$, and $(3.0.3;l)$  is 
equivalent to $(3.0.3;p)$ if the base field $\kap$ 
is a perfect field  of characteristic $p>0$. 
\end{prop}
\begin{proof} 
$d_1^{-1,2}(1)$ is decomposed as 
$$H^0_l(\ol{X}^{(2)})\lo ({\rm NS}\,\ol{X}^{(1)}\otimes {\mab Q}_l) \oplus 
H^0_l(\ol{X}^{(3)})
\os{\subset}{\lo} H^2_l(\ol{X}^{(1)})(1)  \oplus H^0_l(\ol{X}^{(3)}).$$
The left  morphism above 
is a scalar extension of the summation of the 
pair of the Chern class morphisms (with signs) and the induced 
morphism (with signs) by the inclusions from the irreducible components of 
$X^{(2)}$ to those of $X^{(1)}$ (cf.\ [Mok] 4.14, [G1] (2.2.7)).
Hence $d_1^{-1,2}(1)$ is defined over ${\mab Q}$ and $E_2^{-1,2}(1)={\rm 
Ker}\,d_1^{-1,2}(1)$ has a ${\mab Q}$-structure, which is independent of $l$. 
Since $E_2^{1,0}$ has 
a ${\mab Q}$-structure and $N(1) \col  E_{2}^{-1,2}(1) {\lo} 
E_{2}^{1,0}$ is defined over ${\mab Q}$, $(3.0.3;l)$ is independent of $l$.
The same proof shows the rest of (3.1).
\end{proof}

\par
In later sections we also need the  weight spectral sequence 
over the integer ring $W_n$ (resp.\ ${\mab Z}_l/l^{n}$) $(\, 
n\in {\mab N}\cup \{\infty\}\,)$ (here we mean that $W_{\infty}=W$ and 
${\mab Z}/l^{\infty}={\mab Z}_l$ by abuse of notation) [Mok] 3.23 
(resp.\  [NC3] (1.8.3)):
$$ E_1^{-k, i+k}= \us{\us{j\geq -k}{j\geq 0}}{\oplus}
H_{\rm crys}^{i-2j-k}(X^{(2j+k+1)}/W_n)(-j-k) \Lo 
H^i_{{\rm log}{\textrm -}{\rm crys}}(X/W_n)
\leqno{(3.1.1;p)}$$
$$E_1^{-k, i+k}= \us{\us{j\geq -k}{j\geq 0}}{\oplus}
H_{\rm et}^{i-2j-k}(\ol{X}^{(2j+k+1)}, 
{\mab Z}/l^{n})(-j-k) \Lo H^i_{{\rm log}{\textrm -}{\rm 
et}}(\ol{X},{\mab Z}/l^{n})\,).
\leqno{({\rm resp.}\ (3.1.1;l)}$$
These weight spectral sequences induce the weight filtrations $P$:
$$ {\rm gr}_j^PH^i_{{\rm log}{\textrm -}{\rm crys}}(X/W_n)=
E_{\infty}^{i-j,j},\quad {\rm gr}_j^PH^i_{{\rm log}{\textrm -}{\rm 
et}}(\ol{X},{\mab Z}/l^{n})=E_{\infty}^{i-j,j}.\leqno{(3.1.2)}$$

\begin{rema}
1) $(3.0.2;p)$ and $(3.0.2;l)$ have been shown in the following cases:
\parno
a) If $X$ is the special fiber of a proper semistable family  over a 
henselization ring at a closed point of a smooth curve over a  
finite field of finite characteristic, then $(3.0.2;l)$ (resp.\  $(3.0.2;p)$) 
holds by [D2] (1.8.4) (resp.\  [Fa] p.\ 242).
\parno
b) $(3.0.2;p)$ and $(3.0.2;l)$ hold for a 
proper SNCL  curve (cf.\ [Mok] 5.3).
\parno
c) In [RZ] (2.13), $(3.0.2;l)$ has been shown in the  case where 
$X$ is the special fiber of a proper semistable family of surfaces
over a complete discrete valuation ring with finite residue field.
By the proof of [NC3] (2.1), the proof of [SGA7] Exp.\ I 
(6.1) and (3.2) 2) below, we need not assume that the residue field is not 
finite.  This fact has been shown in [Na6].
\parno
d) $(3.0.2;l)$ has been shown in [Fu] 
for the the degenerations of the hypersurfaces 
over a complete discrete valuation ring of mixed characteristics with (finite) 
residue field.
His proof relies on the comparison theorem 
of log etale cohomologies of the
special fibers with those of the generic fibers  [FK] (cf.\ [NC2, (4.2)]) 
and on [D2] (1.8.4) (cf.\ [Rap] (2.9) c)).  In the case where the residue 
field is not finite, we have only to use the Neron blow up [SGA7] Exp.\ I 
0.5.
\parno
e) The  author has been informed by A.\ Mokrane
that, by [Mok] and [Ray] or [CI], 
$(3.0.2;p)$ holds for the special fiber of a proper semistable 
family of surfaces over a complete discrete valuation ring with 
finite residue field. In [Na6] this fact has been generalized 
to the case where the complete valuation ring has 
a general perfect residue field of finite characteristic.
\parno
f) For a projective SNCL surface $X^{\rm log}/{\rm Spec}\,\kap^{\rm log}$ with 
$H^1(\Gamma(X),{\mab Q})=0$, where $\Gamma(X)$ is the dual graph of $X$,
 $(3.0.2;p)$ has been shown in [Na6]. 
\parno
g) $(3.0.2;p)$ and $(3.0.2;l)$ have been shown in [G2] for a
projective SNCL variety which has an admissible lifting [Mok] 2.4.3 
over $W(\kap)[t]$.
\smallskip
\parno
2) Rapoport-Zink (resp.\ Mokrane) have shown that, if ${\rm dim}\,X=2$, 
then
$\nu \col E_2^{-1,3} \lo
E_2^{1,1}(-1)$ and $\nu^2 \col E_2^{-2,4} \lo
E_2^{2,0}(-2)$ are isomorphisms for the $l$-adic (resp.\ $p$-adic) case [RZ] 
(2.13) (resp.\ [Mok] 6.2.1, 6.2.2).  
\end{rema}

\parno
It seems that the following theorem has many applications.
\begin{theo}
Let $\kap$ be a field of characteristic $p>0$
and let $X^{\rm log}$ be a projective SNCL variety over 
$({\rm Spec}\,\kap,({\mab N}\owns 1 \lom 
0\in \kap)^a)$. Let $V$ be a complete discrete valuation ring of mixed 
characteristics whose residue 
field $\kap'$ is an extension of $\kap$. 
Assume that the underlying scheme $X\us{\kap}{\otimes}\kap'$ 
of $(X\us{\kap}{\otimes}\kap')^{\rm log}$ is lifted to a 
projective SNC scheme ${\cal X}$ over
${\rm Spec}\,V$ $($see ${\rm \S}2$ for the definition$)$.
Then the following hold$:$
\parno
$1)$ Assume that $\kap$ is perfect. Then $(3.0.2;p)$ holds.
\parno
$2)$ $(3.0.2;l)$ holds.
\end{theo}
\begin{proof}We may assume that $\kap'=\kap$.
\parno
1): Let $\nu$ be the morphism defined in [Mok] 3.13.
We consider the $E_1$-terms of 
the spectral sequence which is obtained by taking 
$\us{K_{0}}{\otimes}K$ of $(3.0.1;p)$ and we consider the following morphism
$$\nu_K \col E_1^{-k, i+k}=\us{\us{j\geq -k}{j\geq 0}}{\oplus}
H_{\rm crys}^{i-2j-k}(X^{(2j+k+1)}/W)(-j-k)\us{W}{\otimes} K \lo 
\leqno{(3.3.1)}$$
$$E_1^{-k+2, i+k-2}(-1)=\us{\us{j\geq -(k-2)}{j\geq 0}}{\oplus}
H_{\rm crys}^{i-2j-k+2}(X^{(2j+k-2+1)}/W)(-j-k+2)(-1)\us{W}{\otimes} K. $$
The right hand side above is equal to 
$$
\us{\us{j\geq -(k-1)}{j\geq 0}}{\oplus}
H_{\rm crys}^{i-2j-k}(X^{(2j+k+1)}/W)(-j-k)\us{W}{\otimes} K$$
$$\oplus \left\{
\begin{array}{ll}
H_{\rm crys}^{i-k+2}(X^{(k-1)}/W)(-k+1)\us{W}{\otimes} K
&  \;\mbox{$(\,0\geq 
-(k-2)\,),$} \\ 
0 &  \;\mbox{$(\, 0< 
-(k-2)\,).$} 
\end{array}\right.$$
\parno
By the description of 
$\nu \col {\rm gr}_k^PWA^{\bullet} \lo {\rm gr}_{k-2}^PWA^{\bullet}(-1)$ 
(cf.\ [Mok] 3.22),
the induced morphism
(3.3.1) is the sum of identities and zero-morphisms.
By loc.\ cit.\ 3.18, the $p$-adic monodromy operator $N$ is equal to 
$\nu \col H^i_{{\rm log}{\textrm -}{\rm crys}}(X/W)\otimes K_0 \lo 
H^i_{{\rm log}{\textrm -}{\rm crys}}(X/W)(-1)\otimes K_0$. 
Because $(3.0.\frac{3}{2};p)$ holds [Na5], 
it suffices to show that $\nu^e$ is an isomorphism:
$\nu^e \col E_2^{-e,i+e} \lo E_2^{e,i-e}(-e).$
The boundary morphisms $d_1^{\bul,\bul}$ of the spectral sequences 
$(3.0.1;p)$ are 
expressed by Gysin morphisms and the morphisms induced by inclusion 
morphisms [Mok] 4.13. 
By [BO2] (2.4) there exists a canonical isomorphism
$H^i_{\rm crys}(X^{(j)}/W)(k)\us{W}{\otimes}K\os{\simeq}{\lo}H^i_{\rm 
dR}({\cal X}_K^{(j)}/K)\otimes H^2_{\rm dR}({\mab P}^1_K/K)^{\otimes (-k)}$. 
The boundary morphisms $d_1^{\bul,\bul}$ of the spectral sequences of 
$(18.0.2)$ below are also induced by Gysin morphisms and inclusion morphisms.
If we take a subfield $F$ of the complex number field ${\mab C}$ such that 
there exists an embedding $F\os{\subset}{\lo} K$ and that 
all ${\cal X}^{(j)}_{K}$ are defined over $F$ and we make a scalar extension to 
${\mab C}$, then
$N_K \col E_1^{-k, i+k} \lo  E_1^{-k+2, i+k-2}(-1)$ induces a morphism which 
preserves the Hodge structures.
Hence 2) follows by the argument of [SaM] (4.2) (loc.\ cit.\ (4.2.2)).
\parno
2): In the $l$-adic case the spectral sequence $(3.0.1;l)$ degenerates 
at $E_2$ by [NC3] (2.1). 
In the $l$-adic case the monodromy operator $N$ and $\nu$ are different 
in general. However, in order to show
$(3.0.2;l)$, it suffices to show that $\nu^e \col {\rm 
gr}^P_{i+e}H^i_{{\rm log}{\textrm -}{\rm et}}(\ol{X},{\mab Q}_l)
\os{\simeq}{\lo} {\rm 
gr}^P_{i-e}H^i_{{\rm log}{\textrm -}{\rm et}}(\ol{X},{\mab Q}_l)(-e)$ because 
$N^e=\nu^e$. (This is a 
strategy of Rapoport-Zink (2.11): let $T$ be a generator of ${\mab Z}_l(1)$.
$(T-1) \otimes 
\check{T}$ is realized by $\nu$ and the term $(T-1)^s \otimes 
\check{T}$ $(\,s\geq 2\,)$ in $N={\rm log}\,T\otimes \check{T}$  induces a 
zero-morphism in the morphism $N^e \col {\rm 
gr}^P_{i+e}H^i_{{\rm log}{\textrm -}{\rm et}}(\ol{X},{\mab Q}_l)
\os{\simeq}{\lo} {\rm 
gr}^P_{i-e}H^i_{{\rm log}{\textrm -}{\rm et}}(\ol{X},{\mab Q}_l)(-e)$ 
(cf.\ [Il4] (3.7.1)).
Therefore the same proof as in 2) works. (We have only to use 
[SGA4$\dfrac{1}{2}]$ Arcata V (1.7) b) instead of [BO2] (2.4) and the 
comparison of the etale cohomologies of a smooth variety over ${\mab C}$ 
with the Betti ones [SGA 4-3] XI (4.4).)
\end{proof}

\begin{rema}
1) The assumption in (3.3) is  not so strong (cf.\ (4.6) 4) below).
\parno
2) The monodromy-weight problem is very complicated in nature.
We have leaved the complexity in (3.3) to M.\ Saito's work 
(elementary but very complicated calculations) [SaM] (4.2). 
\parno
3) By the same argument in (3.3)  we can show the $p$-adic and 
$l$-adic log hard Lefschetz 
conjectures of K.\ Kato [Na6] under the assumptions of (3.3) [Na6].
\end{rema}

\begin{coro}Assume that $X$ is projective. If either of the following 
conditions $a)$, $b)$ holds, then $(3.0.2;\star)$ $(\,\star=p,l\,)$ holds.
\parno
${\rm a)}$ $H^2(X,(\Lam_{X/k}^1)^*)=H^2(X,{\cal O}_X)=0$,
\parno
${\rm b)}$ ${\rm Ext}^2(\Om_{X/k}^1,{\cal O}_X)=H^2(X,{\cal O}_X)=0$.
\end{coro}
\begin{proof}
a) (resp.\ b))
implies that the obstructions of all the log (resp.\ classical flat) 
smooth deformations vanish and the obstructions of the line bundles vanish.
Hence (3.5) follows from (3.3).
\end{proof}

Next we discuss the depths of the nilpotencies  of  monodromy operators.
Assume that $X^{\rm log}/{\rm Spec}\,\kap^{\rm log}$ satisfies the 
condition $(3.0.2;p)$ or $(3.0.2;l)$.
Let $j\leq i$ be two non-negative integers. Let $E_r^{\bul,\bul}$ be the 
$E_r$-term of $(3.0.1;p)$ or $(3.0.1;l)$. Note that $E_1^{-k,i+k}=0$ for 
$k\geq i+1$.
Because $N^e$ $(\,e\in {\mab Z}_{\geq 0}\,)$ induces an isomorphism
$E_2^{-e,i+e} {\lo} E_2^{e,i-e}(-e),$
$N^e=0$ on $H^i_{\rm log}(X)$ $(\,e\in {\mab Z}_{\geq 0}\,)$ if and only if
$E_2^{i,0}=E_2^{i-1,1}=\cdots =E_2^{e,i-e}=0$.
Therefore  we have the following:
\begin{prop}
Under the assumption  $(3.0.2;p)$ or $(3.0.2;l)$,
$N^e=0$ on $H^i_{\rm log}(X)$ if and only if  
$E_2^{i,0}=E_2^{i-1,1}=\cdots =E_2^{e,i-e}=0.$
\end{prop}

\parno
In (6.2) below we shall give a better result than (3.6).
Let  $\Gamma(X)$ be the dual graph of $X$ and put 
$h^i(\Gamma(X)):=\dim_{\mab Q}H^i(\Gamma(X),{\mab Q})$ $(\,i\in {\mab 
N}\,)$.
\begin{coro}
[{cf. [Ku] (2.7), [Morr] 6}] 
\label{th:cf. [Ku] (2.7), [Morr] 6}
Under the assumption $(3.0.2;p)$ or $(3.0.2;l)$,
the following hold$:$
\parno
$1)$ $N^i=0$ on $H^i_{\rm log}(X)$ if and only if  
$h^i(\Gamma(X))=0$ $(\,i \in {\mab N}\,)$.
\parno
$2)$ Assume that 
$i\geq 2$.  Then $N^{i-1}=0$ on $H^i_{\rm log}(X)$ if and only if 
$h^i(\Gamma(X))=0$
and $E_2^{i-1,1}={\rm Ker}(H^1(X^{(i)})\lo H^1(X^{(i+1)}))/{\rm Im}
(H^1(X^{(i-1)})\lo H^1(X^{(i)}))=0$.
\end{coro}

For $i\in {\mab Z}_{\geq 0}$, let us put   
\begin{align}
{\Phi^{i-1}_p(X)} & :=
{\rm dim}_{K_{0}}\{{\rm Ker}(H^1_{\rm crys}(X^{(i)}/W)\otimes K_0\lo 
H^1_{\rm crys}(X^{(i+1)}/W)\otimes K_0) \notag \\
{} & /{\rm Im}
(H^1_{\rm crys}(X^{(i-1)}/W)\otimes K_0\lo H^1_{\rm crys}(X^{(i)}/W)\otimes 
K_0)\} \notag 
\end{align}
\parno
and for a prime $l\not=p$,
\begin{align}
{\Phi^{i-1}_l(X)}  & :={\rm dim}_{{\mab Q}_{l}}
\{{\rm Ker}(H^1_{\rm et}(\ol{X}^{(i)},{\mab Q}_l)\lo 
H^1_{\rm et}(\ol{X}^{(i+1)},{\mab Q}_l)) \notag \\
{} & /{\rm Im}
(H^1_{\rm et}(\ol{X}^{(i-1)},{\mab Q}_l)\lo 
H^1_{\rm et}(\ol{X}^{(i)},{\mab Q}_l))\}. \notag 
\end{align}
\parno
Here the morphisms above are $\sum_{k}(-1)^k{\iota}_k^*$, where 
${\iota}_k$ is the inclusion morphism ${\iota}_k \col X_{j_{1}}\cap  
\cdots \cap \hat{{X}}_{j_{k}}\cap \cdots \cap  
X_{j_{i}} \os{\subset}{\lo} X_{j_{1}}\cap  \cdots \cap X_{j_{i}}$ 
($\,\hat{}\,$ means the elimination).
\begin{lemm}
$\Phi^{i-1}_p(X)=\Phi^{i-1}_l(X)$.
\end{lemm}
\begin{proof}
Because the morphisms on the question are induced by the inclusion 
morphisms and their inverses, 
$\Phi^{i-1}_p(X)$ and $\Phi^{i-1}_l(X)$ are the twice of the 
dimension of the abelian variety
$({\rm Ker}({\rm Alb}\,\ol{X}^{(i)} \lo {\rm Alb}\,\ol{X}^{(i-1)})/{\rm Im}(
{\rm Alb}\,\ol{X}^{(i+1)} \lo {\rm Alb}\,\ol{X}^{(i)}
))^o$, 
where $^o$ means the connected component of the identity.
Hence $\Phi^{i-1}_p(X)=\Phi^{i-1}_l(X)$.
\end{proof}
\parno
{\bf Notation.} $\Phi^{i-1}(X):=\Phi^{i-1}_p(X)=\Phi^{i-1}_l(X)$.

\bigskip
\parno
In the rest of this section we study the log Betti numbers 
$h^i_p(X^{\rm log})$ and $h^i_l(X^{\rm log})$.
\begin{prop}[{cf. Persson [P] II (2.7.3)}] \label{th:h1per}
Let $X^{\rm log}/{\rm Spec}\,\kap^{\rm log}$ be a 
proper SNCL variety of dimension $2$. 
Assume that $(3.0.3;\star)$ $(\,\star=p,l\,)$ holds for $X^{\rm 
log}/{\rm Spec}\,\kap^{\rm log}$. Then $h^1_{\star}(X^{\rm log})
=h^1(X^{(1)})-h^1(X^{(2)})+\Phi^1(X) +2h^1(\Gamma(X)).$
\end{prop}
\begin{proof}The proofs in the $p$-adic case  and in the $l$-adic case  are 
the same, and hence  we prove it in the former case. 
By the assumption, the monodromy  operator induces an isomorphism
$E_{2}^{-1,2} \os{\os{N}{\simeq}}{\lo} 
E_{2}^{1,0}$.
Since ${\rm dim}_{K_{0}}E_{2}^{0,1}=h^1(X^{(1)})-h^1(X^{(2)})+\Phi^1(X)$ 
and ${\rm dim}_{K_{0}}
E_{2}^{1,0}=h^1(\Gamma(X))$, we have 1).
\end{proof}

We have the following formula for $h^2(X^{\rm log})$.

\begin{prop}[{cf. Persson [P] II (2.7.3)}] \label{th:perh2}
Let $X^{\rm log}/{\rm Spec}\,\kap^{\rm log}$ 
be a proper SNCL  variety 
of dimension  $2$. Let $M$, $D$, $t$ be the 
number of the irreducible components, the double curves, the triple 
points on $X$, respectively. 
\parno
$1)$ Assume that $(3.0.3;p)$ holds.
Then ${\rm dim}_{K_{0}}E_2^{1,2}=h^1(\Gamma(X))$ and the following formulas 
hold.
\begin{align}
h^2_p(X^{\rm log}) &= h^2(X^{(1)})+t-2D+2\Phi^1(X)+2h^1(\Gamma(X))
+2h^2(\Gamma(X)) \notag \\
{} &= h^2(X^{(1)})+1-M-D+2\Phi^1(X)+h^1(\Gamma(X))+3h^2(\Gamma(X)) \notag \\
{} & =h^2(X^{(1)})-2(M-1)-t+2\Phi^1(X)+4h^2(\Gamma(X)) \notag \\
{} & =h^2(X^{(1)})-2+2M-4D+3t+2\Phi^1(X)+4h^1(\Gamma(X)). \notag 
\end{align}
\parno
$2)$ Assume that $(3.0.3;l)$ holds.
Then ${\rm dim}_{{\mab Q}_l}E_2^{1,2}=h^1(\Gamma(X))$ and the same formula 
as in $1)$
holds for $h^2_l(X^{\rm log})$.
\end{prop}
\begin{proof}The proofs of 1) and 2) are the same and hence we give only 
the proof of 1).
By the assumption $(3.0.3;p)$, ${\rm dim}_{K_{0}}E_2^{-1,2}=h^1(\Gamma(X))$.
By the duality (the proof of [Mok] 4.12, (cf.\ (3.11) below)), 
we have ${\rm dim}_{K_{0}}E_2^{-1,2}=
{\rm dim}_{K_{0}}E_2^{1,2}$. Hence ${\rm dim}_{K_{0}}E_2^{1,2}=h^1(\Gamma(X))$.
Let $P_{\bullet}$ be the weight filtration of $H^2_{\rm log}(X)$. 
Because  $(3.0.\frac{3}{2};p)$ holds [Na5], we
have ${\rm dim}_{K_{0}}{\rm gr}^P_0H^2_{\rm log}(X)=
{\rm dim}_{K_{0}}{\rm gr}^P_4H^2_{\rm log}(X^{}) 
=h^2(\Gamma(X))$ and ${\rm dim}_{K_{0}}\,{\rm gr}^P_3H^2_{\rm log}(X^{}) =
{\rm dim}_{K_{0}}\,{\rm gr}^P_1H^2_{\rm log}(X)=\Phi^1(X)$
by the duality.  Hence, in order 
to prove the first identity 
of (3.10) 1), it suffices to show
that the dimension of the  cohomology $H^0$ of the complex
$$\us{{\rm deg}=-1}{U^{-1}} \os{\al}\lo U^0 \os{\bet}{\lo} U^1$$
\parno
is $h^2(X^{(1)})+t-2D+2h^1(\Gamma(X))$, where
$U^{-1}:= H^0(X^{(2)})(-1)$, 
$U^0:= H^0(X^{(3)})(-1) \oplus  
H^2(X^{(1)}) $, $U^1:= H^2(X^{(2)}) $ and $\al$, $\bet$ 
are the morphisms appearing in the spectral 
sequence $(3.0.1;p)$ (resp.\  $(3.0.1;l)$) for $X^{\rm log}$.
Let $H^i$ ($i=0,\pm 1$) be the cohomology of the complex above.
By an elementary calculus we have 
$${\rm dim}\,H^{-1}-{\rm dim}\,H^0+{\rm dim}\,H^1
={\rm dim}\,U^{-1}-{\rm dim}\,U^0+{\rm dim}\,U^1.$$
By the shown formula, ${\rm dim}\,H^1=
{\rm dim}\,H^{-1}=h^1(\Gamma(X))$ and hence 
the desired formula follows.
The other equalities in (3.10) follow from the equality
$$h^0(\Gamma(X))-h^1(\Gamma(X))+h^2(\Gamma(X))=M-D+t,$$
which are obtained by an elementary calculus  for
the complex 
$$H^0(X^{(1)}) \lo H^0(X^{(2)}) \lo 
H^0(X^{(3)}).$$
\end{proof}

\begin{rema}In this remark, let $E_r^{\bul,\bul}$ be the $E_r$-terms of 
$(3.1.1;p)$ for $n=\infty$.
In [Mok] 4.15 (ii) it is claimed that $E_2^{-k,i+k}$ and $E_2^{-k,2d-i+k}$ 
of $(3.1.1;p)$ are dual. If it were true, the equality
${\rm dim}_{K_{0}}(E_2^{1,2}\otimes K_0)=h^1(\Gamma(X))$
would follow immediately ($d=2,k=-1,i=1$). 
However there is a counter example of this duality ($E_2^{1,2}\otimes K_0=0$ but
$E_2^{1,0}\otimes K_0\not=0$. See [Na6] for it.).
$(3.0.2;p)$  assures this duality. 
The claim that $E_2^{k, i+k}\otimes K_0$ and $E_2^{-k,2d-i-k}\otimes K_0$  are 
dual, holds by the proof of loc.\ cit; we must neglect the 
the torsion of the spectral sequence $(3.1.1;p)$. See loc.\ cit. for an 
example of a proper SNCL variety satisfying $E_2^{-1, 2}=0$ but $E_2^{1, 
2}$: non-zero torsion.
\end{rema}

\par
Another proof of (3.10) is possible by (3.12) below and the log 
Poincar\'{e} duality [Hy2, (3.7)], [TT2, (5.6)], [NC1, (0.1)].
Let $X^{\rm log}/{\rm Spec}\,\kap^{\rm log}$ be a proper
SNCL  variety.
Let us define the $p$-adic and $l$-adic Euler characteristics of 
$X^{\rm log}/{\rm Spec}\,\kap^{\rm log}$ by the following formula 
$e_{\star}(X^{\rm log}) 
:= \sum_{i=0}^{\infty}(-1)^ih^i_{\star}(X^{\rm log})$ $(\,{\star}=p,l\,)$.
The usual Euler numbers $e_p$ and $e_l$ are also defined as above for a 
proper smooth variety. By the Lefschetz trace formulas, 
$e_p(Y)=e_l(Y)\,(=:e(Y)\,)$ for 
a proper smooth variety $Y$.
The following formula, which is a generalization of [P] II (2.5.2), 
holds:

\begin{lemm}[{cf. Persson [P] II (2.5.2), [Oc] p. 325}] \label{th: cf. 
Persson [P] II (2.5.2), [Oc] p. 325}
$$e_{\star}(X^{\rm log})=\sum_{i=1}^{\infty}(-1)^{i-1}ie(X^{(i)})\;(\, 
{\star}=p,l\,).$$
Especially $e_l(X^{\rm log})$ is independent of $l$ and $e_p(X^{\rm log})
=e_l(X^{\rm log})$ if $\kap$ is a perfect field of finite characteristic.
\end{lemm}
\begin{proof}
By the spectral sequences $(3.0.1;p)$ and $(3.0.1;l)$, 
we see that $e_{{\star}}(X^{\rm log})=\sum_{i=0}^{\infty}(-1)^i\sum_{j \geq 
0,\, j\geq -k}
h_{\star}^{i-2j-k}(X^{(2j+k+1)})$. Let us put $a=2j+k+1$.
Then the last term is equal to
\begin{align}
{} & \sum_{i=0}^{\infty}\sum_{a=1}^{\infty}(-1)^i\sum_{0\leq j\leq a-1}
h_{\star}^{i-a+1}(X^{(a)}) \notag \\
{} &=  \sum_{a=1}^{\infty}a\sum_{i=0}^{\infty}(-1)^i h_{\star}^{i-a+1}(X^{(a)})\notag \\
{} & = \sum_{a=1}^{\infty}a(-1)^{a-1}\sum_{i=0}^{\infty}(-1)^i 
h_{\star}^{i}(X^{(a)}) \notag \\
{} & = \sum_{a=1}^{\infty}(-1)^{a-1}ae(X^{(a)}). \notag 
\end{align}
\end{proof}

\begin{rema}
1) In [Na4], the idea of the proof of (3.12) 
has been used for proving the formula
${\rm det}(1-t \phi \vert H^2_{{\rm log}{\textrm -}{\rm et}}(\ol{X}, {\mab 
Q}_l)^{N=0})=
{\rm det}(1-t\Phi^* \vert (H^2_{{\rm log}{\textrm -}{\rm crys}}({X}/W({\mab 
F}_q))\otimes K({\mab F}_q))^{N=0})$ for a proper SNCL surface ${X}^{\rm log}$
over a finite field ${\mab F}_q$. Here $\phi \in{\rm Gal}(\ol{\mab F}_q
/{\mab F}_q)$ is the geometric Frobenius,
$\Phi \col {X}^{\rm log} \lo {X}^{\rm log}$ is the $q$-th 
power Frobenius and $K({\mab F}_q)$ is the fraction field of $W({\mab F}_q)$.
\parno
2) Let $\kap$ be a not necessarily perfect field and let $X^{\rm log}/{\rm 
Spec}\,\kap^{\rm log}$ be a proper SNCL variety.
There is a   spectral sequence [Mok] 3.15 and 3.22
$$ E_1^{-k, i+k}= \us{\us{j\geq -k}{j\geq 0}}{\oplus}
H_{\rm dR}^{i-2j-k}(X^{(2j+k+1)}/\kap) \Lo H^i_{{\rm log}{\textrm -}{\rm 
dR}}(X/\kap).
\leqno{(3.13.1)}$$
Put $e_{\rm dR}(X^{\rm log})=
\sum_{i=0}^{\infty}(-1)^i{\rm dim}_{\kap}H^i_{{\rm log}{\textrm -}{\rm 
dR}}(X/\kap)$ and 
$e_{\rm dR}(Y):=\sum_{i=0}^{\infty}(-1)^i{\rm dim}_{\kap}H^i_
{\rm dR}(Y/\kap)$ for a proper smooth variety $Y$ over $\kap$.
By the log Hodge-de Rham spectral sequence,
$e_{\rm dR}(X^{\rm log})=\sum_{i=0}^{\infty}(-1)^{i+j}h^{i,j}(X^{\rm log})$, 
where $h^{i,j}(X^{\rm log}) := {\rm dim}_kH^j(X, \Lambda_{X/\kap}^{i})$. 
The spectral sequence (3.13.1)
and the proof of (3.12) show that 
$$e_{\rm dR}(X^{\rm log})=\sum_{i=1}^{\infty}(-1)^{i-1}ie_{\rm dR}(X^{(i)}).$$
Later in (4.3) we shall show that $e_{\rm dR}(X^{\rm log})=e_l(X^{\rm log})$.
\end{rema}

By (3.10) we obtain $h^2_p(X^{\rm log})=h^2_l(X^{\rm log})$ for a proper
SNCL surface if $(3.0.3;p)$ and $(3.0.3;l)$ hold. However, using (3.12), 
we see that, in order to 
obtain $h^2_p(X^{\rm log})=h^2_l(X^{\rm log})$, it is not necessary 
to assume that $(3.0.3;p)$
and $(3.0.3;l)$ hold:  
\begin{prop}
Let $X^{\rm log}/{\rm Spec}\,\kap^{\rm log}$ be a proper SNCL variety of 
dimension $d$. Then $h^1_l(X^{\rm log})$, 
$h^{2d-1}_l(X^{\rm log})$ and $\sum_{i=2}^{2d-2}(-1)^ih^i_l(X^{\rm log})$ 
are independent of $l$. If $\kap$ is a perfect field of characteristic $p>0$, 
the following equalities 
hold$:$ $h^1_p(X^{\rm log})=h^1_l(X^{\rm log})$, $h^{2d-1}_p(X^{\rm 
log})=h^{2d-1}_l(X^{\rm log})$, $\sum_{i=2}^{2d-2}(-1)^ih^i_p(X^{\rm log}) =
\sum_{i=2}^{2d-2}(-1)^ih^i_l(X^{\rm log})$. 
\end{prop}
\begin{proof}First we consider the $l$-adic case.
By the proof of (3.1), 
$E_2^{-1,2}(1)={\rm 
Ker}\,d_1^{-1,2}(1)$ has a ${\mab Q}$-structure and the dimension of it is 
independent of $l$.
Moreover the dimensions of $E_2^{0,1}$ and $E_2^{1,0}$ are also so.
Hence, by [NC3] (2.1), $h^1_l(X^{\rm log})$ is independent of $l$. 
The assertion 
on $h^{2d-1}_l(X^{\rm log})$ (resp.\ $\sum_{i=2}^{2d-2}(-1)^ih^i_l(X^{\rm 
log})$)  follows from the log Poincar\'{e} duality of Nakayama [NC1] (0.1) 
(resp.\ (3.12)). 
By using the argument above, the equalities in (3.14) follow from the 
$E_2$-degeneration of $(3.0.1;p)$ [Na5], 
the log Poincar\'{e} duality of Hyodo-Tsuji [Hy2, (3.7)], [TT2, (5.6)] and (3.12).   
\end{proof}

\section{Weight filtrations of the sheaves of  the log differential forms}
Let $n$ be a positive integer or $\infty$.
Let  $X^{\rm log}$ be a  proper SNCL
variety of pure dimension $d$ over a log point ${\rm Spec}\,\kap^{\rm 
log}=({\rm Spec}\,\kap^{\rm log},{\mab N}^m)$, where $\kap$ is a perfect field 
of finite characteristic.
By abuse of notation we denote the Witt ring $W:=W(\kap)$ by $W_{\infty}:=
W_{\infty}(\kap)$ 
in this section. Let us start with the following spectral sequence
(The author thought of only the spectral sequence (4.6.1) below. The 
following was suggested to the author by L.\ Illusie.):
\begin{theo}
There is a spectral sequence
$$ E_1^{-k, h+k}(i;n)=\us{j\geq -k}{\us{j\geq 0}{\bigoplus}}
H^{h-j-i}(X^{(2j+k+1)},W_n\Om^{i-j-k}_{X^{(2j+k+1)}})(-j-k) \leqno{(4.1.1)}$$
$$\Lo
H^{h-i}(X,W_n\Lambda_{X}^{i}) \quad (\, n\in {\mab N}_{>0}\cup \{\infty\}\,).$$
\end{theo}
\begin{proof}
In this proof we use the notation $W_n\tilde{\Lam}_X^{\bul}$ for 
$W_n\tilde{\om}_X^{\bul}$ in [Mok] \S2.
As in loc.\ cit., let us put $W_nA^{i, j}_X=
W_n\tilde{\Lam}_X^{i+j+1}/P_j\tilde{\Lam}_X^{i+j+1}$, where $P_j$ is 
the weight filtration  in the notation of [Mok] 3.5.
In loc.\ cit.\ 3.15 there is an exact sequence
$$0\lo W_n{\Lam}_X^{i} \os{\theta}{\lo} W_nA_{X}^{i,0} 
\os{\theta}{\lo} W_nA_{X}^{i,1}
\os{\theta}{\lo}  \cdots .$$
Let us put $W_nA_{X}^{i,\bul}=(\cdots 
\os{\theta}{\lo}W_n\tilde{\Lam}_X^{i+j+1}/P_jW_n\tilde{\Lam}_X^{i+j+1} 
\os{\theta}{\lo} \cdots)_{j\geq 0}$.
We define the weight filtration $P_{\bul}$ on $W_nA_{X}^{i,\bul}$ as follows:
$$P_kW_nA_{X}^{i,\bul}=(\cdots 
\os{\theta}{\lo}(P_{2j+k+1}
W_n\tilde{\Lam}_X^{i+j+1}+P_jW_n\tilde{\Lam}_X^{i+j+1}/
P_jW_n\tilde{\Lam}_X^{i+j+1}) \os{\theta}{\lo} 
\cdots)_{j\geq 0}. \leqno{(4.1.2)}$$
Then, by loc.\ cit.\ 3.7,
\begin{align}
{\rm gr}^P_kW_nA_{X}^{i,\bul} &= \us{j\geq -k}{\us{j\geq 0}{\bigoplus}}{\rm 
gr}_{2j+k+1}^PW_n\tilde{\Lam}_X^{i+j+1}[-j](j+1) \notag \\
{} & = \us{j\geq -k}{\us{j\geq 0}{\bigoplus}}
W_n\Om_{X^{(2j+k+1)}}^{i-j-k}(-j-k)[-j] \quad (4.1.3). \notag 
\end{align}  
\parno
Hence (4.1.1) is obtained.
\end{proof}
We call $(4.1.1)$ {\it the weight spectral sequence} of 
$H^{h-i}(X,W_n\Lam_{X}^{i})$.
We endow $H^{h-i}(X,W_n\Lam_{X}^{i})$ with weight filtrations $P$
as follows: 
$${\rm gr}_k^PH^{h-i}(X,W_n\Lam_{X}^{i})=
E_{\infty}^{h-k, k}(i;n). \leqno{(4.1.3)}$$
$(4.1.1)$  is a 
generalization of the spectral sequence of [RZS] \S2 (cf.\ (4.6) 5)). 
Note that the index 
$j$ has a upper bound $j\leq d-i$.

\begin{rema}
1) By the proof of (4.1) we see that, even if $\kap$ is any   
field of any characteristic,
there is the following spectral sequence of abelian groups
$$ E_1^{-k, h+k}(i;1)=\us{\us{j\geq -k}{j\geq 0}}{\bigoplus}
H^{h-j-i}(X^{(2j+k+1)},\Om^{i-j-k}_{X^{(2j+k+1)}})(-j-k) \Lo
H^{h-i}(X,\Lambda_{X/{\kap}}^{i}). \leqno{(4.2.1)}$$
(Note that the Tate twists in (4.2.1) are needed for the compatibility with 
the weight filtration on $H^{h-i}(X,\Lambda_{X/{\kap}}^{i})$.)
\parno
2) The spectral sequence  $(4.1.1)\otimes K_0$ for $n=\infty$ is 
the slope decomposition of the spectral sequence 
$(3.0.1;p)$.
\end{rema}

\begin{coro}Let $\kap$ be a field. Put 
$h^{i,j}(X^{\rm log}) := {\rm dim}_kH^j(X, \Lambda_{X/\kap}^{i})$. 
Then $e_l(X^{\rm log})=\sum_{i,j\geq 0}(-1)^{i+j}h^{i,j}(X^{\rm log})$.
\end{coro}
\begin{proof}
Put $h^{i,j}(Y) := {\rm dim}_kH^j(Y, \Om_{Y/\kap}^{i})$ for a proper smooth 
variety $Y$ over $\kap$.
By (4.2.1) the right hand side is equal to 
$$\sum_{\al,\bet \geq 0}(-1)^{\al+\bet}\sum_{j\geq 0,\,j\geq 
-k}h^{\al-j-k,\bet-j}(X^{(2j+k+1)}).$$
 Let us put $a=2j+k+1$.
Then the term above is equal to
\begin{align}
{} & \sum_{\al,\bet \geq 0}(-1)^{\al+\bet}
\sum_{a=1}^{\infty}\sum_{0\leq j\leq a-1}
h^{\al+j-a+1,\bet-j}(X^{(a)}) \notag \\
{} & = \sum_{a=1}^{\infty}(-1)^{a-1}\sum_{0\leq j\leq a-1}
\sum_{\al,\bet \geq 0}^{\infty}(-1)^{\al+\bet-a+1} 
h^{\al+j-a+1,\bet-j}(X^{(a)}).  \notag 
\end{align}
\parno
By SGA 5 (4.11) the last term is equal to $\sum_{a=1}^{\infty}(-1)^{a-1}
\sum_{0\leq j\leq a-1}e(X^{(a)})$. Hence (4.3) follows from (3.12).
\end{proof}

\parno
{\bf Question.}
Let $f \col Y^{\rm log} \lo ({\rm Spec}\,\kap,N)$ be a smooth morphism of 
fs(=fine and saturated) log 
schemes. Assume that the underlying morphism of $f$ is proper and that $I_f{\cal 
O}_Y={\cal O}_Y$ (see [TT2, \S2] for the definition of 
the sheaf of ideals of monoids $I_f$). Does the formula in (4.3) hold for $f$
(cf.\ (5.5) below)?
More generally, how the $l$-adic log Euler numbers are related with the log 
Hodge numbers in the case $I_f{\cal O}_Y\not={\cal O}_Y$?

\bigskip
\parno
If ${\rm ch}\,\kap=0$, (4.3) also 
follows immediately from mixed Hodge theory (cf.\ \S18).

\begin{prop}$1)$ $(4.1.1)$ for $n=\infty$ degenerates at 
$E_2$ modulo torsion.
\parno
$2)$ Let $\nu_j \col A^{i,j} \lo  A^{i-1,j+1}$ be the $(-1)^{i+j+1}$ times 
projection.
Then, for a natural number $r$, $\{\nu_j\}$ induces a morphism
$$\nu^{r} \col E_{\infty}^{-r,h+r}(i;\infty)\otimes K_0 \lo
E_{\infty}^{r,h-r}(i-r;\infty)(-r)\otimes K_0.\leqno{(4.4.1)}$$
$(3.0.2;p)$ implies  that $\nu^r$ is 
an isomorphism. Conversely, if $\nu^r$ is an isomorphism for all i, 
$(3.0.2;p)$ holds.
\end{prop}
\begin{proof}1):
Let $Y$ be a proper smooth variety over $\kap$.
By [Il2] II (3.5) there is an isomorphism
$\bigoplus H^j(Y,W\Om^i_Y)\otimes K_0 \simeq \bigoplus
(H^{i+j}_{\rm crys}(Y/W)\otimes K_0)_{[i,i+1)}=H^{i+j}_{\rm 
crys}(Y/W)\otimes K_0,$
where $[i,i+1)$ means the slope $\geq i$ and $< i+1$-part.
Because $(H^{i+j}_{\rm crys}(Y/W)\otimes K_0)_{[i,i+1)}$ is a 
direct summand of
$H^j_{\rm crys}(Y/W)\otimes K_0$ loc.\ cit.\ (3.4), (4.4) 1) follows from 
[Na5]. The proof of 2) is the same as that of 1).
\end{proof}
\parno
Obviously one  conjectures the following:
\bigskip
\parno
{\bf Conjecture.}\quad   (4.4.1) is an 
isomorphism if $X$ is projective.

\begin{rema}
If the base field is the complex number field, then the analogue of 
(4.1.1) (see (18.7) 1) below) degenerates at $E_2$ by the yoga of the weight
and  the analogue of the isomorphism of $(4.4.1)$ 
follows from the Hodge decomposition of 
the coincidence of the monodromy filtrations and the weight ones.
\end{rema}

\par
Let $Y$  be a proper smooth
variety of pure dimension $d$
over a perfect field $\kap$.
Next we define the (resp.\  {\it log}) {\it plurigenus of level} $n$ $(\, 
n \in {\mab N}_{>0}\,)$ as follows:
$$p_g(Y;n;r):={\rm length}_{W_{n}}
(H^0(Y, \os{r}{\us{W_n({\cal O}_{Y})}{\otimes}}
W_n\Om^d_{Y})),$$
$$p_g^{\rm log}(X;n;r):={\rm length}_{W_{n}}
(H^0(X, \os{r}{\us{W_n({\cal O}_{X})}{\otimes}}
W_n\Lambda^{d}_{X}))\;).\leqno{({\rm resp.}}$$
\parno
Let $\kap(Y)$ (resp.\ $\kap^{\rm log}(X)$) be the 
Kodaira (resp.\  log Iitaka-Kodaira)
dimension of $Y$ (resp.\  $X^{\rm log}/{\rm Spec}\,{\kap}^{\rm log}$) (cf.\ 
[Ii2]):
$\kap(Y):=\us{r\lo \infty}{\varlimsup}\dfrac{\log p_g(Y;1;r)}{{\log\,r}}$
(resp.\ $\kap^{\rm log}(X):=
\us{r\lo \infty}{\varlimsup}\dfrac{\log p_g^{\rm log}(X;1;r)}{{\log r}}$).
We call 
$p_g(Y;n):=p_g(Y;n;1)$ (resp.\  $p_g^{\rm log}(X;n):=p_g^{\rm log}(X;n;1)$)
the (resp.\  {\it log}) {\it geometric genus of} $Y$ 
(resp.\  $X^{\rm log}/{\rm Spec}\,{\kap}^{\rm log}$) {\it of level} $n$.
\parno
The following 4) is a similar result as those of N. Nakayama [NN1] Th.\ 11
and [NN2] (6.3) (cf.\ [Cl] (4.2), [Morr] \S6).

\begin{theo}$1)$ Let $n$ be a positive integer.
Then $p_g^{\rm log}(X;n)\geq p_g(X^{(1)};n).$ In fact 
there is a canonical injective morphism
$$H^0(X^{(1)}, W_{n^{'}}\Om^d_{X^{(1)}}) \os{\subset}{\lo} 
H^0(X, W_{n^{'}}\Lambda^{d}_{X})\quad (\,{n^{'}}\in {\mab N}_{>0}\cup 
\{\infty \}\,).$$
In particular, ${\rm dim}_{K_{0}}H^d(X,W\Lambda^{d}_{X})\us{W}{\otimes}K_{0} \geq 
{\rm dim}_{K_{0}}H^d(X^{(1)},W\Om^d_{X^{(1)}})\us{W}{\otimes}K_{0}$.
More generally, there is the following spectral sequence
$$ E_1^{-k, h+k}(d;n')=H^{h-d}(X^{(k+1)},W_{n^{'}}\Om^{d-k}_{X^{(k+1)}})(-k) \Lo
H^{h-d}(X,W_{n^{'}}\Lambda_{X}^{d}) \leqno{(4.6.1)}$$
\parno
 Thus 
$p_g^{\rm log}(X;n)=\sum_{k=0}^{d}{\rm length}_{W_{n}}(E_{\infty}^{-k,k+d})$.
In particular the following inequalities hold$:$
$$p_g(X^{(1)};n)\leq p_g^{\rm log}(X;n) \leq p_g(X^{(1)};n)+ 
\sum_{k=1}^{d}{\rm length}_{W_{n}}{\rm Ker}(H^0(X^{(k+1)},
W_n\Om_{X^{(k+1)}}^{d-k})(-k) $$
$$\lo H^1(X^{(k)},W_n\Om_{X^{(k)}}^{d-k+1})(-k+1)) 
\leq \sum_{s=1}^{d+1}p_g(X^{(s)};n).$$
\parno
$2)$ Let $n$ be a positive integer.
If ${\rm dim}\,X=1$, then 
$p_g^{\rm log}(X;n)=p_g(X^{(1)};n)+{\rm 
length}_{W_{n}}(H_1(\Gamma(X),W_n))$.
\parno
$3)$ Let $n$ be a positive integer.
Let $\Psi^1(X;n)$ be the length of ${\rm Coker}\,
(H^1(X^{(1)}, W_n({\cal 
O}_{X^{(1)}})) \lo H^1(X^{(2)}, W_n({\cal 
O}_{X^{(2)}})))$, where the morphism above 
between the cohomologies is induced by 
the inclusions. If ${\rm dim}\,X=2$ and if the boundary map
$d_2^{-2,4} \col E_2^{-2,4} \lo E_2^{0,3}$ of $(4.6.1)$ is zero,  
then the following formula holds$:$
$$p_g^{\rm log}(X;n)=p_g(X^{(1)};n)+\Psi^1(X;n)+{\rm 
length}_{W_{n}}(H_2(\Gamma(X),W_n)).$$
\parno
$4)$ $p_g^{\rm log}(X;1;r) \geq p_g(X^{(1)};1;r)$ $(\,r\in {\mab Z}_{\geq 
1}\,)$.
Consequently, $\kap^{\rm log}(X)\geq {\rm max}\{\kap(X_i) \vert X_i:
\,{\rm an}\; {\rm irreducible}\; {\rm component}\;{\rm of}\; X\}$ $($cf.\ 
$[{\rm U}1],$ $[{\rm Ni}])$.
\parno
$5)$ There is a canonical surjection 
$$H^d(X,W_{n^{'}}{\cal O}_X) \lo H^d(X^{(1)},W_{n^{'}}{\cal O}_{X^{(1)}}) \quad 
(\,n'\in {\mab N}_{>0}\cup \{\infty\}\,).$$
\parno
In particular, ${\rm dim}_{K_{0}}H^d(X,W{\cal O}_X)\us{W}{\otimes}K_{0} \geq 
{\rm dim}_{K_{0}}H^d(X^{(1)},W{\cal O}_{X^{(1)}})\us{W}{\otimes}K_{0}$.
More generally, there is the following weight spectral sequence $($cf.\ 
$[{\rm RZS}]$ $\S2):$
$$ E_1^{-k, h+k}(0;n)=H^{h+k}(X^{(-k+1)},W_{n^{'}}{\cal O}_{X^{(-k+1)}}) \Lo
H^{h}(X,W_{n^{'}}{\cal O}_{X^{(-k+1)}}) \quad (\,k\leq 0\,). \leqno{(4.6.2)}$$
\end{theo}
\begin{proof}
1) (4.6.1) is a special case of (4.1.1) $(\,i=d\,)$. Note that $j \leq d-i$ 
in $(4.1.1)$.
\parno
2): 
By 1)  we have an exact sequence
$$0 \lo H^0(X^{(1)},W_n\Om^1_{X^{(1)}}) \lo H^0(X,W_n\Lambda^{1}_{X})$$
$$\lo {\rm Ker}(H^0(X^{(2)}, W_n{\cal O}_{X^{(2)}})(-1) \lo 
H^1(X^{(1)},W_n\Om^1_{X^{(1)}})) \lo 0.$$
The boundary morphism $H^0(X^{(2)}, W_n{\cal O}_{X^{(2)}})(-1)
\lo H^1(X^{(1)},W_n\Om^1_{X^{(1)}})$ 
is induced by Gysin morphisms [Mok] 4.9. By loc.\ cit.\  
5.3 we have the desired 
equality.
\parno
3): By the duality of Ekedahl [Ek] (2.2.23) we obtain
${\rm length}_{W_{n}}E_{\infty}^{-1,3}={\rm length}_{W_{n}}
E_{2}^{-1,3}=\Psi^1(X;n)$.
By the assumption we have $E_{\infty}^{-2,4}=
E_{2}^{-2,4}$. 3) follows from these.
\parno
4): 
Let $\mu \col X^{(1)} \lo X$ be the normalization of $X$ and let $\mu_i$ be
the following composite morphism
$X_i \os{\subset}{\lo} X^{(1)} \os{\mu}{\lo} X$, 
where $X_i$ is an irreducible component of $X$.
There is an injective morphism
$\mu_*\Om^d_{X^{(1)}/{\kap}} \lo \Lambda^{d}_{X/{\kap}}$ by 1). (Note that 
we do not use the properness of $X$ in order to show the injectivity of 1).)
Therefore we have a morphism of ${\cal O}_X$-modules:
$$\os{r}{\us{{\cal O}_{X}}{\otimes}}\mu_*\Om^d_{X^{(1)}/{\kap}} \lo 
\os{r}{\us{{\cal O}_{X}}{\otimes}}\Lambda^{d}_{X/{\kap}}.$$
\parno
Because $\os{r}{\us{{\cal O}_{X}}{\otimes}}\mu_*\Om^d_{X^{(1)}/{\kap}}=
\os{r}{\us{{\cal O}_{X}}{\otimes}}(\us{i}{\oplus}\mu_{i*}\Om^d_{X_{i}/{\kap}})=
\us{i_{1},\ldots,i_{r}}{{\oplus}}\mu_{i_{1}*}\Om^d_{X_{i_{1}}/{\kap}}\otimes 
\cdots \otimes \mu_{i_{r}*}\Om^d_{X_{i_{r}}/{\kap}}$ and the last sheaf contains 
$\us{i}{\oplus}(\mu_{i*}\Om^d_{X_i/{\kap}})^{\otimes\,r}=
\mu_*(\os{r}{\us{{\cal O}_{X^{(1)}}}{\otimes}}\Om^d_{X^{(1)}/{\kap}})$,
there is a morphism of ${\cal O}_X$-modules:
$$\mu_*(\os{r}{\us{{\cal O}_{X^{(1)}}}{\otimes}}\Om^d_{X^{(1)}/{\kap}}) \lo 
\os{r}{\us{{\cal O}_{X^{}}}{\otimes}}\Lambda^{d}_{X/{\kap}}.\leqno{(4.6.3)}$$
By the argument above, we also have the following morphism of abelian 
groups:
$$\us{i}{\oplus}\Gamma(X_i,(\Om^d_{X_{i}/{\kap}})^{\otimes r}) \lo 
\Gamma(X,(\Lambda^{d}_{X/{\kap}})^{\otimes r}). \leqno{(4.6.4)}$$
We claim that (4.6.3) is an isomorphism on the nonsingular points $X_{\rm 
ns}$ of $X$. Indeed, it suffices to show that
$\mu_*\Om^d_{X^{(1)}/{\kap}} \lo \Lambda^{d}_{X/{\kap}}$ is an isomorphism 
on $X_{\rm ns}$. This morphism is the composite
$$\mu_*\Om^d_{X^{(1)}/{\kap}} \os{\os{\rm Res}{\simeq}}{\longleftarrow} 
{\rm gr}_1^P\tilde{\Lambda}^{d+1}_{X/{\kap}}\os{\subset}{\lo}
\tilde{\Lambda}^{d+1}_{X/{\kap}}/P_0\tilde{\Lambda}^{d+1}_{X/{\kap}}
\os{\os{\rm \theta}{\simeq}}{\longleftarrow}{\Lambda}^{d}_{X/{\kap}}.$$
Locally on $X_{\rm ns}$ we have a system of local parameters 
$t_1, \ldots, t_d$. We may assume that there is a local isomorphism 
$X_{\rm ns} \simeq {\rm Spec}\,\kap[t,t_1,\ldots, t_d]/(t)$.
And we have a local admissible lifting ${\rm Spec}\,W[t, t_1,\ldots, t_d]$ 
of $X_{\rm ns}$ over $W[t]$. By this description $\theta$ is defined by 
$\om \lom \om dt/t$. 
On the other hand the inverse of the Poincar\'{e} residue 
${\rm gr}_1^P\tilde{\Lambda}^{d+1}_{X/{\kap}}\os{\simeq}{\lo}
\mu_*\Om^d_{X^{(1)}/{\kap}}$
is defined by $\om \lom \om dt/t$. 
Hence the composite is the identity on $X_{\rm ns}$.
Since $\Om^d_{X_{i}/{\kap}}$  is 
an invertible ${\cal  O}_{X_{i}}$-module, 
(4.6.3) is an isomorphism on a dense open subset and 
$\kap[x_1,\ldots,\os{\wedge}{x}_i,\ldots,x_{d+1}]$ has no non-zero divisor, 
(4.6.4) is an injective morphism. 
Therefore we have 4).
\parno
5): 5) follows immediately from (4.1.1) by putting $i=0$. 
\end{proof}

\begin{rema}
As in (4.2), even if $\kap$ is any 
field of any characteristic,
there is the following spectral sequence of abelian groups
$$ E_1^{-k, h+k}=H^{h-d}(X^{(k+1)},\Om^{d-k}_{X^{(k+1)}/\kap})(-k) \Lo
H^{h-d}(X,\Lambda_{X/{\kap}}^{d}). $$
Thus 
$p_g^{\rm log}(X;1)=\sum_{k=0}^{d}{\rm dim}_{\kap}E_{\infty}^{-k,k+d}$.
In particular the inequalities (4.6) 1) for the case $n=1$ holds.
We also have 
$p_g^{\rm log}(X;1;r) \geq p_g(X^{(1)};1;r)$ $(\,r\in {\mab Z}_{\geq 
1}\,)$.
Consequently $\kap^{\rm log}(X)\geq {\rm max}\{\kap(X_i) \vert X_i:
\;{\rm an}\; {\rm irreducible}\; {\rm component}\;{\rm of}\; X\}$.
\end{rema}

\section{Dualities of log cohomologies of a simple normal crossing log variety}
In this section we discuss the dualities of various cohomologies of 
a SNCL variety. 
\par
In order to define the weight filtration on the log cohomology of the 
product of two SNCL varieties, we start with 
the invariance of a log cohomology under a  log blow up [FK] (2.2).
By [FK] (2.4) the log etale cohomologies are invariant under the log blow 
ups.
It is well-known that the log crystalline cohomologies are also so. (The 
author heard that the first person who has proved this fact is T.\ Tsuji.)
However the author cannot find a reference for this fact and he 
gives a proof partly suggested by C.\ Nakayama:

\begin{lemm}Let $n$ be a positive integer. 
Let  $Y^{\rm log}$ be a proper fs$(=$fine and saturated$)$ log scheme which 
is log smooth over $S^{\rm log}=(S,{\mab N}\oplus {\cal O}_S^*)$, where $S$ 
is an affine scheme of  finite characteristic $p>0$ with fs log structure.
Let $\pi \col Z^{\rm log} \lo Y^{\rm log}$ be a log blow up along a 
coherent ideal of the log structure on $Y^{\rm log}$.
Then there is a canonical isomorphism $R\Gamma(Y/S_{n})\os{\simeq}{\lo}
R\Gamma(Z/S_{n})$, where $S_n^{\rm log}$ is an affine fs log scheme such that 
$p$ is nilpotent on $S_n$ and $S^{\rm log}=S^{\rm log}_n\us{\mab Z}{\otimes}{\mab F}_p$. 
\end{lemm}
\begin{proof}
By a triangle of crystalline cohomologies (cf.\ [Na1] Appendix) 
we have only to show that
$R\Gamma(Y/S)\os{\simeq}{\lo}R\Gamma(Z/S)$.
Because $\pi$ is a log etale morphism, $\pi^*\Lambda_{Y/S}^i=
\Lambda_{Z/S}^i$.
By the log Hodge-de Rham spectral sequence 
it suffices to show that  
$\Lambda_{Y/S}^i \os{\simeq}{\lo} R\pi_*\pi^*\Lambda_{Y/S}^i$.
The question is local and hence we may assume that 
$\Lambda_{Y/S}^i$ is a finite direct sum of ${\cal O}_Y$; we have only to 
show that 
${\cal O}_Y \os{\simeq}{\lo} R\pi_*{\cal O}_Z$.
Again this question is local.
If $Y$ is a toric variety over a field, 
$\pi_*{\cal O}_Z={\cal O}_Y$, $R^j\pi_*{\cal O}_Z=0$  $(\, j>0\,)$ by [KKMS]
Chap.\ I \S1 Lem.\ 5 (cf.\ loc.\ cit.\ p.50). 
Hence, in this case, $R^j\pi_*{\cal O}_Z$  $(\, j\geq 0\,)$ 
commutes with base change.
By considering a chart on $Y^{\rm log}$, we have
$\pi_*{\cal O}_Z={\cal O}_Y$, $R^j\pi_*{\cal O}_Z=0$  $(\, j>0\,)$
in the general case.  Therefore 
${\cal O}_Y \os{\simeq}{\lo} R\pi_*{\cal O}_Z$.
\end{proof}

\begin{lemm}Let  $Y^{\rm log}$ be an fs log scheme which is log smooth 
over a log point ${\rm Spec}\,\kap^{\rm log}$, where $\kap$ is 
a perfect field  of characteristic $p>0$.
Assume that the underlying scheme $Y$ of $Y^{\rm log}$ is proper.
Let $\pi \col Z^{\rm log} \lo Y^{\rm log}$ be a morphism
such that $Z^{\rm log}$ is a SNCL variety and that the induced morphism  
$\pi^* \col H^h_{{\rm log}{\textrm -}{\rm crys}}(Y/W)\otimes K_0 \os{\simeq}
{\lo} H^h_{{\rm log}{\textrm -}{\rm crys}}(Z/W)\otimes K_0$ by $\pi$ 
is an isomorphism. Then the induced filtration on  
$H^h_{{\rm log}{\textrm -}{\rm crys}}(Y/W)\otimes K_0$ by 
the weight filtration $\{P_{\bul}\}$ on 
$H^h_{{\rm log}{\textrm -}{\rm crys}}(Z/W)\otimes K_0$
is independent of the choice of $Z^{\rm log}$.
\end{lemm}
\begin{proof} (The idea to use the Frobenius weight has appeared in [Na5], 
[Na7].) There exist a finitely generated subring $A$ 
of $\kap$ over ${\mab F}_p$, a proper SNCL schemes ${\cal Y}^{\rm log}$,
${\cal Z}^{\rm log}$ and a morphism $\varPi \col {\cal Z}^{\rm log} 
\lo {\cal Y}^{\rm log}$ over 
$S^{\rm log}=({\rm Spec}\,A, {\mab N}\oplus A^*)$ such that $\varPi
\us{S^{\rm log}}{\times}{\rm Spec}\,\kap^{\rm log}=\pi$.
Indeed the existences of ${\cal Y}^{\rm log}$ and ${\cal Z}^{\rm log}$ 
follow from [NC3] \S2. The existences of $\varPi$ follows from the 
finite generation of the log structure of ${\cal Y}^{\rm log}$.
By [EGA IV-2] (6.12.5)  we can assume that $A$ is a smooth algebra over 
a finite field ${\mab F}_q$. Let $A'$ be a $p$-adically
formally smooth algebra over 
$W({\mab F}_q)$ which is a lifting of $A$.
Endow ${\rm Spf}\,A'$ with  ${\mab N}\oplus A^{'*}$ as 
a log structure and denote by $S^{'{\rm log}}$ the 
resulting log formal scheme over ${\rm Spf}\,W({\mab F}_q)^{\rm log}=
({\rm Spf}\,W({\mab F}_q),{\mab N}\oplus W({\mab F}_q)^*)$. 
$S^{'{\rm log}}$ has a PD-ideal $p{\cal O}_{S^{'}}$.
Take a closed point $s$ of $S$. $s$ is the spectrum of a finite field $\kap_s$. 
We fix a lifting $F_{S^{'}} \col S' \lo S'$ of the Frobenius(=$p$-th power 
morphism) of $S$. 
Then we have the Teichm\"{u}ller lifting ${\cal O}_{S'}\lo W(\kap_s)$ of a morphism
${\cal O}_{S}\lo \kap_s$ [I2] 0.\ 1.3. 
Here, by abuse of notation, we denote the global 
section $\Gamma(S',{\cal O}_{S^{'}})$ (resp.\ $\Gamma(S,{\cal O}_{S})$) by 
${\cal O}_{S^{'}}$ (resp.\ ${\cal O}_{S}$). Let $K(\kap_s)$ be the 
fraction field of $W(\kap_s)$.
$W=W(\kap)$ is an ${\cal O}_{S^{'}}$-algebra by the following composite of 
morphisms  ${\cal O}_{S^{'}}\lo W({\cal O}_{S})\lo W(\kap)$ 
loc.\ cit.\  0.\ (1.3.20).
Endow ${\rm Spf}\, W(\kap_s)$ and $s$
with the inverse images of the log structure 
of $S^{'{\rm log}}$. $F_{S^{'}}$ induces a lifting 
$S^{'{\rm log}} \lo S^{'{\rm log}}$ of the Frobenius  of  
$S^{{\rm log}}$, which is denoted again by $F_{S^{'}}$.
Put  ${\cal Z}_s^{\rm log}:=
{\cal Z}^{\rm log}\us{S^{\rm log}}{\times}s^{\rm log}$.  
By [Na5], shrinking $S$ if necessary,  
$H^h_{{\rm log}{\textrm -}{\rm crys}}({\cal Z}/S')\otimes {\mab Q}$ 
is a free ${\cal O}_{S^{'}}\otimes {\mab Q}$-module. Hence
there are two canonical isomorphisms
$$H^h_{{\rm log}{\textrm -}{\rm crys}}({\cal Z}/S')
\us{{\cal O}_{S'}}\otimes K(\kap_s)\os{\simeq}{\lo}
H^h_{{\rm log}{\textrm -}{\rm crys}}({\cal 
Z}_s/W(\kap_s))\us{W(\kap_s)}{\otimes} K(\kap_s),\leqno{(5.2.1)}$$ 
$$H^h_{{\rm log}{\textrm -}{\rm crys}}({\cal Z}/S')\us{{\cal O}_{S'}}
\otimes K_0\os{\simeq}{\lo}
H^h_{{\rm log}{\textrm -}{\rm crys}}(Z/W)\otimes K_0.\leqno{(5.2.2)}$$ 
Let $\pi' \col  Z^{'{\rm log}} \lo Y^{\rm log}$ and 
$\Pi \col {\cal Z}^{'{\rm log}}\lo {\cal Y}^{\rm log}$ be another schemes as 
in (5.2) above. (Note that we can take the same base scheme $S$ by making an 
extension of a finite field and by taking the product of 
the base schemes for $\Pi$ and $\Pi'$.) Let $K({\mab F}_q)$ be the fraction 
field of $W({\mab F}_q)$.
By (5.1) there are  canonical isomorphisms
$$H^h_{{\rm log}{\textrm -}{\rm crys}}({\cal Z}/S')
\us{W({\mab F}_q)}{\otimes}K({\mab F}_q)
\os{\Pi^{'*}\circ (\Pi^*)^{-1}}{\lo} 
H^h_{{\rm log}{\textrm -}{\rm crys}}({\cal Z}'/S')
\us{W({\mab F}_q)}{\otimes}K({\mab F}_q), \leqno{(5.2.3)}$$
$$H^h_{{\rm log}{\textrm -}{\rm crys}}({\cal Z}_s/W(\kap_s))
\us{W(\kap_s)}{\otimes}K(\kap_s)
\os{\Pi^{'*}\circ (\Pi^*)^{-1}}{\lo} 
H^h_{{\rm log}{\textrm -}{\rm crys}}({\cal Z}'_s/W(\kap_s))
\us{W(\kap_s)}{\otimes}K(\kap_s).\leqno{(5.2.4)}$$
We also have analogous isomorphisms in (5.2.1) and (5.2.2) for 
${\cal Z}'$, ${\cal Z}_s'$, $Z'$.
The isomorphisms in (5.2.1) and (5.2.2) and the analogous isomorphisms 
are compatible with the
weight filtrations on the 
log crystalline cohomologies of ${\cal Z}$, ${\cal Z}_s$, $Z$  and of ${\cal Z}'$, 
${\cal Z}_s'$, $Z'$, respectively [Na7]. Since the weight filtration on 
$H^h_{{\rm log}{\textrm -}{\rm crys}}({\cal Z}_s/W(\kap_s))
\us{W(\kap_s)}{\otimes}K(\kap_s)=
H^h_{{\rm log}{\textrm -}{\rm crys}}({\cal Y}_s/W(\kap_s))
\us{W(\kap_s)}{\otimes}K(\kap_s)$ is the Frobenius weight filtration, 
(5.2.4) is compatible with the weight filtrations.
By [Na7] the weight filtration on 
$H^h_{{\rm log}{\textrm -}{\rm crys}}({\cal Z}/S')
\us{W({\mab F}_q)}{\otimes}K({\mab F}_q)$ is convergent [Na7]. Hence, by 
taking quotients of $H^h_{{\rm log}{\textrm -}{\rm crys}}({\cal Z}'/S')
\us{W({\mab F}_q)}{\otimes}K({\mab F}_q)$ by convergent isocrystals of 
weight filtrations, we see that (5.2.3) is compatible with the weight 
filtrations by [Ogu2, (4.1), (4.3)]. Hence, by (5.2.2), the induced 
filtration on 
$H^h_{{\rm log}{\textrm -}{\rm crys}}(Y/W){\otimes}K$ 
is independent of the choices of 
${\cal Z}$, ${\cal Z}_s$ and $Z$.
Hence (5.2) follows.
\end{proof}

\begin{coro}Let  $Y^{\rm log}$ be an in $(5.2)$.
Let $\pi \col Z^{\rm log} \lo Y^{\rm log}$ be a log blow up along a 
coherent ideal of the log structure on $ Y^{\rm log}$. Assume that $Z^{\rm log}$ 
is a SNCL variety.
Then the induced filtration on  $H^h_{{\rm log}{\textrm -}{\rm crys}}
(Y/W)\otimes K_0$ by the weight filtration on  
$H^h_{{\rm log}{\textrm -}{\rm crys}}(Z/W)\otimes K_0$ is independent of 
the choice of $Z^{\rm log}$.
\end{coro}
\begin{proof}
(5.3) follows from (5.1) and (5.2).
\end{proof}

\begin{rema}The $l$-adic analogue of (5.3) holds by [FK] (2.4) and the 
argument of [NC3] \S2.
\end{rema}

\parno
The following is a  generalization of (4.3):
\begin{coro}Let $\kap$ be a field. Let $Y^{\rm log}$ be as in $(5.3)$.
Then $e_l(Y^{\rm log})=\sum_{i,j\geq 0}(-1)^{i+j}h^{i,j}(Y^{\rm log})$.
\end{coro}
\begin{proof}Let $Z^{\rm log}$ be as in $(5.3)$.
By the proof of (5.1), 
$h^{i,j}(Z^{\rm log})=h^{i,j}(Y^{\rm log})$.
On the other hand, by [FK] (2.4), $h_l(Z^{\rm log})=h_l(Y^{\rm log})$.
(5.5) follows from (4.3).
\end{proof}

\par
Let $X^{\rm log}$ and $Y^{\rm log}$ 
be proper SNCL  varieties of pure dimension $d$ over ${\rm 
Spec}\,\kap^{\rm log}$, where $\kap$ is a field of characteristic $p\geq 0$.
Let $H^{h}_{{\rm log}{\textrm -}{\rm crys}}(X{\times}Y/W) \otimes K_0$ (resp.\ 
$H^{h}_{{\rm log}{\textrm -}{\rm et}}
(\ol{X}{\times}\ol{Y},{\mab Q}_l)\,)$ be the $h$-th 
log crystalline (resp.\ etale) cohomology of 
$X^{\rm log}\us{{\rm Spec}\,\kap^{\rm log}}{\times}Y^{\rm log}$
(resp.\ $\ol{X}^{\rm log}\us{{\rm Spec}\,\kap_{{\rm sep}}^{\rm log}}{\times}
\ol{Y}^{\rm log}$).
By the local description of 
$X^{\rm log}\us{{\rm Spec}\,\kap^{\rm log}}{\times}Y^{\rm log}$, 
there exists a composition of 
log blow ups  $\pi \col 
Z^{\rm log} \lo X^{\rm log}\us{{\rm Spec}\,\kap^{\rm log}}{\times}Y^{\rm log}$ 
such that $Z^{\rm log}/{\rm Spec}\,\kap^{\rm log}$ is a SNCL variety.  
Hence, by (5.3) and (5.4), we can define the weight filtrations $P$ on 
$H^{h}_{{\rm log}{\textrm -}{\rm crys}}(X{\times}Y/W) \otimes K_0$ and 
$H^{h}_{{\rm log}{\textrm -}{\rm et}}(\ol{X}{\times}\ol{Y},{\mab Q}_l)$:
$$P_kH^{h}_{{\rm log}{\textrm -}{\rm crys}}(X{\times}Y/W) \otimes K_0:=
P_kH^{h}_{{\rm log}{\textrm -}{\rm crys}}(Z/W) \otimes K_0,$$
$$P_kH^{h}_{{\rm log}{\textrm -}{\rm et}}(\ol{X}{\times}\ol{Y},{\mab 
Q}_l):=P_kH^{h}_{{\rm log}{\textrm -}{\rm et}}(\ol{Z},{\mab Q}_l).$$

\begin{lemm}
$1)$ Let $k$ be a non-negative integer. 
Assume that $\kap$ is a perfect field of characteristic $p>0$.
Let $H^{h}_{{\rm log}{\textrm -}{\rm crys}}(X{\times}Y/W) \otimes K_0=
\us{h^{'}+h^{''}=h}{\bigoplus}(H^{h^{'}}_{{\rm log}{\textrm -}{\rm crys}}(X/W)
\otimes K_0 )\us{K_{0}}{\otimes}
(H^{h^{''}}_{{\rm log}{\textrm -}{\rm crys}}(Y/W)\otimes K_0)$ be the 
K\"{u}nneth decomposition $[{\rm KK}1]$ $(6.12)$.
Then 
$$\us{h^{'}+h^{''}=h}{\oplus}\us{k'+k^{''}=k}{\Sigma}P_{k^{'}}
H^{h^{'}}_{{\rm log}{\textrm -}{\rm crys}}(X/W)\otimes K_0\otimes 
P_{k^{''}}H^{h^{''}}_{{\rm log}{\textrm -}{\rm crys}}(Y/W)\otimes K_0 
= P_{k}H^{h}_{{\rm log}{\textrm -}{\rm crys}}(X\times Y/W)\otimes K_0.$$
\parno
$2)$ Let $k$, $k'$ be two non-negative integers.  
Assume that $\kap$ is a perfect field of characteristic $p>0$. The cup product 
induces a morphism
$$P_{k}H^{h}_{{\rm log}{\textrm -}{\rm crys}}(X/W)\otimes K_0
\times P_{k^{'}}H^{h^{'}}_{{\rm log}{\textrm -}{\rm crys}}(X/W)\otimes K_0 
{\lo} P_{k+k^{'}}H^{h+h^{'}}_{{\rm log}{\textrm -}{\rm crys}}
(X/W)\otimes K_0.$$
\parno
$3)$ The obvious analogous statements in $1)$ and $2)$ hold
in the $l$-adic case.
\end{lemm}
\begin{proof}1): By the specialization argument in the weight filtration on 
log crystalline cohomology [Na5], [Na7], 
we may assume that $\kap$ is a 
finite field. The yoga of the weight shows (5.6) (O.\ Gabber has advised 
the author to use the yoga).
\parno
2): By the specialization argument in [Na5], [Na7], we see that 
the diagonal embedding $\iota \col X^{\rm log} \os{\subset}{\lo} 
X^{\rm log}
\us{{\rm Spec}\, \kap^{\rm log}}{\times}X^{\rm log}$ induces a morphism of 
log crystalline cohomologies which is  compatible with 
weight filtrations.
Hence 2) follows from 1). (We can also obtain 2) directly by the 
specialization argument in [Na5].) 
\parno 
3): Let $H^{h^{'}}_{{\rm log}{\textrm -}{\rm et}}(\ol{X}{\times}\ol{Y},{\mab Q}_l) =
\us{h^{'}+h^{''}=h}{\bigoplus}
H^{h^{'}}_{{\rm log}{\textrm -}{\rm et}}(\ol{X},{\mab Q}_l) 
\us{{\mab Q}_{l}}{\otimes}
H^{h^{''}}_{{\rm log}{\textrm -}{\rm et}}(\ol{Y},{\mab Q}_l)$ be the 
K\"{u}nneth decomposition $[{\rm NC}1]$ $(6.2)$.
The same proof as that in 1) and 2) works by the specialization argument 
in log etale cohomologies [NC3] \S2.
\end{proof}

\begin{lemm} 
The $p$-adic monodromy operator 
$${\cal N}\col 
H^{r}_{{\rm log}{\textrm -}{\rm crys}}(X{\times}Y/W) \otimes K_0 \lo
H^{r}_{{\rm log}{\textrm -}{\rm crys}}(X{\times}Y/W) \otimes K_0(-1)$$ 
is equal to $\us{s+t=r}\oplus (N^{(s)}\otimes 1 +1\otimes N^{(t)})$, where 
$N^{(s)}\col H^{s}_{{\rm log}{\textrm -}{\rm crys}}(X/W)\otimes K_0 \lo 
H^{s}_{{\rm log}{\textrm -}{\rm crys}}(X/W)(-1)\otimes K_0$ and 
$N^{(t)}\col H^{t}_{{\rm log}{\textrm -}{\rm crys}}(Y/W)\otimes K_0 \lo 
H^{t}_{{\rm log}{\textrm -}{\rm crys}}(Y/W)(-1)\otimes K_0$ are the $p$-adic 
monodromy operators.
\parno
$2)$
The $l$-adic monodromy operator 
$${\cal N}\col 
H^{r}_{{\rm log}{\textrm -}{\rm et}}(\ol{X}{\times}\ol{Y},{\mab Q}_l)  \lo
H^{r}_{{\rm log}{\textrm -}{\rm et}}(\ol{X}{\times}\ol{Y},{\mab Q}_l) (-1)$$ 
is equal to $\us{s+t=r}\oplus(N^{(s)}\otimes 1 +1\otimes N^{(t)})$, where 
$N^{(s)}\col H^{s}_{{\rm log}{\textrm -}
{\rm et}}(\ol{X},{\mab Q}_l)  \lo 
H^{s}_{{\rm log}{\textrm -}{\rm et}}(\ol{X},{\mab Q}_l)(-1)$ 
and $N^{(t)}\col H^{t}_{{\rm log}{\textrm -}
{\rm et}}(\ol{Y},{\mab Q}_l)  \lo 
H^{t}_{{\rm log}{\textrm -}{\rm et}}(\ol{Y},{\mab Q}_l)(-1)$ are the 
$l$-adic monodromy operators.
\end{lemm}
\begin{proof}
1): Let us recall the definition of the $p$-adic monodromy operator [HK] (3.5):
let $L$ be the log structure of the standard 
log point ${\rm Spec}\,\kap^{\rm log}$.
Let $D_n^{\rm log}$ be the log PD envelope of ${\rm Spec}\,\kap^{\rm log}$ in 
${\rm Spec}\,W_n^{\rm log}\us{W_{n}}{\times}{\rm Spec}\,W_n^{\rm log}$.
Let $p_i \col D_n^{\rm log} \lo {\rm Spec}\,W_n^{\rm log}$ be the $i$-th 
projection. Let $e$ be any section of the log structure 
${\rm Spec}\,W_n^{\rm log}$ such that $e$ goes to $1$ by a map 
$W_n(L) /W_n^* \os{\simeq}{\lo} {\mab N}$. Put $u:=\pi_1^*(e)
\pi_2^*(e)^{-1}$. Then 
$D_n\simeq {\rm Spec}\,W_n\langle u-1 \rangle$.
By the K\"{u}nneth decomposition,
$R\Gamma((X\times Y/W_n)^{\rm log}_{\rm crys},{\cal O})=
R\Gamma((X/W_n)^{\rm log}_{\rm crys},{\cal O})\us{W_{n}}{\os{\mab L}{\otimes}} 
R\Gamma((Y/W_n)^{\rm log}_{\rm crys},{\cal O})$.
Hence ${\mab L}p_1^*R\Gamma((X\times Y/W_n)^{\rm log}_{\rm crys},{\cal O})
={\mab L}p_1^*R\Gamma((X/W_n)^{\rm log}_{\rm crys},{\cal O})
\us{W_{n}}{\os{\mab L}{\otimes}} 
{\mab L}p_1^*R\Gamma((Y/W_n)^{\rm log}_{\rm crys},{\cal O})\simeq
{\mab L}p_2^*R\Gamma((X/W_n)^{\rm log}_{\rm crys},{\cal O})
\us{W_{n}}{\os{\mab L}{\otimes}} 
{\mab L}p_2^*R\Gamma((Y/W_n)^{\rm log}_{\rm crys},{\cal O})= 
\us{i,j\in {\mab N}}{\bigoplus}(u-1)^{[i]}\otimes 
R\Gamma((X/W_n)^{\rm log}_{\rm crys},{\cal O})\us{W_{n}}{\os{\mab L}{\otimes}}
(u-1)^{[j]}\otimes 
R\Gamma((Y/W_n)^{\rm log}_{\rm crys},{\cal O}).$
By considering the ``coefficients'' of $(u-1)^{[1]}$, we see that ${\cal N}=
\us{s+t=r}\oplus(N^{(s)}\otimes 1 +1\otimes N^{(t)})$.
\parno
2): Let $T$ be a generator of ${\mab Z}_l(1)$ with dual $\check{T}$. Then
${\cal N}=\log(T\otimes T)\otimes \check{T} =\log(T\otimes1)(1\otimes T)
\otimes \check{T}= \{\log(T\otimes 1)+\log
(1\otimes T)\}\otimes \check{T}=\us{s+t=r}\oplus(N^{(s)}\otimes 1 +1\otimes N^{(t)})$.
\end{proof}

\begin{lemm}Let $k$ be a non-negative integer. 
\parno
$1)$ Assume that $\kap$ is a perfect field of characteristic $p>0$.
Let $M_{\bul}$ be the monodromy 
filtrations on $H^{h+h^{'}}_{{\rm log}{\textrm -}{\rm crys}}
(X\times Y/W)\otimes K_0$,
$H^{h}_{{\rm log}{\textrm -}{\rm crys}}(X/W)\otimes K_0$ and 
$H^{h^{'}}_{{\rm log}{\textrm -}{\rm crys}}(Y/W)\otimes K_0$ shifted by 
$h+h^{'}$, $h$, $h^{'}$ $[{\rm SZ}]$ $\S1$ $(2.4)$, respectively. Then 
$$\us{h^{'}+h^{''}=h}{\oplus}\us{k^{'}+k^{''}=k}{\Sigma}
M_{k^{'}}H^{h^{'}}_{{\rm log}{\textrm -}{\rm crys}}(X/W)\otimes K_0\otimes 
M_{k^{''}}H^{h^{''}}_{{\rm log}{\textrm -}{\rm crys}}(Y/W)\otimes K_0 
= M_{k}
H^{h}_{{\rm log}{\textrm -}{\rm crys}}(X\times Y/W)\otimes K_0.$$
\parno
$2)$ Let $k$, $k'$ be two non-negative integers. 
Assume that $\kap$ is a perfect field of characteristic $p>0$. The cup product 
induces a morphism
$$M_{k}H^{h}_{{\rm log}{\textrm -}{\rm crys}}(X/W)\otimes K_0
\times M_{k^{'}}H^{h^{'}}_{{\rm log}{\textrm -}{\rm crys}}(X/W)\otimes K_0 
{\lo} M_{k+k^{'}}H^{h+h^{'}}_{{\rm log}{\textrm -}{\rm crys}}
(X/W)\otimes K_0.$$
\parno
$3)$ The obvious analogous statements in $1)$ and $2)$ hold
in the $l$-adic case.
\end{lemm}
\begin{proof}
(5.8) 1) follows from (5.7) and [D2] (1.6.9) (ii).
2): Since the diagonal embedding $\iota \col X^{\rm log} \os{\subset}{\lo} 
X^{\rm log}
\us{{\rm Spec}\, \kap^{\rm log}}{\times}X^{\rm log}$ is a morphism over ${\rm 
Spec}\,\kap^{\rm log}$, $\iota^*$ is compatible with 
the monodromies for  $X^{\rm log}$ and 
$X^{\rm log}
\us{{\rm Spec}\,\kap^{\rm log}}{\times}X^{\rm log}$.
Hence $\iota^*$ induces a morphism 
$M_kH^{h}_{{\rm log}{\textrm -}{\rm crys}}
(X\times X/W)\otimes K_0 \lo M_kH^{h}_{{\rm log}{\textrm -}{\rm crys}}
(X/W)\otimes K_0$ by [SZ] (2.3) and 2) follows.
\end{proof}

\begin{coro}
If $(3.0.2;\star)$ $(\,\star=p,l\,)$ holds for $X^{\rm log}$ and 
$Y^{\rm log}$, then  
$(3.0.2;\star)$  holds for $X^{\rm log}\us{{\rm Spec}\,\kap^{\rm 
log}}{\times}Y^{\rm log}$.
Conversely, if there exists  a positive integer $n$ such that 
$(3.0.2;\star)$  holds for $n$-times product $(X^{\rm log})^n$, 
then $(3.0.2;\star)$  holds for $X^{\rm log}$. 
\end{coro}
\begin{proof}
It suffices to show the latter statement. For simplicity of the notation, we 
prove this for the case $n=2$. We consider only the $p$-adic case.
Let us consider the direct factor $H^{h}_{{\rm log}{\textrm -}{\rm crys}}
(X/W)\otimes K_0 \otimes H^{h}_{{\rm log}{\textrm -}{\rm crys}}
(X/W)\otimes K_0$ in $H^{2h}_{{\rm log}{\textrm -}{\rm crys}}
(X\times X/W)\otimes K_0$.
The proof follows from the following 
observation on linear algebra. Let $U$  be a finite-dimensional 
vector space with increasing filtrations $\{E_i\}_{i\in {\mab N}}$ and 
$\{F_i\}_{i\in {\mab N}}$ of subvector space. 
We claim that, if $\Sigma_{i+j=k}E_i\otimes E_j=
\Sigma_{i+j=k}F_i\otimes F_j$ $(\,\forall k\,)$ in the vector space 
$U\otimes U$,  then $E_i=F_i$ $(\,\forall i\,)$. We may assume 
that $U\not=0$ and the filtrations above are exhaustive. 
The claim follows by induction; indeed, let $r$ be the 
least integer such that $E_r\not=0$. Then $r$ is also the 
least integer such that $F_r\not=0$. Indeed, let $s$ be the 
least integer such that $F_s\not=0$. We may assume that $s\leq r$.
If $s<r$, then $0=F_s\otimes F_s$ and this is a contradiction.
For each $i$, let us take complementary 
subspaces: $E_i=E_{i-1}\oplus E_{i}'$ and $F_i=F_{i-1}\oplus F_{i}'$.
Then the assumption above is equivalent to 
$\oplus_{i+j\leq k}E'_i\otimes E'_j=
\oplus_{i+j \leq k}F'_i\otimes F'_j.$ 
We have only to  show  that $E'_i=F'_i$ $(\,\forall i\,)$.
First we have $E'_r\otimes E'_r=F'_r\otimes F'_r$ and thus $E'_r=F'_r$. 
Indeed, for example, assume that $E'_r\not\subset F'_r$. 
Then there exists a vector 
$v \in F'_r\setminus E'_r$. 
Then it is easy to show that 
$v\otimes v\not\in E'_r\otimes E'_r$. 
Hence $E'_r=F'_r$.
Assume that $E'_i=F'_i$ $(\, r\leq \forall i\leq k-1\,)$.
Then $\oplus_{i+j= k+r}E'_i\otimes E'_j=
\oplus_{i+j = k+r}F'_i\otimes F'_j$ and hence $(E'_k\otimes E'_r)\oplus 
(E'_r\otimes E'_k)=(F'_k\otimes E'_r)\oplus (E'_r\otimes F'_k)$. Let us take a
vector $x\in E'_k$ and a non-zero vector $u\in E'_r$. Then there exists 
a vector $y\in F'_k\otimes E'_r$ and $z \in E'_r\otimes F'_k$ such that 
$x\otimes u-y=z$.
Since $U\otimes U=\us{i}{\oplus}(U\otimes F'_i)$, $z=0$.
Hence $x\otimes u \in F'_k\otimes E'_r$.   If $x\not\in F'_k$, then 
$x\otimes u \not\in F'_k\otimes E'_r$ because 
$U\otimes E'_r=\us{i}{\oplus}F'_i\otimes E'_r$.
This is a contradiction.
\end{proof}
\par
Next we consider the log Poincar\'{e} duality of Hyodo-Tsuji [Hy2, (3.7)], 
[TT2, (5.6)] 
and that of Nakayama [NC1] (0.1):
$$ H^h_{{\rm log}{\textrm -}{\rm crys}}(X/W_n)\otimes
H^{2d-h}_{{\rm log}{\textrm -}{\rm crys}}(X/W_n) \lo 
H^{2d}_{{\rm log}{\textrm -}{\rm crys}}(X/W_n)=W_n(-d),$$
$$ H^h_{{\rm log}{\textrm -}{\rm et}}(\ol{X}, {\mab Z}/l^n)\otimes
H^{2d-h}_{{\rm log}{\textrm -}{\rm et}}(\ol{X}, {\mab Z}/l^n) \lo 
H^{2d}_{{\rm log}{\textrm -}{\rm et}}(\ol{X}, {\mab Z}/l^n)={\mab Z}/l^n(-d).$$

\begin{prop}
$1)$ 
$P_{2d-k-1}H^{2d-h}_{{\rm log}{\textrm -}{\rm crys}}(X/W)(d)\otimes K_0 = 
(P_kH^h_{{\rm log}{\textrm -}{\rm crys}}(X/W)\otimes K_0)^{\perp}$. 
\parno
$2)$ $P_{2d-k-1}H^{2d-h}_{{\rm log}{\textrm -}{\rm et}}(\ol{X}, {\mab Q}_l)(d) 
= P_kH^h_{{\rm log}{\textrm -}{\rm et}}(\ol{X}, {\mab Q}_l)^{\perp}.$
\parno
$3)$ There is the following perfect pairing
$${\rm gr}^P_{2d-k}H^{2d-h}_{{\rm log}{\textrm -}{\rm crys}}(X/W)\otimes K_0
\otimes {\rm gr}^P_{k}H^{h}_{{\rm log}{\textrm -}{\rm crys}}(X/W)\otimes K_0
\lo K_0(-d).$$
\parno
$4)$ There is the following perfect pairing
$${\rm gr}^P_{2d-k}H^{2d-h}_{{\rm log}{\textrm -}{\rm et}}(\ol{X}, {\mab Q}_l) 
\otimes {\rm gr}^P_{k}H^{h}_{{\rm log}{\textrm -}{\rm et}}(\ol{X}, {\mab Q}_l) 
\lo {\mab Q}_l(-d).$$
\end{prop}
\begin{proof}
Since $P_{2d-1}H^{2d}_{{\rm log}{\textrm -}{\rm crys}}(X/W)\otimes K_0=0$, 
we see that
$P_{2d-k-1}H^{2d-h}_{{\rm log}{\textrm -}{\rm crys}}(X/W)\otimes K_0(d) \subset 
(P_kH^h_{{\rm log}{\textrm -}{\rm crys}}(X/W)\otimes K_0)^{\perp}$ by (5.6).
By the proof of [Mok] 4.12, $E_{2}^{k, h+k}$ and 
$E_{2}^{-k,2d-h-k}$ are dual. By counting the dimensions of the both hand 
of (5.10), 1) follows. The proof of 2) is the same. 3) (resp.\ 4)) follows from 1)
(resp.\ 2)).
\end{proof}

We like to conjecture the following:
\bigskip
\parno
{\bf Conjecture.}
\parno
$1)$ $P_{2d-k-1}H^{2d-h}_{{\rm log}{\textrm -}{\rm crys}}(X/W_n)(d) =
P_kH^h_{{\rm log}{\textrm -}{\rm crys}}(X/W_n)^{\perp}
\quad (\,n\in {\mab N}\,).$
\parno
$2)$ $P_{2d-k-1}H^{2d-h}_{{\rm log}{\textrm -}{\rm et}}(\ol{X}, {\mab Z}/l^n)(d) 
= P_kH^h_{{\rm log}{\textrm -}{\rm et}}(\ol{X}, {\mab Z}/l^n)^{\perp}
\quad (\,n\in {\mab N}\,).$
\parno
$3)$ There is the following perfect pairing
$${\rm gr}^P_{2d-k}H^{2d-h}_{{\rm log}{\textrm -}{\rm crys}}(X/W_n)
\otimes {\rm gr}^P_{k}H^{h}_{{\rm log}{\textrm -}{\rm crys}}(X/W_n)
\lo W_n(-d) \quad (\,n\in {\mab N}\,).$$
\parno
$4)$ There is the following perfect pairing
$${\rm gr}^P_{2d-k}H^{2d-h}_{{\rm log}{\textrm -}{\rm et}}(\ol{X}, {\mab Z}/l^n) 
\otimes {\rm gr}^P_{k}H^{h}_{{\rm log}{\textrm -}{\rm et}}(\ol{X}, {\mab Z}/l^n) 
\lo {\mab Z}/l^n(-d) \quad (\,n\in {\mab N}\,).$$

\bigskip
\parno
By (4.1.1) we have $H^d(X,W_n\Lam_{X}^{d})=E_2^{0,2d}(d;n)=
{\rm Coker}(H^{2d-2}_{\rm crys}(X^{(2)}/W_n)(-1) \lo  
H^{2d}_{\rm crys}(X^{(1)}/W_n))$, which is the dual of 
${\rm Ker}(H^{0}_{\rm crys}(X^{(1)}/W_n) \lo  
H^{0}_{\rm crys}(X^{(2)}/W_n))(d)=H^{0}_{{\rm log}{\textrm -}{\rm 
crys}}(X/W_n)(d)=W_n(d)$ (cf.\ [Mok] 4.15 (i)). Hence we have 
$H^d(X,W_n\Lam_{X}^{d})=W_n(-d)$. The cup product 
induces a morphism
$$H^h(X,W_n\Lam_{X}^{i}) \times H^{d-h}(X,W_n\Lam_{X}^{d-i}) \lo 
H^d(X,W_n\Lam_{X}^{d})=W_n(-d).$$
We also make the following conjecture:
\bigskip
\parno
{\bf Conjecture.}
Let $P$ be  the weight filtration $(4.1.3)$. Then
\parno
$1)$ 
$$(P_{k}H^h(X,W_n\Lam_{X}^{i}))^{\perp}=
P_{2d-k-1}H^{d-h}(X,W_n\Lam_{X}^{d-i})(d).$$
\parno
$2)$ There is a perfect pairing of $W_n$-modules$:$
$${\rm gr}^P_{k}H^h(X,W_n\Lam_{X}^i) \times {\rm 
gr}^P_{2d-k}H^{d-h}(X,W_n\Lam_{X}^{d-i}) \lo W_n(-d).$$

\begin{rema} 
It has been shown in [Na3] (cf.\ [Hy2] (3.7)) that there is a perfect pairing:
$$H^h(X,W_n\Lam_{X}^{i}) \times H^{d-h}(X,W_n\Lam_{X}^{d-i}) \lo W_n(-d)
\leqno{(5.11.1)}$$
$(5.11.1)$ for the case  $n=1$ is 
nothing but a special case of Tsuji's log Serre duality [TT2, (2.21)].
\end{rema}

\section{$p$-adic and $l$-adic generalized Clemens-Schmid exact sequences}
Let $X^{\rm log}/{\rm 
Spec}\,\kap^{\rm log}$ be a proper SNCL  variety of pure 
dimension $d$ over a field of characteristic $p\geq 0$.
Let $n$ be a positive integer or $\infty$. As in \S4 we mean 
$W_{\infty}=W$.
Let $\nu_n \col W_nA^{\bul}_X \lo W_nA^{\bul}_X$ be the canonical morphism 
which has been defined in [Mok] 3.13. 
\par
Let $e$ be a positive integer.
In this section we investigate ${\rm Ker}\, \nu_n^e$ and ${\rm Coker}\, \nu_n^e$.
By an easy calculation we see that $({\rm Ker}\, \nu_n^e)^{i,j}=
P_{j+e}W_n\tilde{\Lam}_X^{i+j+1}/P_{j}W_n\tilde{\Lam}_X^{i+j+1}$
(cf.\ [Ch] (1.8)).  The induced weight filtration on ${\rm Ker}\, 
\nu_n^e$ from that on $W_nA^{\bul}_X$ is:
\begin{align}
P_k({\rm Ker}\, \nu_n^e) &=( \cdots \lo ((P_{2j+k+1}\cap
P_{j+e})W_n\tilde{\Lam}_X^{i+j+1}+P_{j}W_n\tilde{\Lam}_X^{i+j+1})
/P_{j}W_n\tilde{\Lam}_X^{i+j+1}\lo \cdots )_{i,j\geq 0}. \notag 
\end{align}  
Hence
$$P_k({\rm Ker}\, \nu_n^e) = \left\{
\begin{array}{ll} ( \cdots \lo
P_{j+e}W_n\tilde{\Lam}_X^{i+j+1}/P_{j}W_n\tilde{\Lam}_X^{i+j+1}\lo 
\cdots )_{j>-k+e-1, \,i,j\geq 0},\\ 
( \cdots \lo P_{2j+k+1}W_n
\tilde{\Lam}_X^{i+j+1}/P_{j}W_n\tilde{\Lam}_X^{i+j+1}\lo 
\cdots )_{-k \leq j\leq-k+e-1,\, i,j\geq 0}. 
\end{array}\right.$$
By [Mok] 3.7 (cf.\ [Mok] 3.22) we have
$${\rm gr}^P_k({\rm Ker}\, \nu_n^e) = \us{-k \leq j\leq -k+e-1,\, j\geq 0}
{\bigoplus}W_n\Om_{X^{(2j+k+1)}}^{\bul}[-2j-k](-j-k). $$
Therefore we 
have a spectral sequence for $n \in {\mab N}_{>0}\cup \{ \infty \}$:
$$ E_1^{-k, h+k}({\rm Ker}\, \nu_n^e)=
\us{-k \leq j\leq -k+e-1, \,j\geq 0}{\bigoplus}
H^{h-2j-k}_{\rm crys}(X^{(2j+k+1)}/W_n)(-j-k) 
\Lo
H^{h}(X,{\rm Ker}\, \nu_n^e). 
\leqno{(6.0.1;p)}$$
We take the weight filtration $P$ of $H^{h}(X,{\rm Ker}\, \nu_n^e)$ as follows:
${\rm gr}_j^PH^{h}(X,{\rm Ker}\, \nu_n^e)=
E_{\infty}^{h-j, j}({\rm Ker}\, \nu_n^e)$. 
By [Ch] (3.8), $H^{h}(X,{\rm Ker}\, \nu_{\infty})\otimes K_0 =H^h_{\rm 
rig}(X/K_0)$. Hence $(6.0.1;p)\us{W}{\otimes}K_0$ for the case $n=\infty$ and 
$e=1$ is the $p$-adic analogue of the classical 
spectral sequences which induces the mixed Hodge structures on the 
singular cohomologies of a SNC variety over ${\mab C}$ (cf.\ [Cl], [Morr] \S1). 
On the other hand, by the easy description of ${\rm Coker}\, \nu_n^e$ 
(cf.\ [Z] (7.5), (7.6), [Ch] p.\ 167), we 
have the following spectral sequence for $n \in {\mab N}_{>0}\cup \{ \infty \}$:
$$ E_1^{-k, h+k}({\rm Coker}\, \nu_n^e)=
\us{0\leq j\leq e-1,\, -k \leq j}{\bigoplus}
H^{h-2j-k}_{\rm crys}(X^{(2j+k+1)}/W_n)(-j-k) 
\Lo
H^{h}(X,{\rm Coker}\, \nu_n^e). 
\leqno{(6.0.2;p)}$$
We take the weight filtration $P$ of $H^{h}(X,{\rm Coker}\, \nu_n^e)$ as follows:
${\rm gr}_j^PH^{h}(X,{\rm Coker}\, \nu_n^e)=
E_{\infty}^{h-j, j}({\rm Coker}\, \nu_n^e)$. 
As in [Ch] (4.9) we have the following exact sequence
$$0 \lo {\rm Ker}\, \nu_{n}^e \lo W_nA_X \os{\nu_{n}^e}{\lo}  W_nA_X(-e) \lo
{\rm Coker}\, \nu_{n}^e(-e) \lo 0.$$
Hence we obtain the following $p$-{\it adic} {\it generalized Clemens-Schmid 
sequence}, which is compatible with the weight filtrations 
and the Frobeniuses$:$
$$\cdots \lo H^{h}(X,{\rm Ker}\, \nu_{n}^e)\lo H^{h}_{{\rm log}{\textrm 
-}{\rm crys}}(X/W_n)\os{\nu_{n}^e}{\lo}
 \leqno{(6.0.3;p)}$$
$$H^{h}_{{\rm log}{\textrm -}{\rm crys}}(X/W_n)(-e)
\lo H^{h}(X,{\rm Coker}\, \nu_{n}^e)(-e) \lo H^{h+2}(X,{\rm Ker}\, 
\nu_{n}^e) \lo \cdots.$$

By the same argument and the proof of [NC3, (1.8.3)], we have the following: 
$$ E_1^{-k, h+k}({\rm Ker}\, \nu_n^e)=
\us{-k \leq j\leq -k+e-1, \,j\geq 0}{\bigoplus}
H^{h-2j-k}_{\rm et}(\ol{X}^{(2j+k+1)},{\mab Z}/l^n)(-j-k) 
\Lo
H^{h}_{\rm et}(\ol{X},{\rm Ker}\, \nu_n^e), 
\leqno{(6.0.1;l)}$$
$$ E_1^{-k, h+k}({\rm Coker}\, \nu_n^e)=
\us{0\leq j\leq e-1,\, -k \leq j}{\bigoplus}
H^{h-2j-k}_{\rm et}(\ol{X}^{(2j+k+1)},{\mab Z}/l^n)(-j-k) 
\Lo
H^{h}_{\rm et}(\ol{X},{\rm Coker}\, \nu_n^e). 
\leqno{(6.0.2;l)}$$
Indeed, let $P$ be the weight filtraion on the $l$-adic Steenbrink 
complex and let the other notations be as in [loc.\ cit.].
Then, as in the $p$-adic case, 
$$P_k({\rm Ker}\, \nu_n^e) = \left\{
\begin{array}{ll} (  \cdots \lo (\tau_{2j+k+1}L(j+1))^{i+j+1}/
(\tau_{j}L(j+1))^{i+j+1}\lo 
\cdots )_{-k \leq j\leq-k+e-1,\, i,j\geq 0}. 
\end{array}\right.$$
Hence 
\begin{align*}
{\rm gr}_k({\rm Ker}\, \nu_n^e)& = \us{-k \leq j\leq-k+e-1,\, j\geq 
0}{\bigoplus}{\cal H}^{2j+k+1}(L)(j+1)[-2j-k-1+1] \\
{} &=\us{-k \leq j\leq-k+e-1,\, j\geq 
0}{\bigoplus}R^{2j+k+1}\eps_*(L)(j+1)[-2j-k] \\
{} & = \us{-k \leq j\leq-k+e-1,\, j\geq 
0}{\bigoplus}{\mab Z}/l^n_{\ol{X}^{2j+k+1}}(j+1-(2j+k+1))[-2j-k].
\end{align*}

Thus $(6.0.1;l)$ follows; the proof of $(6.0.2;l)$ is the same.
\par
We also obtain the following $l$-{\it adic} {\it generalized Clemens-Schmid 
sequence}, which is compatible with the weight filtrations 
and the Galois actions$:$
$$\cdots \lo H^{h}_{\rm et}
(\ol{X},{\rm Ker}\, \nu_{n}^e)\lo H^{h}_{{\rm log}{\textrm 
-}{\rm et}}(\ol{X},{\mab Z}/l^n)\os{\nu_{n}^e}{\lo}
\leqno{(6.0.3;l)}$$
$$H^{h}_{{\rm log}{\textrm -}{\rm et}}(\ol{X},{\mab Z}/l^n)(-e)
\lo H^{h}_{\rm et}(\ol{X},{\rm Coker}\, \nu_{n}^e)(-e) \lo 
H^{h+2}_{\rm et}(\ol{X},{\rm Ker}\, \nu_{n}^e) \lo \cdots.$$

\begin{rema}
1) In the introduction of [Ch] it is conjectured that the sequence 
$$H^{h}(X,{\rm Ker}\, \nu_{\infty})\otimes K_0\lo H^{h}_{{\rm log}{\textrm 
-}{\rm crys}}(X/W)\otimes K_0\os{\nu_{\infty}}{\lo}
H^{h}_{{\rm log}{\textrm -}{\rm crys}}(X/W)\otimes K_0 \leqno{(6.1.1)}$$ 
is exact for a proper SNCL variety $X^{\rm log}$.
However this does not hold in general. The counter example has been given 
in [Na6] (cf.\ [Cl] p.\ 229). We must assume the projectiveness of $X$ for 
showing the 
exactness of  (6.1.1).
In loc.\ cit.\ we have shown that, if  $X^{\rm log}$ is a projective SNCL 
variety of pure dimension $d$,
$$0\lo H^{1}(X,{\rm Ker}\, \nu_{\infty})\otimes K_0\lo H^{1}_{{\rm log}{\textrm 
-}{\rm crys}}(X/W)\otimes K_0\os{\nu_{\infty}}{\lo}
H^{1}_{{\rm log}{\textrm -}{\rm crys}}(X/W)\otimes K_0$$ 
and 
$$  H^{2d-1}_{{\rm log}{\textrm 
-}{\rm crys}}(X/W)\otimes K_0\os{\nu_{\infty}}{\lo}
H^{2d-1}_{{\rm log}{\textrm -}{\rm crys}}(X/W)\otimes K_0
\lo H^{2d-1}(X,{\rm Coker}\, \nu_{\infty})(-1)\otimes K_0 \lo 0$$ 
are exact sequences (cf.\ [Mok] 5.4). In [Na6] we have also shown the $l$-adic 
analogue of the above.
\parno
2) Consider the case $n=\infty$ in $(6.0.1;p)$, $(6.0.2;p)$ and $(6.0.3;p)$. 
By [Na7], $(6.0.1;p)$ and $(6.0.2;p)$ degenerate at 
$E_2$ modulo torsion for the case $n=\infty$.
By loc.\ cit.,\ $(6.0.3;p)$ in this case is 
strictly compatible with weight filtrations modulo torsion. 
Hence, if $(3.0.2;p)$ holds, then $(6.0.3;p)$ 
is exact modulo torsion for $n=\infty$ (cf.\ [Z] (7.5), (7.6), [Ch]).
\parno
3) By the work of Nakayama [NC3], $(6.0.1;l)$ and $(6.0.2;l)$ degenerate at 
$E_2$ modulo torsion for the case $n=\infty$, and $(6.0.3;l)$ for $n=\infty$ 
is strictly compatible with weight filtrations. Hence $(3.0.2;l)$ implies
that $(6.0.3;l)$ for $n=\infty$ is exact modulo torsion. 
\end{rema}

The following is better than (3.6).
\begin{prop}
$1)$ Assume that $(3.0.2;p)$ holds.  Then $N^e=0$ on 
$H^{h}_{{\rm log}{\textrm -}{\rm crys}}(X/W)\otimes K_0$ if and only if
$E_{2}^{h,0}({\rm Ker}\, \nu_{\infty}^e)\otimes K_0=
E_{2}^{h-1,1}({\rm Ker}\, \nu_{\infty}^e)\otimes K_0=
\cdots =E_2^{e,h-e}({\rm Ker}\, \nu_{\infty}^e)\otimes K_0=0$.
\parno
$2)$ Assume that $(3.0.2;l)$ holds. Then $N^e=0$ on 
$H^{h}_{{\rm log}{\textrm -}{\rm et}}(\ol{X},{\mab Q}_l)$ if and only if
$E_2^{h,0}({\rm Ker}\, \nu_{\infty}^e)\otimes {\mab Q}_l=
E_2^{h-1,1}({\rm Ker}\, \nu_{\infty}^e)\otimes {\mab Q}_l=
\cdots =E_2^{e,h-e}({\rm Ker}\, \nu_{\infty}^e)\otimes {\mab Q}_l=0$.
\end{prop}
\begin{proof}
1) By $(6.0.2;p)$ the superscript of the weight filtration of 
$H^{h-2}(X,{\rm Coker}\, \nu_{\infty}^e)(-e)\otimes K_0$ is greater than or 
equal to $h-2-(e-1)+2e=h-1+e$.
By (3.6), $N^e=0$ if and only if $P_{h-e}H^{h}_{{\rm log}{\textrm 
-}{\rm crys}}(X/W)\otimes K_0=0$. 
By $(6.0.3;p)$ and the strict compatibility of the weight filtrations, 
this is equivalent to 
$P_{h-e}H^{h}(X,{\rm Ker}\, \nu_{\infty}^e)\otimes K_0=0$. Hence 1) follows.
\parno
2) By [Na4], ${\rm Ker}(\nu^e \col 
H^{h}_{{\rm log}{\textrm -}{\rm et}}(\ol{X},{\mab Q}_l) \lo 
H^{h}_{{\rm log}{\textrm -}{\rm et}}(\ol{X},{\mab Q}_l)(-e))=
{\rm Ker}(N^e \col 
H^{h}_{{\rm log}{\textrm -}{\rm et}}(\ol{X},{\mab Q}_l) \lo 
H^{h}_{{\rm log}{\textrm -}{\rm et}}(\ol{X},{\mab Q}_l)(-e))$ (the proof is 
easy). By using $(6.0.3;l)$, the proof is the same as 
that in 1).
\end{proof}

It is easy to check that  $E_1^{k, 2d-h-k}({\rm Coker}\, \nu_n^e)$  
is the dual of $E_1^{-k, h+k}({\rm Ker}\, \nu_n^e)(d)$ $(\,\forall n\,)$. 
As in the proof of 
[Mok] 4.15, it can be shown that  $E_2^{k, 2d-h-k}({\rm Coker}\, \nu_n^e)$  
is the dual of $E_2^{-k, h+k}({\rm Ker}\, \nu_n^e)(d)$. (Note that $W_n$ is 
an injective module over itself.)
It is natural to make the following conjecture.
\bigskip
\parno
{\bf Conjecture.} 
\parno
1) $E_r^{k, 2d-h-k}({\rm Coker}\, \nu_n^e)$  
is the dual of $E_r^{-k, h+k}({\rm Ker}\, \nu_n^e)(d)$ for all $r$ and $n$. 
\parno
2) $H^{h}(X,{\rm Coker}\, \nu_n^e)$ is the dual of
$H^{2d-h}(X,{\rm Ker}\, \nu_n^e)(d)$ for all $n$.

\section{Geometric genus criterion}
In this section we prove a generalized 
geometric genus criterion (cf.\ [Ku] (2.7) and [Morr] \S6).
That is to say, we  investigate the 
relationship between $p_g^{\rm log}(X;n)$ (see \S4 for the definition) and 
the monodromy  operator under certain conditions. 
When we treat the case $n=\infty$, it 
is better to consider a relationship between the monodromy operator and 
$H^d(X,W{\cal O}_X)$ instead of $H^0(X,W\Lam_X^d)$.
\par
For the proof of (7.2) 2) below we need the following lemma:
\begin{lemm}
Let ${\kap}$ be a perfect field  of  characteristic $p>0$.
\parno
$1)$ Let $\al \col L\lo M$ be a morphism of ordinary $F$-crystals over 
${\kap}$.
Then ${\rm Ker}\,\al$ and ${\rm Im}\,\al$ are ordinary.
\parno
$2)$ Let $0\lo L \lo M $
be an exact sequence of  $F$-crystals over ${\kap}$. 
Put $N={\rm Coker}\,(L\lo M)$ and let $N_{\rm free}$ be the free 
part of the $W$-module $N$.
If $M$ and $L$ are ordinary, then $N_{\rm free}$ is ordinary and
there is an isomorphism $M\simeq L\oplus N_{\rm free}$ of $F$-crystals.
\end{lemm}
\begin{proof}We may assume that $\kap$ is algebraically closed.
\parno
1): First we show that ${\rm Ker}\,\al$ is ordinary.
Let $L=\us{0\leq j \leq g}{\oplus}U_j(-j)$ (resp.\ $M=
\us{0\leq j \leq g}{\oplus}V_j(-j)$) be the 
Newton-Hodge decomposition [Kat2] (1.6.1) ([DI2] 
(1.3.4)), where $U_j$ and $V_j$ are unit root $F$-crystals (possibly 0).
By the existence of the Frobenius fixed basis of a unit root 
$F$-crystal [Kat1] (2.1.2), [DI2] (1.2.2), we see that
$\al(U_j(-j)) \subset V_j(-j)$.
Thus ${\rm Ker}\,\al =\us{0\leq j \leq g}{\oplus}
{\rm Ker}(\al\vert_{U_{j}(-j)})$.
Hence we may assume that $j=g=0$. In this case, since the Hodge slopes of $L$ 
are $0$, those of  ${\rm Ker}\,\al$ are also 0. In order to show that ${\rm 
Im}\,\al$ is ordinary, it suffices to show  2).
\parno
2): Let $L=\us{0\leq j \leq g}{\oplus}U_j(-j)$ (resp.\ $M=
\us{0\leq j \leq g}{\oplus}V_j(-j)$) be the 
decomposition as in 1).
Let $\Lam_j$ be the cokernel  
${\rm Coker}(L^{F=p^j{\rm }} \os{\subset}{\lo} M^{F=p^j{\rm }})$.
Then we see  that $N=\us{0\leq j \leq g}{\oplus}\Lam_j\us{{\mab 
Z}_p}{\otimes}W$.
Here the action of  the Frobenius on $\Lam_j\us{{\mab 
Z}_p}{\otimes}W$ is $p^j\otimes \sigma$.
Thus $N_{\rm free}=\us{0\leq j \leq g}{\oplus}\Lam_j/({\rm torsion})\us{{\mab 
Z}_p}{\otimes}W$, $N_{\rm free}$ is ordinary  and
there is an isomorphism $M\simeq L\oplus N_{\rm free}$ of $F$-crystals.
(Note that the category of the unit root $F$-crystals over $\kap=\ol{\kap}$ 
is equivalent to the category of the free ${\mab Z}_p$-modules of finite 
rank since $\pi_1({\rm Spec}\,\kap)=1$.)
\end{proof}

\parno
See the Appendix below on some easy observations on $F$-crystals.
\par
The following theorem and corollaries are 
the  generalized geometric genus criterion:

\begin{theo}[{cf. [Ku] (2.7), [Morr] 6}] \label{th: cf. [Ku] (2.7), [Morr] 6}
$1)$ Assume that $(3.0.2;p)$ holds. 
If $N=0$ on 
$H^d_{{\rm log}{\textrm -}{\rm crys}}(X/W)\otimes K_0$,  then
$H^d(X,W{\cal O}_X)\otimes K_0=H^d(X^{(1)},W{\cal O}_{X^{(1)}})\otimes 
K_0$. 
If, in addition, $H^d(X,W{\cal O}_X)$ is torsion free,  then
$H^d(X,W_n{\cal O}_X)=H^d(X^{(1)},W_n{\cal O}_{X^{(1)}})$ for $n\in 
{\mab N}_{>0}\cup \{\infty \}$ and 
$H^0(X,W_n{\Lam}_X^d)=H^0(X^{(1)},W_n{\Om}_{X^{(1)}}^d)$ for $n\in 
{\mab N}_{>0}$. In particular,
$p_g^{\rm log}(X;n) = p_g(X^{(1)};n)$  $(\,n\in {\mab N}_{>0}\,)$.
\parno
$2)$  
Assume that the spectral sequence $(3.1.1;p)$ for $n=\infty$ 
degenerates at $E_2$, 
that the intersections of the 
irreducible components of $X$ are ordinary in the classical sense 
$[{\rm BK}]$ $(7.2)$, $[{\rm IR}]$ ${\rm IV}$ $(4.12)$, 
and that
$H^i_{\rm crys}(X^{(j)}/W)$ $(\,\forall 
i,j\,)$ and  $H^i_{{\rm log}{\textrm -}{\rm crys}}(X/W)$ $(\,i =d,d+1\,)$
are torsion-free. If $d \geq 2$ and there exists an integer 
$n_0 \in {\mab N}_{>0}$ such that 
the equality $p_g^{\rm log}(X;n_0) = p_g(X^{(1)};n_0)$ holds, 
then $N^{d-1}=0$
on $H^d_{{\rm log}{\textrm -}{\rm crys}}(X/W)$.
\parno
$3)$ If the natural morphism
$H^1(X, W{\cal O}_{X}) \lo 
{\rm Ker}(H^1(X^{(1)}, W{\cal O}_{X^{(1)}}) \lo H^1(X^{(2)}, W{\cal 
O}_{X^{(2)}}))$  $(4.1.1)$ is injective, then 
$N=0$ on $H^1_{{\rm log}{\textrm -}{\rm crys}}(X/W)$ and 
$H^{2d-1}_{{\rm log}{\textrm -}{\rm crys}}(X/W)$, and
the monodromy operators on 
$H^1_{{\rm log}{\textrm -}{\rm et}}(\ol{X},{\mab Q}_l)$ and 
$H^{2d-1}_{{\rm log}{\textrm -}{\rm et}}(\ol{X},{\mab Q}_l)$ are also $0$.
\end{theo}
\begin{proof}We may assume that $\kap$ is algebraically closed.
\parno
1): By [Mok] 3.18, $\nu=N$.
Because $N=0$ on $H^{d}_{{\rm log}{\textrm -}{\rm crys}}(X/W)\otimes K_0$, 
the following complex  
$$H^{d-j}_{\rm crys}(X^{(j)}/W)\otimes K_0 \lo 
H^{d-j}_{\rm crys}(X^{(j+1)}/W)\otimes K_0 \lo
H^{d-j}_{\rm crys}(X^{(j+2)}/W)\otimes K_0 \quad (\,j=1, 2, \ldots,d\,)$$
is exact by (6.2) 1) and $(6.0.1;p)$. 
By the Newton slope decomposition [Il2] II (3.5.4), the complex
$$H^{d-j}_{\rm crys}(X^{(j)}, W{\cal O}_{X^{(j)}}) \lo 
H^{d-j}_{\rm crys}(X^{(j+1)},W{\cal O}_{X^{(j+1)}}) \lo
H^{d-j}_{\rm crys}(X^{(j+2)},W{\cal O}_{X^{(j+2)}})=0 $$
\parno
is exact modulo torsion. 
Putting $i=0$ and $n=\infty$ in (4.1.1), we have
$E_{2}^{j,d-j}(0;\infty)\otimes K_0=0$ for $j>0$ and hence
$H^d(X,W{\cal O}_X)\otimes K_0=H^d(X^{(1)},W{\cal O}_{X^{(1)}})\otimes K_0$.
Assume that $H^d(X,W{\cal O}_X)$ is torsion-free. Then 
$E_{2}^{j,d-j}(0;\infty)=0$.
We claim that $E_{2}^{j,d-j}(0;n)=0$ for $j>0$ and for $n\leq \infty$.
Indeed, consider the dimension of $X^{(*)}$. We see
that $E_{2}^{j,d-j}(0;\infty)$ is a quotient of 
$H^{d-j}(X^{(j+1)},W{\cal O}_{X^{(j+1)}})$.
Moreover we have a surjection
$H^{d-j}(X^{(j+1)},W{\cal O}_{X^{(j+1)}}) \lo 
H^{d-j}(X^{(j+1)},W_n{\cal O}_{X^{(j+1)}})$
by considering an
exact sequence
$$ 0\lo W_{r-n}{\cal O}_{X^{(j+1)}} \os{V^{n}}{\lo} W_r{\cal O}_{X^{(j+1)}}\lo 
W_n{\cal O}_{X^{(j+1)}} \lo 0 \quad (\,r\geq n\,).$$
Hence $E_{2}^{j,d-j}(0;n)=0$ for $j>0$ and we have $H^d(X,W_n{\cal O}_X)
=H^d(X^{(1)},W_n{\cal O}_{X^{(1)}})$ for $n\leq \infty$.
By (5.11.1)  and the Ekedahl's duality [Ek] (2.2.23), we have
$H^0(X,W_n\Lambda_{X/k}^d)=H^0(X,W_n\Om_{X^{(1)}/k}^d)$  for $n<\infty$.
\parno
2): We consider the weight spectral sequence $(3.1.1;p)$ for $n=\infty$.
By  the proof of (3.6) it suffices to show that, if the equality in 2) holds, 
$E_2^{-d,2d}=E_2^{-(d-1),2d-1}=0$. By (19.4) below we easily see that 
${\rm Fil}_{AH}^dE_1^{\pm 1,d}=0$.
Here ${\rm AH}$ means the abstract Hodge 
filtration [Ogu1] (1.3), that is, ${\rm Fil}_{\rm AH}^k(M)=\{x \in M\vert 
Fx \in p^kM\}$ for an $F$-crystal $(M,F)$.
By (7.1) we have ${\rm Fil}_{AH}^dE_1^{0,d}=
{\rm Fil}_{AH}^dE_2^{0,d}$. 
Hence, by [IR] IV (4.13), we have the following: ${\rm length}_{W_{n_{0}}}
({\rm Fil}_{AH}^dE_2^{0,d}\otimes W_{n_{0}})=p_g(X^{(1)};n_0)$.
On the other hand, by the log universal coefficient theorem, 
$H^{d}_{{\rm log}{\textrm -}{\rm crys}}(X/W)\otimes W_{n}=
H^{d}_{{\rm log}{\textrm -}{\rm crys}}(X/W_n)$. 
By Hyodo's criterion [Hy1], [Il3] (1.10) and the log version of [IR] IV (4.13),
we have $p_g^{\rm log}(X;n_0)={\rm length}_{W_{n_{0}}}
({\rm Fil}_{AH}^dH^d_{{\rm log}{\textrm -}{\rm crys}}(X/W)\otimes W_{n_{0}})$.
Since $E_1^{-d,2d}=H^0_{\rm crys}(X^{(d+1)}/W)(-d)$, 
the Frobenius action on $E_2^{-d,2d}$ is divisible by $p^d$.
Hence $E_2^{-d,2d}=0$ by (7.1).
On the other hand we have an exact sequence
$$0\lo E_2^{-(d-1),2d-1}\lo E_1^{-(d-1),2d-1} \os{\rm Gysin}{\lo} 
E_1^{-(d-2),2d-1} .$$
Put $A={\rm Ker}
({\rm Alb}\,\ol{X}^{(d)} \lo {\rm Alb}\,\ol{X}^{(d-1)})^o$. Here $o$ means 
the connected component of the identity.  Assume that $A$ were not trivial.
$E_2^{-(d-1),2d-1}$ is isomorphic to $H^1_{\rm crys}(A/W)(-(d-1))$.
By (7.1) we have an element of $\eta\in E_2^{-(d-1),2d-1}$ such that 
$F\eta= p^{d}\eta$ and such that
the image of the reduction$\,\mod p^{n_{0}}$ to ${\rm Fil}_{AH}^d
E_2^{-(d-1),2d-1}\us{W}{\otimes}W_{n_{0}}$ is not $0$ and thus we obtain
$p_g^{\rm log}(X;n_0) > p_g(X^{(1)};n_0)$ by (7.1), which contradicts the 
assumption.
From this we have the vanishing of  $E_2^{-(d-1),2d-1}$.
\parno
3): By the assumption we have $E_2^{1,0}(0;\infty)=0$.
Hence $E_2^{1,0}$ of $(3.1.1;p)$ for $n=\infty$ is zero. 
Considering the ${\mab 
Q}$-structure of $E_2^{1,0}$ of $(3.0.1;l)$, 
we have the vanishing of $E_2^{1,0}$. Taking the duality
(the proof of [Mok] 4.12), we see that
$E_2^{-1,2d}$ of $(3.0.1;\star)$ $(\,\star=l,p\,)$ is 0.
\end{proof}

\parno
The geometric genus criteria of lower dimensional SNCL varieties are easier 
to treat. 
\begin{prop}Let $X^{\rm log}/{\rm Spec}\,\kap^{\rm log}$ be a proper
SNCL  curve. Then the following conditions are equivalent.
\parno
${\rm a})_p$ The $p$-adic monodromy operator
$N_p \col H^1_{{\rm log}{\textrm -}{\rm crys}}(X/W) \lo 
H^1_{{\rm log}{\textrm -}{\rm crys}}(X/W)(-1)$
is zero.
\parno
${\rm a})_l$ The $l$-adic monodromy operator $N_l \col 
H^1_{{\rm log}{\textrm -}{\rm et}}(\ol{X}, {\mab Z}_l) 
\lo H^1_{{\rm log}{\textrm -}{\rm et}}(\ol{X}, {\mab Z}_l)(-1)$ is  zero.
\parno
${\rm b})$ The projection 
$H^1(X,W_n{\cal O}_X){\lo} H^1(X^{(1)},W_n{\cal O}_{X^{(1)}})$ 
$(4.6)$ $5)$ is an isomorphism for all $n\in 
{\mab N}_{>0}\cup \{\infty \}$. 
\parno
${\rm c})$ There exists a positive integer $n_0$ such that
the projection 
$$H^1(X,W_{n_{0}}{\cal O}_X){\lo}
H^1(X^{(1)},W_{n_{0}}{\cal O}_{X^{(1)}})$$ 
is an isomorphism. 
\parno
${\rm d})$ 
The inclusion
$H^0(X^{(1)},W_{n}{\Om}_{X^{(1)}}^1){\lo}
H^0(X,W_{n}{\Lam}_X^1)$ $(4.6)$ $1)$ is an isomorphism for all $n\in 
{\mab N}_{>0}$.
\parno
${\rm e})$ 
There exists a positive integer $n_0$ such that
the inclusion
$$H^0(X^{(1)},W_{n_{0}}{\Om}_{X^{(1)}}^1){\lo}
H^0(X,W_{n_{0}}{\Lam}_X^1)$$ 
is an isomorphism.
\parno
${\rm f})$ 
The equality $p_g^{\rm log}(X;n) = p_g(X^{(1)};n)$ holds for 
all $n \in {\mab N}_{>0}$.
\parno
${\rm g})$ There exists a positive integer $n_0$ such that the equality 
$p_g^{\rm log}(X;n_0) = p_g(X^{(1)};n_0)$ holds.
\end{prop}
\begin{proof}
$E_1^{\bul,0}$ and $E_1^{\bul,2}$ of the spectral sequence $(3.1.1;p)$ and 
$(3.1.1;l)$ for $n=\infty$ have ${\mab Z}$-structures and 
the boundary morphisms $d_1^{0,0}$ 
and $d_1^{-1,1}$ is defined over ${\mab Z}$ [Mok] 5.2. Let $\Gamma(X)$ be 
the dual graph of $X$. Then $H^1(\Gamma(X),{\mab Z})$ and  
$H_1(\Gamma(X),{\mab Z})$ are free ${\mab Z}$-modules of finite rank. 
Hence ${\rm a})_p$ and ${\rm a})_l$ are equivalent by (3.2) b) and (3.6).
The implication ${\rm a})_p \Lo {\rm b})$ is shown as follows:
by (3.2) b) and (3.6), $E_2^{1,0}$ of $(3.0.1;p)$ is 0. Because 
$H^1_{{\rm log}{\textrm -}{\rm crys}}(X/W)$ is torsion-free 
(the proof of [Na1] (4.9)), $E_2^{1,0}$ of $(3.1.1;p)$ for $n=\infty$ is 
0. The rest of the proof is the same as that in (7.2) 1).
By (4.1.1) and the duality, c) is equivalent to g). It suffices 
to show that  g) implies ${\rm a})_p$.
Assume that g) holds. 
Then $E_2^{-1,2}(1;n_0)=0$ by (4.1.1) and hence $E_2^{1,0}(0;n_0)=0$ by the 
duality.
By Nakayama's lemma we have $E_2^{1,0}=0$ for the spectral sequence 
$(3.1.1;p)$ for $n=\infty$.
Hence $N_p=0$.
\end{proof}

\begin{prop} Let $X^{\rm log}/{\rm Spec}\,\kap^{\rm log}$ be a proper 
SNCL surface. 
\parno
$1)$ If $N=0$ on $H^2_{{\rm log}{\textrm -}{\rm crys}}(X/W)\otimes K_0$,
if $(3.0.2;p)$ holds and if $H^2(X,W{\cal O}_X)$ or 
$H^2_{{\rm log}{\textrm -}{\rm crys}}(X/W)$ is torsion-free,
then $H^2(X, W_{n}{\cal O}_{X}) = 
H^2(X^{(1)}, W_{n}{\cal O}_{X^{(1)}})$ for  $n \in {\mab N}_{>0}\cup 
\{\infty\}$ and $H^0(X, W_{n}\Lam^2_{X}) = 
H^0(X^{(1)}, W_{n}\Lam^2_{X^{(1)}})$ for  $n \in {\mab N}_{>0}$. In 
particular,
$p_g^{\rm log}(X;n) = p_g(X^{(1)};n)$ $(\,n\in {\mab N}_{>0}\,)$.
\parno
$2)$ If the projection $H^2(X, W{\cal O}_{X})\us{W}{\otimes}K_0 \lo 
H^2(X^{(1)}, W{\cal O}_{X^{(1)}})\us{W}{\otimes}K_0$ in  $(4.6)$ $5)$ is 
an isomorphism, then 
$N=0$ on $H^2_{{\rm log}{\textrm -}{\rm crys}}(X/W)\us{W}{\otimes}K_0$ and
$N=0$ on $H^2_{{\rm log}{\textrm -}{\rm et}}(\ol{X},{\mab Q}_l)$.
\parno
$3)$ If the projection $H^2(X, {\cal O}_{X}) \lo 
H^2(X^{(1)}, {\cal O}_{X^{(1)}})$ in $(4.6)$ $5)$ is an isomorphism and the 
Bockstein operator $H^1(X^{(1)}, {\cal O}_{X^{(1)}}) \lo 
H^2(X^{(1)}, {\cal O}_{X^{(1)}})$ is $0$ $($cf.\ $[{\rm MB}]$ Lecture $27\,)$, 
then $N=0$ on $H^2_{{\rm log}{\textrm -}{\rm crys}}(X/W)\us{W}{\otimes}K_0$ 
and $N=0$ on $H^2_{{\rm log}{\textrm -}{\rm et}}(\ol{X},{\mab Q}_l)$.
\end{prop}
\begin{proof}
1): By (3.6), $E_2^{1,1}$ and $E_2^{2,0}$ of 
$(3.0.1;p)$ are 0. Assume that $H^2_{{\rm log}{\textrm -}{\rm crys}}(X/W)$ is 
torsion-free. Then $E_2^{1,1}$ and $E_2^{2,0}$ of 
$(3.1.1;p)$ for $n=\infty$ are 0. Since $E_2^{2,0}$ of $(3.1.1;p)$ for $n=\infty$ 
is equal to $E_2^{2,0}(0;\infty)$, $E_2^{2,0}(0;\infty)$ is also $0$. 
By the following diagram 
\def\spmapright#1{\smash{%
\mathop{\hbox to 1.3cm{\rightarrowfill}}
\limits^{#1}}}
\def\sbmapright#1{\smash{%
\mathop{\hbox to 1.3cm{\rightarrowfill}}
\limits_{#1}}}
\def\lmapdown#1{\Big\downarrow
\llap{$\vcenter{\hbox{$\scriptstyle#1\,$}}$ }}
\def\rmapdown#1{\Big\downarrow
\rlap{$\vcenter{\hbox{$\scriptstyle#1$}}$ }}
\[ \begin{array}{ccc}
   H^1_{{\rm log}{\textrm -}{\rm crys}}(X^{(1)}/W) & \spmapright{} & 
   H^1_{{\rm log}{\textrm -}{\rm crys}}(X^{(2)}/W) \\
  \lmapdown{}& {} & \lmapdown{}\\
 H^1(X^{(1)}, W{\cal O}_{X^{(1)}}) & \spmapright{} & 
 H^1(X^{(2)}, W{\cal O}_{X^{(2)}}) \\
  \lmapdown{}& {} & \lmapdown{}\\
0 & {} & 0
   \end{array} \]
\parno
(cf.\ [Il2] II (3.11)),  we see that $E_2^{1,1}(0;\infty)=0$.
Hence $H^2(X,W{\cal O}_X)=H^2(X^{(1)}, W{\cal O}_{X^{(1)}})$.
The rest of the proof is the same as that of (7.2) 1).
\parno
2): We have 
$E_2^{1,1}(0;\infty)
\us{W}{\otimes}K_0=0=E_{2}^{2,0}(0;\infty)\us{W}{\otimes}K_0$ by (4.1.1).
Put $A:={\rm Ker}({\rm Alb}\,X^{(2)} \lo {\rm Alb}\,X^{(1)})^o$.  
Then $E_2^{1,1}$ of  $(3.0.1;p)$ is isomorphic to 
$H^1(A/W)\us{W}{\otimes}K_0$ and hence the Newton slopes of $H^1(A/W)$ cannot be 
only $1$. Therefore we have $E_2^{1,1}=0$ by [Il2] II (3.11) and (3.11.2).
Therefore $N=0$ on $H^2_{{\rm log}{\textrm -}{\rm crys}}(X/W)\us{W}{\otimes}K_0$ 
by the same proof of (3.6). By the proof above we see that $A=0$. 
Hence $E_2^{1,1}$ of the spectral sequence $(3.0.1;l)$ is $0$. 
Because the boundary map $d_1^{1,0}$ is 
defined over ${\mab Q}$ (cf.\ [Mok] 5.2), the $l$-adic analogue of $d_1^{1,0}$
is also a surjection. Therefore $N=0$ on $H^2_{{\rm log}{\textrm -}{\rm 
et}}(\ol{X}, {\mab Q}_l)$.
\parno
3): We may assume that $\kap$ is algebraically closed.
By Thm.\ in [MB] Lecture 27, 
${\rm Pic}^0\,X^{(1)}$ is reduced. Since $X^{(2)}$ is 
a curve, ${\rm Pic}^0\,X^{(2)}$ is also reduced. Because the tangent space 
$T_o({\rm Pic}^0\,X^{(1)})$ of ${\rm Pic}^0\,X^{(1)}$ 
at the origin is equal to $H^1(X^{(1)},{\cal 
O}_{X^{(1)}})$, we have a surjection 
$T_o({\rm Pic}^0\,X^{(1)}) \lo T_o({\rm Pic}^0\,X^{(2)})$
by (4.1.1) and the assumption. 
Hence we see that 
$${\rm Pic}^0\,X^{(1)} \lo {\rm Pic}^0\,X^{(2)} \leqno{(7.4.1)}$$
\parno
is surjective by (19.3) 1) below.
Taking the dual of (7.4.1), we have a morphism
${\rm Alb}\, X^{(2)} \lo {\rm Alb}\, X^{(1)}$ and the kernel of this 
morphism is finite by (19.3) 2) and hence $E_2^{1,1}$ of the spectral sequence 
$(3.0.1;p)$ is zero. 
By (4.1.1), $E_2^{2,0}=0$. Therefore the former claim of 3) follows. 
The proof of the former claim of 3) is an analogue of that of 2).
\end{proof}

\begin{rema}
Assume that $E_2^{0,d}= H^d_{{\rm log}{\textrm -}{\rm crys}}(X/W)$ in 
the proof of (7.2) 1).
As in the proof of (7.2) 1), 
we see that ${\rm Fil}_{AH}^dE_1^{\pm 1,d}=0$ by (19.4).
By this one tends to derive that ${\rm Fil}_{AH}^dE_1^{0,d}=
{\rm Fil}_{AH}^dE_2^{0,d}$. 
However the author does not know whether the equality 
${\rm Fil}_{AH}^dE_1^{0,d}=
{\rm Fil}_{AH}^dE_2^{0,d}$ holds; for a sequence of $F$-crystals
$$ M' \os{\al}{\lo} M \os{\bet}{\lo} M''$$
such  that the Hodge slopes of $M'$ and  $M''$ are less than $i$,
the equality ${\rm Fil}_{AH}^iM={\rm Fil}_{AH}^i({\rm Ker}\,\bet/{\rm 
Im}\,\al)$ does not necessarily hold. See the appendix for an example.
\end{rema}

\begin{rema}
1) The author does not know whether there is an example which does not 
satisfy the equality of (log) geometric genera 
in (7.2) 1) if one drops the torsion-freeness of the assumption 
in (7.2) 1).
(7.2) 1) without the assumptions of the torsion-freeness seems 
not to hold in general since $\otimes K_0$ kills the torsion of 
$H^d_{{\rm log}{\textrm -}{\rm crys}}(X/W)$ and 
the equality in (7.2) 1) is a question on modules over a Witt ring of 
finite length.
Though he does not know whether 
the log crystalline cohomologies of a  log abelian surface of 
Type  III and a  log (quasi-)hyperelliptic 
surface of Type  II-b, III (see (10.3) and (11.2) below for the 
definitions) are torsion-free, 
(7.2) 1) without the assumption holds for them. 
See (10.5) and (11.5) below for them.
It seems interesting to find an example of a proper SNCL variety such 
that $N=0$ on 
$H^d_{{\rm log}{\textrm -}{\rm crys}}(X/W)\otimes K_0$, 
but such that the equality of (log) geometric genera 
in (7.2) 1) does not hold.
\parno
2) If $\kap$ is a field of 
characteristic $0$ and $X$ is projective, then an analogue of $(7.2)$  
holds by the monodromy-weight theorem [St2] \S5 and a 
property of the mixed Hodge structure (see (18.5) below). 
\end{rema}

Next let us consider the relation between the $p$-adic monodromy operator, the
invariants $p_g^{\rm log}(X;\infty)={\rm 
dim}_{K_{0}}H^0(X,W\Lam^d_X)\otimes K_0$ and  $p_g(Y;\infty)={\rm 
dim}_{K_{0}}H^0(Y,W\Om^d_Y)\otimes K_0$ for a proper smooth variety $Y$ over 
$k$. (This is a bad notation because there is no relation between 
$p_g(Y;\infty)$ and the geometric genus of $Y$ in general. 
However the author uses it by 
abuse of notation.)

\begin{prop}
$1)$ Assume that  $(3.0.2;p)$ holds.
If $N=0$ on $H^d_{{\rm log}{\textrm -}{\rm crys}}(X/W)\otimes K_0$,
then $p_g^{\rm log}(X; \infty)=p_g(X^{(1)}; \infty)$.
\parno
$2)$ If $p_g^{\rm log}(X; \infty)=p_g(X^{(1)}; \infty)$, then 
$N^d=0$.  Assume, in addition,  
that $d\geq 2$ and 
$A:={\rm Ker}({\rm Alb}\, X^{(d)} \lo {\rm Alb}\, X^{(d-1)})^o$ 
is ordinary. Then $N^{d-1}=0$. In fact, $A=0$.
\end{prop}
\begin{proof}
1) Let $E_r^{\bul,\bul}$ be the $E_r$-terms of $(3.0.1;p)$.
Then $E_{\infty}^{0,d}=H^d_{{\rm log}{\textrm -}{\rm crys}}(X/W)\otimes K_0$ by 
the proof of (3.6).
Since $(E_1^{-r,d+r-1})_{[d]}=0$ and 
$(E_1^{r,d-r+1})_{[d]}=0$ $(\,r\in {\mab Z}_{\geq 1}\,)$ (In fact, 
$(E_1^{s,t})_{[d]}=0$ for $s+t\not=d$.), 
we have $(E_{\infty}^{0,d})_{[d]}=(E_1^{0,d})_{[d]}
=H^0(X^{(1)},W\Om^d_{X^{(1)}})\otimes K_0$ by [Il2] II (3.5.4).
By the log version of loc.\ cit.\ we have 1).
\parno
2) By a fundamental theorem of Dieudonn\'{e} (cf.\ [Kat2] (1.3)),  the Newton polygon of 
$H^d_{{\rm log}{\textrm -}{\rm crys}}(X/W)\otimes K_0$ is that of the direct 
sum $\bigoplus_{i+j=d}E_{\infty}^{i,j}$. Since the Newton slope of 
$E_{\infty}^{-d,2d}$ is only $d$, we have $E_{\infty}^{-d,2d}=0$ by the 
assumption and the proof of 1). Hence $N^d=0$.
We can show the latter claim as follows:
by the assumption we have $(E_2^{-(d-1), 2d-1})_{[d]}=0$. 
Since $E_2^{-(d-1),2d-1}=H^1_{\rm crys}(A/W)(-(d-1))\otimes K_0$ and $H^1_{\rm 
crys}(A/W)$ is ordinary, we have $H^1_{\rm crys}(A/W)=0$. Hence 
$E_2^{-(d-1),2d-1}=0$. Therefore $N^{d-1}=0$.
\end{proof}

\begin{rema}The assumption of the ordinariness in 2)  is indispensable;
let $X^{\rm log}$ be a log $K3$ surface of type II with supersingular 
double elliptic curve (see \S8 for the definition). 
Then $p_g^{\rm log}(X; \infty)=0$ because the Newton polygon of $H^2_{{\rm 
log}{\textrm -}{\rm crys}}(X/W)$ does not have a segment of Newton slope 
2 (cf.\ (4.1.1), (12.1) below). 
On the other hand, by [DMi] (6.10), (6.11), we see that
$p_g(X^{(1)}; \infty)=0$. However  
$N\not= 0$ on $H^2_{{\rm log}{\textrm -}{\rm crys}}(X/W)\otimes K_0$ (see 
(8.3) below).
\end{rema}

\bigskip
\parno
{\bf \LARGE 
Chapter 2. Simple normal crossing log surfaces with torsion canonical 
sheaves}

\section{Log $K3$ surfaces}
Let us recall the definition of the log $K3$ surfaces [Na1] (3.1).
Let $X^{{\rm log}} / \text{Spec}\,\kap^{\, {\rm log}}$ be a proper NCL 
variety of pure dimension 2. We call
$X^{{\rm log}}/ \text{Spec}\,\kap^{\, {\rm log}}$ 
a {\it  NCL} $K3$ {\it surface} if
the underlying scheme $X$ is a proper scheme over ${\rm Spec}\,\kap$, if
$H^1(X, {\cal O}_X)=0$ and if $\Lambda_{X/\kap}^{2} \simeq {\cal O}_X.$
\par
We  recall 
the definition of the combinatorial $K3$ 
surfaces ([Ku], [Fr] and [FS]), too.
\begin{defi}Let $X$ be a proper surface over a field $\kap$.
Let $\ol{\kap}$ be an algebraically closure of $\kap$.
Consider the following conditions:
\parno
I: $X$ is a smooth $K3$ surface.
\parno
II: $X\us{\kap}{\otimes}{\ol{\kap}}=X_1\cup  X_2\cup \cdots \cup X_M$ 
is a chain of smooth surfaces  
with $X_1$, $X_M$ rational and the others are elliptic ruled and two double 
curves on each of them are rulings. The dual graph of $X$ is a segment with 
end points $X_1$ and $X_M$.
\parno
III:  $X\us{\kap}{\otimes}{\ol{\kap}}=X_1\cup  X_2\cup \cdots \cup X_M$, 
where $X_i$  is a  smooth rational surface, and the double curves on $X_i$ 
are rational
and form a cycle on $X_i$. The dual graph of $X$ is a triangulation of 
the sphere $S^2$.
\medskip
\parno
$X$ is called a {\it combinatorial} Type I, Type II, Type III
$K3$ {\it surface} ([FS] p.\ 2) if $X$ satisfies I, II, III respectively, 
$X$ has a log structure whose charts are given by its local NC 
components as in (2.0.1) and $\Lambda_{X/\kap}^{2} \simeq {\cal O}_X$ .
\end{defi}
 
\parno
The following has been proved in [Na1] (3.4).
\begin{prop}
Let $X^{\rm log}/{\rm Spec}\,\kap^{\rm log}$ be  a SNCL  $K3$ surface.
Then $X$ is a combinatorial 
${\rm Type}$ ${\rm I}$, ${\rm Type}$ ${\rm II}$
or ${\rm Type}$ ${\rm III}$ $K3$ surface. Conversely, if $X$ is a combinatorial 
${\rm Type}$ ${\rm I}$, ${\rm Type}$ ${\rm II}$
or ${\rm Type}$ ${\rm III}$ $K3$ surface, then $X^{\rm log}$ is a SNCL
$K3$ surface.
\end{prop}

\parno
We prove the coincidence of the monodromy filtration and the weight one 
for a (not necessarily projective) 
log $K3$ surface:
\begin{theo}[{cf. [Ku] Th. II}] \label{th:kumd}
Let $X^{\rm log}/{\rm Spec}\,\kap^{\rm log}$ be a  
SNCL $K3$ 
surface.
\parno
$1)$ The $\star$-adic $(\,\star=p,l\,)$
monodromy filtration and the weight 
one coincide  for 
$X^{\rm log}/{\rm Spec}\,\kap^{\rm log}$.
\parno
$2)$  The following hold$:$
\parno
${\rm a})$ $X$ is of ${\rm Type}$  ${\rm I}$  if and only if $N=0$ on 
$H^2_{{\rm log}}(X)$.
\parno
${\rm b})$ $X$ is of ${\rm Type}$ ${\rm II}$ if and only if $N\not=0$ and 
$N^2=0$ on $H^2_{{\rm log}}(X)$.
\parno
${\rm c})$ $X$ is of ${\rm Type}$ ${\rm III}$ if and only if $N^2\not=0$  
on $H^2_{{\rm log}}(X)$. 
\end{theo}
\begin{proof}
We prove (8.3) in the $p$-adic case because the proof in the $l$-adic case 
is the same as that in the $p$-adic case. 
\parno
1): We may assume that $\kap$ is algebraically closed.
If $X$ is of Type I, there is nothing to prove.
\par
If $X$ is of Type III, the double curves and the irreducible components are 
rational, and hence 
$E_1^{0,1}=E_1^{1,1}=E_1^{0,3}=E_1^{-1,3}=0$. 
By [Na1] (3.5) 3), $H^1_{{\rm log}{\textrm -}{\rm crys}}(X/W)=0$ and hence 
we have $E_2^{-1,2}=0$. (Note that $H^1_{{\rm log}{\textrm -}{\rm 
et}}(\ol{X},{\mab Q}_l)=0$. Indeed, $E_2^{0,1}$ and $E_2^{1,0}$ of the 
spectral sequence $(3.0.1;l)$ are 0. $E_2^{-1,2}$ is also 0 
by the proof of (3.14).)
By taking the duality (the proof of [Mok] 4.12), we obtain $E_2^{1,2}=0$.
$N^2$ induces an isomorphism $N^2 \col 
=E_2^{-2,4}\os{\simeq}{\lo}E_2^{2,0}(-2)=K_0$ by [Mok] 6.2.1. 
\par
If $X$ is of Type II, $E_{1}^{-2,4}=E_{1}^{2,0}=0$. By loc.\ cit. again,
$H^1_{{\rm log}{\textrm -}{\rm crys}}(X/W)=
H^3_{{\rm log}{\textrm -}{\rm crys}}(X/W)=0$. Hence 
$E_{2}^{i,j}=0$ for $i+j=1,3$.
Because $N$ induces an isomorphism $E_2^{-1,3}
\os{\simeq}{\lo}E_2^{1,1}(-1)$ 
by [Mok] 6.2.2, we have  showed 1).
\parno
2): 2) follows from 1) and the proof of (3.6).
\end{proof}

\begin{rema}
It has been proved in [Na1] (6.9) 1) that $X$ is the 
special fiber of
semistable family over ${\rm Spec}\,W$ if $X$ is projective.
Note that we did not assume the projectivity in (8.3).
\end{rema}

\parno
The following is an analogue of [FS] p.\ 3.

\begin{prop}
Let $X^{\rm log}/{\rm Spec}\,\kap^{\rm log}$ be a log $K3$ surface of  
${\rm Type}$ ${\rm II}$ with sum of the irreducible components 
$X=X_1 \cup \cdots \cup X_{m+1}$ such that 
$C_i=X_i\cap X_{i+1}\not=\phi\;(\,i=1,\ldots, m\,)$. 
Then the monodromy operator $N_p$ $($resp.\ $N_l)$
on $H^2_{{\rm log}{\textrm -}{\rm crys}}(X/W)$ 
$($resp.\ $H^2_{{\rm log}{\textrm -}{\rm et}}(\ol{X},{\mab Z}_l))$ 
is expressed as $N_p=mN'_p$
$($resp.\ $N_l=mN_l')$, where 
$N'_p \col  H^2_{{\rm log}{\textrm -}{\rm crys}}(X/W) \lo 
H^2_{{\rm log}{\textrm -}{\rm crys}}(X/W)(-1)$ 
$($resp.\ $N'_l \col H^2_{{\rm log}{\textrm -}{\rm et}}(\ol{X},{\mab Z}_l) 
\lo H^2_{{\rm log}{\textrm -}{\rm et}}(\ol{X},{\mab Z}_l)(-1)\,)$ is primitive.
\end{prop}
\begin{proof}In the proof of (8.5) we consider the weight spectral sequence
$(3.1.1;p)$ and $(3.1.1;l)$. Because the proof for the $l$-adic 
case is the same as that for the $p$-adic case, we prove it for the latter 
case.
The inclusion $C_i \os{\subset}{\lo} X_{i+1}$ induces an 
isomorphism: $H^1_{\rm crys}(X_{i+1}/W) \os{\simeq}{\lo}H^1_{\rm crys}(C_i/W)$ 
$(\,i=1,2,\ldots,m-1\,)$. We identify $H^1_{\rm crys}(X_{i+1}/W)$ with 
$H^1_{\rm crys}(C_i/W)$ by this isomorphism. Then the morphism 
$$d_1^{0,1} \col \os{m}{\us{i=2}{\bigoplus}}H^1_{\rm crys}(X_i/W)=
\os{m-1}{\us{i=1}{\bigoplus}}H^1_{\rm crys}(C_i/W) \lo  
\os{m}{\us{i=1}{\bigoplus}}H^1_{\rm crys}(C_i/W)$$
is expressed as
$$(a_1, a_2, \ldots, a_{m-1}) \lom (a_1, a_2-\al_1(a_1),
\ldots, a_{m-1}-\al_{m-2}(a_{m-2}), -\al_{m-1}(a_{m-1})),$$
\parno
where $\al_i$ is a natural isomorphism $\al_i \col H^1_{\rm crys}(C_i/W) \os{\simeq}{\lo}
H^1_{\rm crys}(C_{i+1}/W)$. Let us put $L:=W^2$.
We fix an isomorphism $\bet \col H^1_{\rm crys}(C_{m}/W) \os{\simeq}{\lo} L$.
Then $\bet \circ \al_{m-1}\circ \al_{m-2} \circ \cdots \circ \al_i$ is an 
isomorphism from $H^1_{\rm crys}(C_i/W)$ to $L$. By using these isomorphisms,
the exact sequence
$$ 0\lo E_1^{0,1} \lo E_1^{1,1} \lo E_2^{1,1} \lo 0$$
\parno
is identified with
$$ 0 \lo L^{m-1} \lo L^m \os{\rm sum}{\lo} L \lo 0.$$ 
By taking the Poincar\'{e} duality,
the exact sequence 
$$ 0\lo E_2^{-1,3} \lo E_1^{-1,3} \lo E_1^{0,3}$$
is identified with
$$ 0 \lo L(-1) \os{\rm diagonal}{\lo} L^m (-1) \os{}{\lo}L^{m-1}(-2).$$
Since  $\nu_p \col E_1^{-1,3} \lo E_1^{1,1}(-1)$ is the identity map, 
$N_p=\nu_p \col E_2^{-1,3}=L(-1) \lo E_2^{1,1}=L(-1)$ 
is the multiplication by $m$.
Hence (8.5) follows. (Note that $N_l=\nu_l$ since $N_l^2=0$ (cf.\ 
the proof of (3.3) 2)).) 
\end{proof}

\begin{rema}1) Let $X^{\rm log}/{\rm Spec}\,\kap^{\rm log}$ be as in (8.5). 
Because $H^2_{{\rm log}{\textrm -}{\rm 
dR}}(X/\kap)=H^2_{{\rm log}{\textrm -}{\rm crys}}(X/W)\otimes \kap$ by 
[Na1] (3.5) 3), 
$N$ induces a morphism $N_{\kap} \col H^2_{{\rm log}{\textrm -}{\rm 
dR}}(X/\kap) \lo
H^2_{{\rm log}{\textrm -}{\rm 
dR}}(X/\kap)$. 
Denote by $P_{\kap}^{\bullet}$ the filtration induced by the spectral 
sequence (3.13.1). Then $E_2^{-1,2}=0$ (see \S13 below) and thus 
$E_2^{1,2}=0$ by the duality. 
By (8.5) we see that 
$$N_{\kap} \col {\rm gr}_3^{P_{\kap}} H^2_{{\rm log}{\textrm -}{\rm 
dR}}(X/\kap) \lo 
{\rm gr}_{1}^{P_{\kap}} H^2_{{\rm log}{\textrm -}{\rm 
dR}}(X/\kap)$$
\parno
is an isomorphism if and only if $m$ is not divisible by $p$. 
\parno
2) By the construction of the $p$-adic monodromy operator in [HK] (3.5), [Mok] 
3.13, one knows that it is defined over the Witt ring. 
It can be shown that it is also so for a log $K3$ 
surface of Type III in the $l$-adic case 
as in [FS] (1.2) (cf.\ [Na2]).
\parno
3) (cf.\ [FS] p.\ 3)
Let the notation be as in (8.5). Let us write $N_p=m_pN'_p$ and 
$N_l=m_lN'_l$, where $N'_p$ and $N'_l$ is primitive and $m_p$ (resp.\ $m_l$)
is  a $p$-adic (resp.\  $l$-adic) integer.
Then the number $m$ of the connected components of the singular locus 
$X_{\rm sing}$ is recovered as follows:
$$m=p^{{{\rm ord}_{p}}(m_p)}\us{l\not=p}{\Pi}l^{{{\rm ord}_{l}}(m_l)}.$$
\end{rema}    

\section{Log Enriques surfaces}
Let $\kap$ be a  field  of characteristic $p\not=2$ and $W$ the Witt 
ring of $\kap$ when $p$ is positive and $\kap$  is a perfect field of 
characteristic $p$.
Let $X^{\rm log}/{\rm Spec}\,\kap^{\rm log}$ be a  NCL  variety of pure 
dimension 2. 
Let $m$ be the number of the 
connected components of the singular locus $X_{\rm sing}$.
We call $X^{\rm log}$ a   
NCL classical Enriques surfaces if $(\Lambda^{2}_{X/\kap})^{\otimes 2}$ is 
trivial and the corresponding etale covering 
$\tilde{X}^{{\rm log}}$ is
a NCL $K3$ surface (cf.\ e.g.\ [Il2] II (7.3.1) (c)). 
Here we endow a log structure on $\tilde{X}^{{\rm log}}$ with 
the pull-back of the log structure on $X^{\rm log}$.
Strictly speaking, the log structure of $\tilde{X}^{{\rm log}}$ is different 
from that of \S2 because $m$ is the component of $X_{\rm sing}$, not of 
$\tilde{X}_{\rm sing}$. However there is no problem.
Following [CD] Chap.\ I \S3,
we call  $\tilde{X}^{{\rm log}}$ the log $K3$-cover of $X^{\rm log}$.
Let $X^{\rm log}$ be a SNCL  Enriques surface.
As in (8.1) the underlying scheme $X$ is as follows (cf.\ [Nakk1] p.\ 384):
\parno
I: $X$ is a smooth Enriques surface.
\parno
II: $X\us{\kap}{\otimes}{\ol{\kap}}=X_1\cup X_2\cup \cdots \cup X_M$ is 
a chain of 
smooth 
surfaces 
with $X_1$ rational and the others are elliptic ruled and two double 
curves on them are rulings. The dual graph of $X$ is a segment with 
end points $X_1$ and $X_M$.
\parno
III:  $X\us{\kap}{\otimes}{\ol{\kap}}=X_1\cup X_2\cup \cdots \cup X_M$, 
where $X_i$ is a  smooth rational surface, and the double curves on $X_i$ are 
rational and form a cycle on $X_i$. The dual graph of $X$ is a triangulation of 
the projective plane ${\mab P}^2({\mab R})$.
\par
We say that a SNCL classical Enriques surface $X^{\rm log}$
is of Type I, Type II, Type III if the underlying scheme $X$ satisfies I, II, 
III, respectively. The log $K3$ covers $\tilde{X}^{\rm log}$ of 
SNCL classical Enriques surfaces of 
Type I, Type II, Type III are of  Type I, Type II, Type III, 
respectively.

\begin{prop}[{cf. [Ku] Th.III}] \label{th:cf. [ku] th.III}Let the 
characteristic $p$ of $\kap$ be not equal to $2$ and 
$X^{\rm log}/{\rm Spec}\,\kap^{\rm log}$ a  SNCL
Enriques surface. Then the following hold$:$
\parno
$1)$  The $\star$-adic $(\, \star=p,l\,)$
monodromy filtration and the weight one coincide  for
$X^{\rm log}/{\rm Spec}\,\kap^{\rm log}$.
\parno
$2)$ The monodromy operator $N$ on
$H^2_{\rm log}(X)$ is $0$.
\end{prop}

\begin{proof}
1), 2): The proof is an easy analogue of (8.3) ( 2) follows also from (7.4) 
3).).
\end{proof}

The following says that the analogue of the 
criterion of Neron-Ogg-Shafarevich for 
a Enriques surface does not hold (cf.\ (11.5)):

\begin{prop}
Let $L$ be a local field of mixed characteristics with residual 
characteristic $p>0$ and ${\cal O}_L$ the integer ring of $L$. 
Let ${\cal Y}$ be a proper semistable family of varieties over ${\cal O}_L$.
Let ${\cal Y}_L$ $($resp.\ $Y^{\rm log}\,)$ be the generic $($resp.\ 
special$)$ fiber of ${\cal Y}$. Assume that $Y$ is singular.
Let $i$ be an integer and $l$ a prime number such that $(l,p)=1$. 
Then the following hold$:$
\parno
$1)$ If the monodromy operator 
on $H^i({\cal Y}_{\ol{L}},{\mab Q}_l)$ 
$($resp.\ 
$H^i_{{\rm log}{\textrm -}{\rm crys}}(Y/W)\us{W}{\otimes} K_0\,)$ is zero, then 
$H^i({\cal Y}_{\ol{L}},{\mab Q}_l)$ 
$($resp.\  $H^i_{{\rm log}{\textrm -}{\rm crys}}(X/W)\us{W}{\otimes} K_0\,)$ 
is unramified $($resp.\ crystalline$)$.
\parno
$2)$ If there is a finite etale covering ${\cal X}$ of ${\cal Y}$ over 
${\cal O}_L$ of degree 
$d$ such that
the monodromy operator on $H^i({\cal X}_{\ol{L}},{\mab Q}_l)$ 
$($resp.\ $H^i({\cal X}_{\ol{L}},{\mab Q}_p)\,)$ is non-zero and if $d$ is prime to $p$, 
then ${\cal Y}_L$ does  not have good reduction.
\end{prop}
\begin{proof}The proof of 1) in the $l$-adic case  is straightforward by the 
definition of the $l$-adic monodromy operators.
In the $p$-adic case 1) follows from [Fo2] (5.5.1) and ${\rm 
C}_{\rm st}$, which has been proved in [TT1, (0.2)].
\parno
2) Assume that ${\cal Y}_L$ had good reduction.
Then we have a smooth scheme ${\cal Y}'$ over ${\cal O}_L$ whose generic 
fiber is ${\cal Y}_L$. By [SGA1] X (2.1), (3.8), the etale covering ${\cal X}_L 
\lo {\cal Y}_L$ extends to a finite etale covering ${\cal X}' \lo {\cal Y}'$.
Hence ${\cal X}_L$ had also good reduction. By [SGA4$\dfrac{1}{2}]$ 
Arcata V (1.7), $H^i({\cal X}_{\ol{L}},{\mab Q}_l)$ is unramified. 
This contradicts the assumption of 2). 
In the $p$-adic case, the 
contradiction arises by [Fo2, (5.5.1)] and [TT1, (0.2)].
\end{proof}

\begin{rema}
It is well-known that the analogue of the
criterion of Neron-Ogg-Shafarevich  does not hold 
for a curve of genus $\geq 2$ (cf.\ [DMu], [Ogg], [NU]).
\par
Let ${\cal Y}$ be a proper semistable family of surfaces over $L$ 
whose special fiber $Y$ is
SNC and non-smooth. Assume that $Y$ enjoys the following 
properties: $p_g^{\rm log}(Y;1)=p_g(Y^{(1)};1)$ and ${\rm Pic}\,Y^{(1)}$ 
is reduced (cf.\ (7.4)). 
It seems that the analogue does not hold for ${\cal Y}_L$. 
\end{rema}

\section{Log abelian surfaces} 
Let $\kap$ be a field  of  characteristic $p\geq 0$.

\begin{defi}Let $X^{\rm log}/{\rm Spec}\,\kap^{\rm log}$ 
be a proper NCL variety of pure dimension 2.
We call  $X^{\rm log}/{\rm Spec}\,\kap^{\rm log}$  a 
{\it NCL abelian surface} if $\Lambda_{X/\kap}^{2}\simeq {\cal O}_X$, the Euler 
characteristic $\chi({\cal O}_X)$ is equal to $0$
and  the following conditions is satisfied if 
$p>0$ (resp.\  $p=0$): ${\rm dim}_{{\rm Frac}\,W(\ol{\kap})}
H^1_{{\rm log}{\textrm -}{\rm crys}}
(X\us{\kap}{\otimes}\ol{\kap}/W(\ol{\kap}))\otimes {\rm Frac}\,W(\ol{\kap})=4$
(resp.\  ${\rm dim}_{\kap}H^1_{{\rm log}{\textrm -}{\rm 
dR}}(X/{\kap})=4$).
\end{defi}

\begin{rema}
1) By (3.14), ${\rm dim}_{{\mab Q}_l}H^1_{{\rm log}{\textrm -}{\rm et}}
(\ol{X},{\mab Q}_l)= 4$.
\parno 
2) Assume that $\kap$ is a perfect field of finite characteristic $p>0$.
In the proof of [Na1] (4.9)
it has been shown  that $H^1_{{\rm log}{\textrm -}{\rm crys}}(Y/W({\kap}))$ 
is a free $W({\kap})$-module of finite rank for a  proper NCL variety 
$Y^{\rm log}/{\rm Spec}\,\kap^{{\rm log}}$.
\parno
3) If $Y^{\rm log}/{\rm Spec}\,\kap^{{\rm log}}$ is a proper SNCL variety and 
if the first Betti 
cohomology of the dual graph of $Y$ with ${\mab Z}_l$-coefficient is 
torsion-free,
then $H^1_{{\rm log}{\textrm -}{\rm 
et}}(\ol{Y},{\mab Z}_l)$ is a free ${\mab Z}_l$-module.
This follows easily from the spectral sequence
$(3.1.1;l)$.  
\end{rema}

\parno
Let $X^{\rm log}/{\rm Spec}\,\kap^{\rm log}$ be a log abelian surface.
The log Hodge numbers $h^{i,j}(X^{\rm log})
:= {\rm dim}_{\kap}H^j(X, \Lambda_{X/\kap}^{i})$ are as 
follows by the log Serre duality [TT2, (2.21)]$:$
\bigskip
\par\noindent
$$\begin{matrix}
1 & ? &1 \\
2 & ?   & 2 \\
1 & ? & 1.
\end{matrix} \leqno{(10.2.1)}$$
\bigskip
\parno
Later  we shall calculate the log Hodge numbers of a SNCL  abelian surface of 
Type II. We shall do those of a projective SNCL abelian surface
of Type III over a field of 
characteristic 0 in \S18.
\par
Unless otherwise stated, we assume that ${\rm ch}\,\kap =p>0$ in this 
section.

\begin{prop}[{cf. Persson [P] III (3.3.1)}] \label{th:percl}
Let $X^{\rm log}/{\rm Spec}\,\kap^{\rm log}$ be a SNCL abelian surface.
Assume that $(3.0.3;p)$ for $X^{\rm log}/{\rm Spec}\,\kap^{\rm log}$ holds.
\parno
Then the underlying scheme $X\us{\kap}{\otimes}\ol{\kap}$ is isomorphic to one of 
the following$:$
\parno
$1)$ ${\rm Type}$ ${\rm I}:$ $X\us{\kap}{\otimes}{\ol{\kap}}$ is an 
abelian variety.
\parno
$2)$ ${\rm Type}$ ${\rm II}:$ 
$X\us{\kap}{\otimes}{\ol{\kap}}
=X_1\cup  X_2\cup \cdots \cup X_M$ 
is a circle of elliptic ruled surfaces and the two double 
curves on each of them are rulings. $\Phi^1(X)=2$ $($see the notation in 
$\S3)$. The dual graph $\Gamma(X)$ of $X$ is a circle.
\parno
$3)$  ${\rm Type}$ ${\rm  III}:$ $X\us{\kap}{\otimes}{\ol{\kap}}=
X_1\cup  X_2\cup \cdots \cup X_M$, where $X_i$ is a smooth rational surface, 
and the double curves on $X_i$ are rational
and form a cycle on $X_i$. The dual graph $\Gamma(X)$ of $X$ is a triangulation of 
the  $1$-dimensional complex torus.
\end{prop}
\begin{proof}
Since the smooth case follows from the table of [BM] p.\ 25, 
we have only to consider the degenerate cases.
Though the proof is the same as that in [Ku] pp.\ 966-967, we give a 
sketch of it.
If $X$ has a triple point, then all the double curves are rational and all the 
irreducible components are rational, and the topological Euler characteristic 
$\Gamma(X)$ is $\chi({\cal O}_X)=0$ (cf.\ [Ku] (2.2)). 
By (3.9) we have $h^1(\Gamma(X))=2$.
As in [Ku] we have 3).
If $X$ has no triple point,  all  double curves are 
elliptic curves
by the adjunction formula as in [Ku] p.\ 966. Since $\chi({\cal O}_X)=0$,
the irreducible components are elliptic ruled as in loc.\ cit.\ p.\ 967.  
$\Gamma(X)$ is a segment or 
a circle. We claim that the former case does not occur.
Indeed, if the former case occurred, 
$\Phi^1(X)=0$ and $h^1(\Gamma(X))=0$. It is easy to 
see that the dimension of $E_2^{-1,2}$ (resp.\  $E_2^{0,1}$) of 
$(3.0.1;p)$ is 1 (resp.\ 2). Hence $h^1_p(X^{\rm 
log})\leq 3$. However 
this contradicts the definition of the
log abelian surfaces. Hence we have 2). 
(Note that, in (10.3), we have used $(3.0.3;p)$ 
only in the case where $X$ has a triple point.)
\end{proof}
\parno
The analogue of (10.3) holds in the case ${\rm ch}\,\kap=0$.

\begin{prop}Let $X^{\rm log}/{\rm Spec}\,\kap^{\rm log}$ be 
a log abelian surface.
Then the following hold$:$
\parno
$1)$ If $X$ is of 
${\rm Type}$ ${\rm II}$ $($resp.\  ${\rm III})$, 
then the formal Picard group is isomorphic 
to an extension of the formal completion of a double elliptic curve by 
the multiplicative group 
$($resp.\  the product of the formal completion of two multiplicative 
groups$)$.
\parno
$2)$
If $X$ is of 
${\rm Type}$ ${\rm II}$ $($resp.\  ${\rm Type}$ ${\rm III})$, 
then the formal Brauer group $\wh{{\rm Br}}\,X$ ${\rm [AM]}$ is 
isomorphic to the formal completion of a double elliptic curve
$({\rm resp}$. the multiplicative group$)$.
\end{prop}
\begin{proof}
By (10.2.1), $H^2(X, {\cal O}_X)= \kap$ and 
$H^1(X, {\cal O}_X) \simeq \kap^{\oplus\, 2}$. (10.4) follows easily 
from the spectral sequence below stated in [RZS]
p.\ 124:
$$E_1^{i,j}=H^j(X^{(i+1)},(1+{\cal O}_{X^{(i+1)}} \otimes M)^*)
\Lo H^{i+j}(X,(1+{\cal O}_{X} \otimes M)^*),$$
\parno
which is obtained from the resolution of $1+{\cal O}_{X} \otimes M$:
$$ 0 \lo 1+{\cal O}_{X} \otimes M \lo 1+{\cal O}_{X^{(1)}} \otimes M
\lo 1+{\cal O}_{X^{(2)}} \otimes M \lo \cdots \lo 0,$$
\parno
where $M$ is a nilpotent quasi-coherent $\kap$-algebra. 
\end{proof}

\parno
We show the coincidence of the monodromy filtrations and the weight ones 
for a log abelian surface of Type 
II and projective Type III:
\begin{theo}Let $X^{\rm log}/{\rm Spec}\,\kap^{\rm log}$ be a  
SNCL  abelian
surface  of ${\rm Type}$ ${\rm I}$, ${\rm II}$ or ${\rm III}$. 
Then the following hold$:$
\parno
$1)$ The $\star$-adic $(\,\star=p,l\,)$ 
monodromy filtration and the weight 
one coincide   
for $X^{\rm log}/{\rm Spec}\,\kap^{\rm log}$ of ${\rm Type}$ ${\rm II}$
and  projective ${\rm Type}$ ${\rm III}$.
\parno
$2)$ The following hold$:$
\parno
${\rm a})$ $X$ is of ${\rm Type}$  ${\rm I}$  if and only if $N=0$ on 
$H^2_{{\rm log}}(X)$.
\parno
${\rm b})$  $X$ is of ${\rm Type}$ ${\rm II}$ if and only if $N\not=0$ and 
$N^2=0$ on $H^2_{{\rm log}}(X)$.
\parno
${\rm c})$ $X$ is of ${\rm Type}$ ${\rm III}$ if and only if $N^2\not=0$  
on $H^2_{{\rm log}}(X)$. 
\end{theo}
\begin{proof}By noting (3.14) the proofs for the $l$-adic case and the 
$p$-adic case are the same and we give the proof only for the latter case. 
\parno
1): We may assume that $\kap$ is algebraically closed.
If $X$ is of Type I, there is nothing to prove.
\par
Assume that $X$ is of Type II. 
Since the dual graph of $X$ is a circle, 
$E_2^{1,0}\simeq K_0\simeq E_2^{-1,4}$  and 
$E_2^{2,0}=E_2^{-2,4}=0$. Because $\nu \col E_2^{-1,3}
\os{\simeq}{\lo}E_2^{1,1}(-1)$ is an isomorphism 
by [Mok] 6.2.2, we have only to show the followings
$$\nu \col E_2^{-1,2} \os{\simeq}{\lo} E_2^{1,0}(-1), \leqno{(10.5.1)}$$
$$\nu \col E_2^{-1,4} \os{\simeq}{\lo} E_2^{1,2}(-1). \leqno{(10.5.2)}$$
\parno
Since  $\Phi^1(X)=2$, $E_2^{1,1}\simeq K_0^{\oplus\,2}$.
Let $X=\us{i\in{\mab Z}/m}{\bigcup}X_i$ be the sum of the irreducible components
with $C_i=X_i\cap X_{i+1}\not=\phi\;(\,i\in{\mab Z}/m\,)$. 
The inclusion $C_i \os{\subset}{\lo} X_i$ $(\,i\in{\mab Z}/m\,)$ induces an 
isomorphism
$H^1_{\rm crys}(X_i/W) \os{\simeq}{\lo}H^1_{\rm crys}(C_i/W)$.
Since $E_2^{1,1}\simeq K_0^{\oplus\,2}$,  we have $E_2^{0,1}
\simeq K_0^{\oplus\,2}$.
Let us consider the following morphism
$d_1^{-1,2} \col
E_1^{-1,2}=H^0_{\rm crys}(X^{(2)}/W)(-1)\otimes K_0 {\lo} 
E_1^{0,2}=H^2_{\rm crys}(X^{(1)}/W)\otimes K_0$.
The image of $\al=(a_1,a_2,\ldots, a_m) \in 
H^0_{\rm crys}(X^{(2)}/W)(-1)\otimes K_0$
is 
$(a_ic_{1,X_{i}}(C_i)-a_{i+1}c_{1,X_{i}}(C_{i+1}))_{i \in{\mab Z}/m}.$
Taking the cup product with a general fiber of $X_i$ $(\, 
i \in{\mab Z}/m\,)$, we see that $a_1=a_2=\cdots = a_{0}$.
Hence ${\rm Ker}\,d_1^{-1,2}=0$ or $\{(a,\ldots,a) \vert a\in 
K_0(-1)\}$. Here we have used the compatibility of the cup product of 
crystalline cohomologies and the intersections of the smooth divisors on a 
proper smooth surface due to Berthelot [DI1] (3.3).
However, since the rank of $H^1_{{\rm log}{\textrm -}{\rm crys}}(X/W)$ is $4$, 
we see that
$E_{2}^{-1,2}\simeq K_0$.
Because $\nu \col E_1^{-1,2} {\lo} E_1^{1,0}(-1)$ is the identity and 
$E_2^{-1,2}\simeq K_0$ and $E_2^{1,0}\simeq K_0$, we have only to show 
that $\nu$ is non-zero in order to show (10.5.1).
By the proof above $E_2^{-1,2}=\{(a, a,\ldots,a) \vert a \in K_0(-1)\} 
\subset H^0_{\rm crys}(X^{(2)}/W)(-1)\otimes K_0$.
On the other hand the boundary morphism
$$d_1^{0,0} \col E_1^{0,0}=\bigoplus_{i\in{\mab Z}/m}H^0_{\rm 
crys}(X_i/W)\otimes K_0 \lo E_1^{1,0}=\bigoplus_{i\in{\mab Z}/m}H^0_{\rm 
crys}(C_i/W)\otimes K_0$$
\parno
is given by $(a_1, a_2, \ldots, a_m)\lom (a_1-a_2, a_2-a_3, \ldots, 
a_m-a_1)$. Hence  the image of a non-zero element of $E^{-1,2}_2$ in 
$E^{1,0}_2$ is non-zero and  we have showed (10.5.1) for the log abelian 
surfaces of Type II.
(10.5.2) for the log abelian surfaces of Type II 
follows from (10.6) below.
\par
Next, assume that $X$ is of Type III and projective.
$E^{1,0}_2$ for $X^{\rm 
log}/{\rm Spec}\,\kap^{\rm log}$ is $2$-dimensional and $H^1
(X/(W,{\mab 
N}^m))\otimes K_0$ 
is $4$-dimensional. Hence $\nu \col E^{-1,2}_2 \lo  E^{1,0}_2(-1)$ is an 
isomorphism for $X^{\rm 
log}/{\rm Spec}\,\kap^{\rm log}$ by (10.7) below.
$\nu^2 \col  E_{\infty}^{-2,4} \lo
E_{\infty}^{2,0}(-2)$ also is an isomorphism by the argument of [Mok] \S6.
\parno
2): If  $X$ is of Type I, there is nothing to prove. If  $X$ is of Type II, 
$N\not=0$  and $N^2=0$ by 1) and the proof of (3.6). If  $X$ is of Type III, 
$E_{2}^{-2,4}\simeq K_0$ and $E_{2}^{2,0}\simeq K_0$. 
As in 1), $\nu^2 \col E_{2}^{-2,4} \lo 
E_{2}^{2,0}(-2)$ is an isomorphism and hence $N^2$ is not 0.
\end{proof}

\begin{lemm}
Let $Y^{\rm log}/{\rm Spec}\,\kap^{\rm log}$ be a proper SNCL
variety and let $E_r^{\bul,\bul}$ be the $E_r$-terms of the spectral 
sequence of $(3.0.1;\star)$ for $Y^{\rm log}$ $(\,\star=p,l\,)$. 
Let $k$ be a non-negative integer.
If $\nu^k \col E_2^{-k,i+k} \lo E_2^{k,i-k}(-k)$ is an isomorphism, then
$\nu^k \col E_2^{-k,2d-i+k}\lo E_2^{k,2d-i-k}(-k)$ is an isomorphism.
\end{lemm}
\begin{proof}Because the proofs for the $p$-adic case and the $l$-adic case 
are the same, we give it only for the former case.
By substituting $j'=j+k$,
$E_1^{k,i-k}= \us{\us{j^{'}\geq k}{j^{'}\geq 0}}{\oplus}
H^{i-2j^{'}+k}(Y^{(2j^{'}-k+1)})(-j'-k) 
= \us{\us{j\geq -k}{j\geq 0}}{\oplus}
H^{i-2j-k}(Y^{(2j+k+1)})(-j)
=E_1^{-k, i+k}(k).$
By the constructions and the identifications in [Mok] 3.22 carefully,
we see that $\nu^k \col E_1^{-k,i+k} \lo E_1^{k,i-k}(-k)$ is the identity.
By taking the duality (the proof of [Mok] 4.12) 
we obtain (10.6).
\end{proof}

The following has been proved in [Na6].
\begin{lemm}
Let $Y^{\rm log}/{\rm Spec}\,\kap^{\rm log}$ be a projective  SNCL variety.
Then the monodromy operator
$N \col E_2^{-1,2} {\lo} E_2^{1,0}(-1)$ 
$($resp.\ $N \col E_2^{-1,2d} {\lo} E_2^{1,2d-2}(-1)\,)$ is 
injective $($resp.\ surjective$)$
for the $p$-adic and $l$-adic weight spectral 
sequences of $(3.0.1;\star)$ $(\,\star=p,l\,)$.
\end{lemm}

In order to prove (10.9) and (10.12) below we need the following lemma.
\begin{lemm}Let  $\kap$ be a field of characteristic $p\geq 0$.
Let $X^{\rm log}/{\rm Spec}\, \kap^{\rm log}$ be a log abelian surface of 
${\rm Type}$ ${\rm II}$. Let the notations $m$, $C_i$, $X_i$ be as in the 
proof of $(10.5)$ and let 
$\iota_i^j \col C_i \lo X_j$ $(\, j=i, i+1\,)$ be the inclusion.
Then the following hold$:$
\parno
$1)$ Let $\Lam_l$ be ${\mab Z}_l$ or ${\mab F}_l$. Then
$${\rm Ker}(d^{0,1}_{1,l} \col \us{i\in {\mab 
Z}/m}{\bigoplus}H^1_{\rm et}(\ol{X}_{i},\Lam_l) \owns 
(a_i)_{i\in {\mab Z}/m} \lom
(\iota_i^{i\,*}(a_i)-\iota_i^{i+1\,*}(a_{i+1}))_{i\in {\mab Z}/m}
\in \us{i\in {\mab Z}/m}{\bigoplus}H^1_{\rm et}(\ol{C}_{i},\Lam_l))$$
\parno
is equal to 
$$\{ (a_i)_{i\in {\mab Z}/m} \in \us{i\in {\mab 
Z}/m}{\bigoplus}H^1_{\rm et}(\ol{X}_{i},\Lam_l)\, \vert  
a_i=(\iota_{i-1}^{i\,*})^{-1}\iota_{i-1}^{i-1\,*}(a_{i-1}),
\forall i \in {\mab Z}/m\} \simeq H^1_{\rm 
et}(\ol{X}_{1},\Lam_l).$$
\parno
$2)$ If $\kap$ is a perfect field of finite characteristic $p>0$,
$${\rm Ker}(d^{0,1}_{1,p} \col \us{i\in {\mab 
Z}/m}{\bigoplus}H^1_{\rm crys}(X_i/W(\kap)) \owns 
(a_i)_{i\in {\mab Z}/m} \lom $$
$$(\iota_i^{i\,*}(a_i)-\iota_i^{i+1\,*}(a_{i+1}))_{i\in {\mab Z}/m}
\in \us{i\in {\mab Z}/m}{\bigoplus}H^1_{\rm crys}(C_i/W(\kap)))$$
\parno
is equal to $H^1_{\rm crys}(X_1/W(\kap)).$
\parno
$3)$ 
$${\rm Ker}(d^{0,1}_{1,{\rm dR}} \col \us{i\in {\mab 
Z}/m}{\bigoplus}H^1_{\rm dR}(X_i/\kap) \owns 
(a_i)_{i\in {\mab Z}/m} \lom
(\iota_i^{i\,*}(a_i)-\iota_i^{i+1\,*}(a_{i+1}))_{i\in {\mab Z}/m}
\in \us{i\in {\mab Z}/m}{\bigoplus}H^1_{\rm dR}(C_i/\kap))$$
\parno
is equal to 
$H^1_{\rm dR}(X_1/\kap).$
\parno
$4)$ 
$${\rm Ker}(d^{0,1}_{1,{\cal O}} \col \us{i\in {\mab 
Z}/m}{\bigoplus}H^1(X_i,{\cal O}_{X_{i}}) \owns 
(a_i)_{i\in {\mab Z}/m} \lom
(\iota_i^{i\,*}(a_i)-\iota_i^{i+1\,*}(a_{i+1}))_{i\in {\mab Z}/m}
\in \us{i\in {\mab Z}/m}{\bigoplus}H^1(C_i,{\cal O}_{C_{i}}))$$
\parno
is equal to 
$H^1(X_1,{\cal O}_{X_{1}}).$
\parno
$5)$
$${\rm Ker}(d^{0,1}_{1,{\Om}} \col \us{i\in {\mab 
Z}/m}{\bigoplus}H^0(X_i,\Om^1_{X_{i}/\kap}) \owns 
(a_i)_{i\in {\mab Z}/m} \lom
(\iota_i^{i\,*}(a_i)-\iota_i^{i+1\,*}(a_{i+1}))_{i\in {\mab Z}/m}
\in \us{i\in {\mab Z}/m}{\bigoplus}H^0(C_i,\Om^1_{C_{i}/\kap}))$$
\parno
is equal to 
$H^0(X_1,\Om^1_{X_{1}/\kap}).$
\end{lemm}
\begin{proof}1), 2): Because the proof of 1) for the case $\Lam_l={\mab Z}_l$
and that of 2) are the same, we prove 
only 2). It is easy to see that 
$${\rm Ker}\,d^{0,1}_{1,p} =
\{ (a_i)_{i\in {\mab Z}/m} \in \us{i\in {\mab 
Z}/m}{\bigoplus}H^1_{\rm crys}(X_i/W(k))\, \vert \, \iota_{1}^{1\,*}(a_1)
=\iota_{1}^{2\,*}(\iota_{2}^{2\,*})^{-1}\cdots (\iota_{0}^{0\,*})^{-1}
\iota_{0}^{1\,*}(a_1),$$
$$a_2=(\iota_{1}^{2\,*})^{-1}\iota_{1}^{1\,*}(a_1), \ldots,  
a_0=(\iota_{0}^{0\,*})^{-1}\iota_{0}^{1\,*}(a_1)\}.$$
Since $\Phi^1(X)=2$, ${\rm dim}_{K_{0}}\,{\rm Coker}\,d^{0,1}_{1,p}\otimes K_0=2$ 
and hence ${\rm dim}_{K_{0}}{\rm Ker}\,d^{0,1}_{1,p}\otimes K_{0} =2$.
2) follows from this and an easy calculation. 1) for the case 
$\Lam_l={\mab F}_l$ follows from 1) for the case $\Lam_l={\mab Z}_l$ 
and an easy calculation.
\parno
3): We may assume that $\kap$ is algebraically closed.
If $p$ is positive, 3) follows from 2) by the 
base change $\us{W}\otimes \ol{\kap}$. If $p$ is 
$0$, 3) follows from an equality $\Phi^1(X)=2$.
\parno
4): The statement 4) is a restatement of a part of (10.4).
\parno
5):   5) follows from 3) and 4).
\end{proof}

\begin{prop}Let $X^{\rm log}/{\rm Spec}\, \kap^{\rm log}$ be a log 
abelian surface of ${\rm Type}$ ${\rm II}$. Then the following hold$:$
\parno
$1)$ $($cf.\ {\rm Persson} $[{\rm P}]$ ${\rm III}$ $(3.3.1))$ Assume that 
$\kap$ is algebraically closed. The self-intersections of all 
double curves are $0$. All the irreducible components are relatively 
minimal.
\parno
$2)$
${\rm dim}_{\kap}H^0(X,\Lambda_{X/\kap}^{1})=2$  and 
the log etale $($resp.\ crystalline$)$ cohomology $H^i_{{\rm 
log}{\textrm -}{\rm et}}(\ol{X},{\mab Z}_l)$
$($resp.\ $H^i_{{\rm log}{\textrm -}{\rm crys}}(X/W)\,)$ 
$(\, i=0,1,2,3,4\,)$ 
is a free module of rank $1,4,6,4,1$ $($resp.\ if $\kap$ is a perfect field 
of finite characteristic$)$.   
\end{prop}
\begin{proof}
1): Here we treat only the case ${\rm ch}\,\kap=p>0$.
Because $(1,\ldots,1)\in 
H^0_{{\rm log}{\textrm -}{\rm crys}}(X^{(2)}/W)\otimes K_0$ is an element of 
${\rm Ker}\,d_1^{-1,2}(1)$ (the proof of (10.5) 1)), 
we see that $C_i^2=0$ by considering  
the intersection of $C_i-C_{i+1}$ with $C_i$ in $H^2(X^{(1)}/W)(1)$.
The rest of the proof is the same as that of [P] III (3.3.1). Indeed, 
because $K_{X_{i}}+C_i+C_{i+1}=0$ by the definition of the log abelian surfaces,
$K_{X_{i}}^2=0$ and hence $X_i$ is minimal by [Ha] V (2.11), (3.3).
\parno
2): (We can show 2) following the proof of [Fr] (5.9). The 
following proof for the fact ${\rm dim}_{\kap}H^0(X,\Lambda_{X/\kap}^{1})=2$ 
is essentially the same as that of loc.\ cit.\ (5.9). 
However it is shorter and more natural.)
We may assume that $\kap$ is algebraically closed. Here we treat only the 
case  ${\rm ch}\,\kap>0$.
Let us consider the spectral sequence (4.1.1) for $n=1$.
By (10.8) 5), $E_2^{0,1}(1;1)=E_{\infty}^{0,1}(1;1)$ 
of the spectral sequence (4.1.1) is 1-dimensional.
As in the proof of (10.5) 1) we see
that the kernel $E_2^{-1,2}(1;1)$ of 
$d_1^{-1,2} \col H^0(Y^{(2)},{\cal O}_{Y^{(2)}})(-1) \lo H^1(Y^{(1)},
\Om_{Y^{(1)}/\kap}^1)$
is $0$ or $\{\,(a,\ldots,a)\,\vert\, a\in \kap(-1)\,\}$. Hence we see that  
${\rm dim}_{\kap}H^0(X,\Lam_{X/{\kap}}^1)\leq 2$.
By the log universal coefficient theorem 
(cf.\ [Ber] VII (1.1.11) and [BO] 7.26.2) there is an exact sequence
$$ 0 \lo H^i_{{\rm log}{\textrm -}{\rm crys}}(X/W)\otimes \kap \lo
 H^i_{{\rm log}{\textrm -}{\rm 
dR}}(X/{\kap}) \lo {\rm 
Tor}_1^{W}(H^{i+1}_{{\rm log}{\textrm -}{\rm crys}}(X/W), \kap)\lo 0.$$
Since ${\rm dim}_\kap  H^1_{{\rm log}{\textrm -}{\rm crys}}(X/W)\otimes 
\kap =4$ and ${\rm dim}_{\kap}H^1(X,{\cal O}_X)= 2$, 
we see that ${\rm dim}_{\kap}H^1_{{\rm log}{\textrm -}{\rm dR}}(X/{\kap})=4$, 
${\rm dim}_{\kap}H^0(X,\Lam_{X/{\kap}}^1)= 2$,
${\rm Ker}\,d_1^{-1,2}=\{\,(a,\ldots,a)\,\vert\, a\in \kap(-1)\,\}$
and that $H^2_{{\rm log}{\textrm -}{\rm crys}}(X/W)$ is a free 
$W$-module. 
Next we show that $H^3_{{\rm log}{\textrm -}{\rm crys}}(X/W)$ is a free 
$W$-module. Indeed, by Hyodo-Tsuji's Poincar\'{e} duality [Hy2] (3.7),
[TT2, (5.6)], 
${\rm dim}_{\kap}H^3_{{\rm log}{\textrm -}{\rm dR}}(X/\kap)=3$ and 
${\rm dim}_{K_{0}}
H^3_{{\rm log}{\textrm -}{\rm crys}}(X/W)\otimes K_0=3$. Hence 
$H^3_{{\rm log}{\textrm -}{\rm crys}}(X/W)$ is free. 
By using \S13 3) and (12.1) 2) below, ${\rm dim}_{\kap}H^2_{{\rm 
log}{\textrm -}{\rm dR}}(X/\kap)=6$. Thus
we see that $H^2_{{\rm log}{\textrm -}{\rm crys}}(X/W)$ is a free 
$W$-module of rank 6. 
\par
Next we consider the $l$-adic case.
By [NC1] (5.5.2) or [KK2] 
the complex $R\Gamma(X^{\rm log},{\mab Z}_l)$ is perfect 
(cf.\ [SGA $4\dfrac{1}{2}$] Rapport (4.7), (4.8), (4.9)).
Hence the universal coefficient theorem for the log etale cohomologies 
holds. By using (10.2) 1), 3), 
$H^1_{{\rm log}{\textrm -}{\rm et}}(\ol{X},{\mab Z}_l)$
is free and its  rank is $4$ by (3.14).
By the same argument as in the $p$-adic case and (10.8) 1), we see that
${\rm dim}_{{\mab F}_l}H^1_{{\rm log}{\textrm -}{\rm et}}(\ol{X},{\mab 
F}_l)=4$ 
and thus we see 
that $H^2_{{\rm log}{\textrm -}{\rm et}}(\ol{X},{\mab Z}_l)$ is a free 
${\mab Z}_l$-module. By (3.14), its  rank is 6.
\end{proof}

\begin{coro}Let $X_i$ be an irreducible component of a log abelian surface 
of Type ${\rm II}$. Let ${\cal E}$ be a vector bundle of rank $2$ on the 
double elliptic curve corresponding to $X_i$. Assume that  ${\cal E}$ is 
normalized $[{\rm Ha}]$ ${\rm V}$ $(2.8.1)$. Then ${\rm deg}\,{\cal E}=0$.
\end{coro}
\begin{proof}Put $d={\rm deg}\,{\cal E}$.
Let $C_0$ be the section of $X_i$ which is 
constructed in loc.\ cit.\ (2.8.1). Then $C_0^2=d$. Let $C\not=C_0$ 
be another section of $X_i$. Then $C$ is numerically equivalent to 
$C_0+aF$ $(\,a\in {\mab Z}\,)$ loc.\ cit.\ (2.9).
Since $C\not=C_0$, $d+a=C_0\cdot C\geq 0$. Hence 
$C^2=d+2a\geq -d$.
First assume that ${\cal E}$ is decomposable. Then $d\leq 0$ loc.\ cit.\ (2.12).
If $d<0$, the self-intersection of any section of $X_i$ which is different 
from $C_0$ is non-zero. This 
contradicts (10.9) 1). Next assume that ${\cal E}$ is indecomposable.
Then $d= 0$ or $1$ loc.\ cit.\ (2.15). If $d=1$, then 
$C^2=1+2a\not=0$. Therefore we obtain (10.10).
\end{proof}

\par
In order to prove (10.13) below we need the concept of a finite graph.
Let $\Gamma=(V,E,\delta_0, \delta_1)$ be a finite graph,
where $V$ and $E$ are finite sets, and
$\delta_{i} \col E \lo V$ $(\,i=0,1\,)$ is a map.
An element of $V$ (resp.\  $E$) is called a vertex (resp.\  edge).
$\delta_{i}$ is called an incidence relation.
$\delta_{0}(e)$ (resp.\  $\delta_{1}(e)$) $(e\in E)$ is called an initial (resp.\  
terminal) point of $e$.
Let ${\cal A}$ be an abelian category.
Assume that there is a functor 
$${\cal H} \col V\coprod E \lo {\cal A}$$
such that $\delta_{i}$ induces an isomorphism:
$\delta_i^*=\delta_i(e,v)^* 
\col {\cal H}(v) \os{\simeq}{\lo}  {\cal H}(e)$, where $v\in
\delta_0^{-1}(\{e\})\cup \delta_1^{-1}(\{e\})$.
Let $\gamma$ be an oriented closed path of $\Gamma$.
Let $v_0=v, v_1,\ldots, v_{s-1}, v_s=v$ be the points of $\gamma$ such that 
the ``next" vertex of $v_i$ is $v_{i+1}$ and let $e_i\subset \gamma$ be the edge 
whose initial (resp.\  terminal) point is $v_i$ (resp.\  $v_{i+1}$).
Then, for a vertex $v$, we have an isomorphism $\Theta^{\cal H}(\gamma,v)$
of ${\cal H}(v)$ as the composite of the following morphisms:
$${\cal H}(v_0) \os{\delta_0^*}{\lo} {\cal H}(e_0)
\os{(\delta_1^*)^{-1}}{\lo}{\cal H}(v_1)
\lo \cdots \lo 
{\cal H}(v_{s-1})\os{\delta_0^*}{\lo}{\cal H}
(e_{s-1})\os{(\delta_1^*)^{-1}}{\lo}{\cal H}(v_s).$$ 

\begin{defi}
We call the automorphism above $\Theta^{\cal H}$ of ${\cal H}(v)$
the {\it monodromy automorphism} of $(\gamma,v)$ with respect to a functor ${\cal H}$.
\end{defi}

\par
We apply the above definition to a dual graph of a connected surface over a 
field.
Let $m\geq 2$ be an integer. Let $\kap$ be a field and 
let $Y=\us{i\in {\mab Z}/m}\cup Y_i$ be 
the sum of the geometrically irreducible components of a surface over $\kap$.
Assume that the dual graph is a circle and that 
$D_i:=Y_i\cap Y_{i+1}$ is a geometrically irreducible 
double curve. Let $\iota_i^j \col D_i \lo 
Y_j$ $(j=i,\;i+1)$ be the inclusion. 
Take a functor ${\cal H}$ 
from the category of varieties over $\kap$ to an abelian category.
We assume that
$\iota_i^j$ induces an isomorphism
$$ (\iota_i^j)^* \col {\cal H}(Y_j) \os{\simeq}{\lo} {\cal H}(C_i) 
\leqno{(10.11.1)}$$
\parno
for all $i$ and $j$.
In this situation we have a monodromy automorphism
$\Theta^{\cal H}([Y_j])=\Theta^{\cal H}(\gamma_j,[Y_j])$ 
$(\,j\in {\mab Z}/m\,)$ of a circle $\gamma_j \col [Y_j] \lo [Y_{j+1}]
\lo \cdots \lo [Y_{j-1}] \lo [Y_j]$ of the dual graph $\Gamma(Y)$.
Here $[*]$ means the vertex corresponding to  an irreducible component $*$.

\begin{lemm}
Let $\kap$ be an algebraically closed field and let $X^{\rm log}/{\rm 
Spec}\,\kap^{\rm log}$ be a log 
abelian surface 
of ${\rm Type}$ ${\rm II}$ and let 
$H^{\bullet}$ be the functor of the crystalline cohomologies over 
the Witt ring or the $l$-adic cohomologies with ${\mab Z}_l$-coefficient 
$(\,l\not={\rm ch}\,k\,)$ from the category of the proper smooth  
varieties over $\kap$ to the obvious 
appropriate abelian category. Let $\{X_j\}_{j\in {\mab Z}/m}$ be the irreducible components 
of $X$. Then the monodromy automorphism
$\Theta^{H^{1}}([X_j])$ is the identity 
on ${H^{1}}(X_j)$ for all $j\in {\mab Z}/m$.
\end{lemm}
\begin{proof}Since all the irreducible components of $X$ are ruled surfaces, 
(10.11.1) for $H^{1}$ is satisfied.
(10.12) follows immediately from the proof of (10.8).
\end{proof}

The proof of (10.13) below is more delicate than that of (8.5).
\begin{prop}
Let $X^{\rm log}/{\rm Spec}\,\kap^{\rm log}$ be a log abelian surface of 
${\rm Type}$ 
${\rm II}$. Let $j$ be $1$ or $2$ and let $m$ be the number of the 
irreducible components of the double curves of $X$. 
Then the monodromy operator $N^{(j)}_p$ $($resp.\ 
$N^{(j)}_l)$ on 
$H^j_{{\rm log}{\textrm -}{\rm crys}}(X/W)$ $($resp.\ 
$H^j_{{\rm log}{\textrm -}{\rm 
et}}(\ol{X},{\mab Z}_l))$ is expressed as $N^{(j)}_p=mN^{(j)'}_p$ $($resp.\   
$N^{(j)}_l=mN^{(j)'}_l$, where 
$N^{(j)'}_p \col  H^j_{{\rm log}{\textrm -}{\rm crys}}(X/W) \lo 
H^j_{{\rm log}{\textrm -}{\rm crys}}(X/W)(-1)$ 
$($resp.\ $N^{(j)'}_l \col H^j_{{\rm log}{\textrm -}{\rm 
et}}(\ol{X},{\mab Z}_l) \lo 
H^j_{{\rm log}{\textrm -}{\rm 
et}}(\ol{X},{\mab Z}_l))(-1)\,)$ is primitive.
\end{prop}
\begin{proof}We give a proof only for the $p$-adic case.
The proof for the case $j=1$ is similar and easier than the case
$j=2$ and we prove (10.13) only for $j=2$.
We consider the weight spectral sequence $(3.1.1;p)$ for $n=\infty$.
Let the notation be as in (10.8).
Let us put $L:=W^2$.
We fix an isomorphism 
$\al \col H^1_{\rm crys}(X_{1}/W) \os{\simeq}{\lo} L$.
Then we have the following isomorphisms 
$$\al \circ (\iota_1^{1\,*})^{-1}\circ \cdots \circ  \iota_{k-1}^{k\,*}\col 
H^1_{\rm crys}(X_{k}/W) \os{\simeq}{\lo} L,$$
$$\al \circ (\iota_1^{1\,*})^{-1}\circ \cdots \circ  \iota_{k-1}^{k\,*}
\circ (\iota_k^{k\,*})^{-1} \col H^1_{\rm crys}(C_{k}/W) \os{\simeq}{\lo} L
\quad (\, 1\leq k \leq m,\;\iota^0_{-1}:={\rm id}\,).$$
We identify the crystalline cohomologies above with $L$ by the isomorphisms 
above.
Then 
the exact sequence
$$ E_1^{0,1} \lo E_1^{1,1} \lo E_2^{1,1} \lo 0$$
\parno
of the spectral sequence $(3.1.1;p)$
is identified with
$$L^{m} \lo L^m \os{\rm sum}{\lo} L \lo 0.$$ 
Indeed, by (10.12),  the following morphism
$$L^{\oplus\,2} = H^1_{\rm crys}(X_{0}/W)\oplus H^1_{\rm crys}(X_{1}/W) 
\os{\iota_0^{0\,*}-\iota_0^{1\,*}}{\lo} 
H^1_{\rm crys}(C_{m}/W)=L$$
\parno
is $L^{\oplus\,2}\owns (a,b) \lom a-b\in L$.
The rest of the proof is the same as that of (8.5).
\end{proof}

\parno
The proof of (10.14) below is influenced by that of [Mok] 5.9
and (10.14) is a special case of a result [CI] Th.\ 1.
\begin{theo}
Let $X_L$ be an abelian surface over a local field $L$ of mixed 
characteristics. Let $p>0$ be the characteristic of the residue field.
If $p\not=2,3$,
then $X_L$ has good reduction if and only if the $p$-adic representation 
$H^1(X_L\us{L}{\otimes} \ol{L}, {\mab Q}_p)$ is crystalline\footnote[1]{In 
[Kaw1] it is claimed that
the minimal model theory is 
characteristic-free. However the argument of \S3 in [Kaw1] is not valid for 
$p=2,3$ as Matsuki has pointed out [Kaw2]. For this reason we make the 
restriction on the characteristic for safety}.  Moreover, 
$H^1(X_L\us{L}{\otimes} \ol{L}, {\mab Q}_p)$ is crystalline if and 
only if  $H^2(X_L\us{L}{\otimes} \ol{L}, {\mab Q}_p)$ is so.
\end{theo}
\begin{proof}Let $A$ be the integer ring of $L$. Assume that 
$H^1(X_L\us{L}{\otimes} \ol{L}, {\mab Q}_p)$ is crystalline.
Since  $H^2_{{\rm et}}(X_L\us{L}{\otimes} \ol{L}, 
{\mab Q}_p)=\os{2}{\bigwedge}H^1_{{\rm et}}(X_L\us{L}{\otimes} \ol{L}, 
{\mab Q}_p)$,  $H^2(X_L\us{L}{\otimes} \ol{L}, {\mab Q}_p)$ is crystalline 
by [Fo1] (3.4.1), (3.4.3).
Assume that 
$H^2(X_L\us{L}{\otimes} \ol{L}, {\mab Q}_p)$ is crystalline.
By [Fo1] (7.5.1) and (7.5.3) ii) we can replace $L$ by a finite 
extension of $L$.  Hence we may assume that $X_L$ has semistable 
reduction over $A$ by [SGA7-I] Exp.\ I (6.1) (Exp.\ IX (3.6)), [K\"{u}] I (4.6). 
By blowing up, we may assume that the special fiber is a SNCL variety.
By theory of minimal models of 
semistable
models [Kaw1] (5.7), there exists a semistable family ${\cal X}$ over $A$ 
such that the relative canonical sheaf $\Lambda_{{\cal X}/A}^{2}$ 
is trivial. Let $X^{\rm log}/{\rm Spec}\,\kap^{\rm log}$ be the special fiber 
of ${\cal X}/A$ with canonical log structures.
By the assumption the monodromy 
operator on $H^2_{{\rm log}{\textrm -}{\rm crys}}(X/W)\otimes K_0$ 
is trivial by [Fo2] (5.5.1) and by ${\rm 
C}_{\rm st}$, which has been proved in [TT1, (0.2)].
Therefore, by (10.5) 2), $X$ is smooth and $X_L$ has good reduction over $A$.
The converse follows from a special case of [TT1, (0.2)].
\end{proof}

\begin{rema}
1) By (8.3) one is able to expect the following:
a $K3$ surface over $L$ has good reduction if and only if its $p$-adic 
second
cohomology is crystalline and if and only if its $l$-adic 
second
cohomology is unramified.
\parno
2) In [Na6] we have proved  [CI] Th.\ 1 in a different way.

\end{rema}

\section{Log hyperelliptic surfaces and log quasi-hyperelliptic surfaces}
In this section we investigate some properties of 
the log (quasi-)hyperelliptic surfaces.
The proofs for the following results are almost the same as that in \S10.
For this reason we omit proofs in many cases.

We define the log hyperelliptic surfaces and the log quasi-hyperelliptic surfaces
as follows (cf.\ [La], [BM]):

\begin{defi}Let $\kap$ be a field of characteristic $p\geq 0$ and let 
$X^{\rm log}/{\rm Spec}\,\kap^{\rm log}$ be a proper NCL  variety 
of pure dimension 2. We call $X^{\rm log}/{\rm Spec}\,\kap^{\rm log}$ 
a {\it NCL} ({\it quasi}-){\it hyperelliptic surface}
$\Lambda_{X/\kap}^{2\,{\rm log}}$ is torsion in ${\rm Pic}\,X$,
the Euler characteristic $\chi({\cal O}_X)$ is 0
and the following condition is satisfied if 
$p>0$ (resp.\  $p=0$): ${\rm dim}_{{\rm Frac}\,W(\ol{\kap})}
H^1_{{\rm log}{\textrm -}{\rm crys}}
(X\us{\kap}{\otimes}\ol{\kap}/W(\ol{\kap}))\otimes {\rm 
Frac}\,W(\ol{\kap})=2$,
(resp.\   ${\rm dim}_{\kap}H^1_{{\rm log}{\textrm -}{\rm 
dR}}(X/{\kap})=2$).
\end{defi}

\begin{prop}[{cf. Persson [P] III (3.3.1)}] \label{th:pscl}
Let $X^{\rm log}/{\rm Spec}\,\kap^{\rm log}$ 
be a SNCL $($quasi-$)$hyperelliptic
surface. 
Assume that $(3.0.3;p)$ for $X^{\rm log}/{\rm Spec}\,\kap^{\rm log}$  holds.
Then the underlying scheme $X\us{\kap}{\otimes}\ol{\kap}$ is isomorphic to 
one of 
the following$:$
\parno
$1)$ ${\rm Type}$ ${\rm I}:$ $X\us{\kap}{\otimes}{\ol{\kap}}$ is a
smooth $($quasi-$)$hyperelliptic surface.
\parno
$2)$ ${\rm Type}$ ${\rm II}$-${\rm a}:$ 
$X\us{\kap}{\otimes}{\ol{\kap}}
=X_1\cup  X_2\cup \cdots \cup X_m$ 
is a circle of elliptic ruled surfaces 
and the two double 
curves on each of them are rulings. The dual graph of $X$ is a circle.
$\Phi^1(X)=0$.
\parno
$3)$ ${\rm Type}$ ${\rm II}$-${\rm b}:$ 
$X\us{\kap}{\otimes}{\ol{\kap}}
=X_1\cup  X_2\cup \cdots \cup X_M$ 
is a chain of elliptic ruled surfaces and the one or two double 
curves on each of them are rulings. The dual graph of $X$ is a segment.
\parno
$4)$  ${\rm Type}$ ${\rm  III}:$ $X\us{\kap}{\otimes}{\ol{\kap}}=
X_1\cup  X_2\cup \cdots \cup X_M$, where $X_i$ is a smooth rational surface 
and the double curves on $X_i$ are rational
and form a cycle on $X_i$. 
The dual graph of $X$ is a triangulation  of 
Klein's bottle, i.e.,\ the connected sum of two ${\mab 
P}^2({\mab R})$.
\end{prop}
\begin{proof}
We give a sketch of the proof of 4). 
As in [Ku], if there is a triple point, we see that all the irreducible 
components are rational and all the double curves are rational. By (3.9) 
we have $h^1(X^{\rm log})=2h^1(\Gamma)$ and hence $h^1(\Gamma)=1$.
By the classification of the topological compact surfaces without borders, 
we see that the dual graph is a triangulation  of 
Klein's bottle.
\end{proof}

\parno
An analogue  of (11.2) holds in the case ${\rm ch}\,\kap=0$.

\begin{prop}
$1)$ If $X$ is of ${\rm Type}$ ${\rm II}$-${\rm a}$, 
${\rm Type}$  ${\rm II}$-${\rm b}$ and ${\rm Type}$ ${\rm III}$,  
the formal Picard group $\wh{{\rm Pic}}\,X$ is 
isomorphic to the formal completion of the multiplicative group,
the double elliptic curve, and the multiplicative group, respectively.
\parno
$2)$ If $X$ is of ${\rm Type}$ ${\rm II}$-${\rm a}$, 
${\rm Type}$  ${\rm II}$-${\rm b}$ or ${\rm Type}$ ${\rm III}$, then
the formal Brauer group $\wh{{\rm Br}}\,X$ ${\rm [AM]}$ is 
isomorphic to the trivial group.
\end{prop}
\begin{proof}The proof is the same as that in (10.4).
\end{proof}

\begin{prop}$1)$ Let $X^{\rm log}/{\rm Spec}\,\kap^{\rm log}$ 
be a SNCL $($quasi-$)$hyperelliptic
surface of ${\rm Type}$ ${\rm II}$-${\rm a}$ or 
${\rm Type}$ ${\rm II}$-${\rm b}$. 
Then ${\rm dim}_{\kap}H^0(X,\Lambda_{X/\kap}^{1})=1$ and 
the log etale $($resp.\ crystalline$)$ cohomologies
$H^i_{{\rm log}{\textrm -}{\rm et}}(\ol{X},{\mab Z}_l)$
$(${\rm resp}.\ $H^i_{{\rm log}{\textrm -}{\rm crys}}(X/W)\,)$ $(\, i=0,1,2,3,4\,)$
are free $($resp.\ if $\kap$ is a perfect field of positive characteristic$)$. 
\parno
$2)$ If $X^{\rm log}$ is of ${\rm Type}$ ${\rm II}$-${\rm a}$,
then the following hold$:$
the monodromy automorphism $\Theta^{H^{1}}([X_j])$ $($see $(10.11)$  
for the definition$)$  of 
$H^1_{\rm crys}(X_j/W)$ and $H^1_{\rm et}(\ol{X}_j,{\mab Z}_l)$
$(j\in {\mab Z}/m)$ has no fixed elements other than $0$.
The self-intersections of all double curves of $X\us{\kap}{\otimes}\ol{\kap}$ 
are $0$. All the irreducible components are 
relatively minimal. The degree of the normalized vector bundle of each 
irreducible component of $X\us{\kap}{\otimes}\ol{\kap}$ is $0$.
\parno
$3)$ If $X^{\rm log}$ is of ${\rm Type}$ ${\rm II}{\textrm -}{\rm b}$ 
and if it is the special fiber of a semistable family over a 
complete discrete valuation ring, then all irreducible 
components of $X$ are minimal.
\end{prop}
\begin{proof}1), 2):
The proof is an analogue of (10.9), (10.10) and (10.12). 3): By the table 
[BM] p.\ 25 and [FK] (cf.\ [NC2] (4.2)), 
$h^2_l(X^{\rm log})=2$. Let $D$ be the number of the double 
curves.  By (3.10) 2) and [RZ] (2.13), 
$h^2(X^{(1)})=2(D+1)$ and hence all irreducible 
components of $X$ are minimal.
\end{proof}

\begin{theo}Let $X^{\rm log}/{\rm Spec}\,\kap^{\rm log}$ 
be a SNCL  
$($quasi-$)$hyperelliptic surface. 
Assume that $X$ is of ${\rm Type}$ ${\rm II}$-${\rm a}$,
${\rm Type}$  ${\rm II}{\textrm -}{\rm b}$ or projective ${\rm Type}$ ${\rm III}$. Then  
the following hold$:$
\parno
$1)$ The $\star$-adic $(\,\star=p,l\,)$ 
monodromy filtration and the weight 
one coincide   for 
$X^{\rm log}/{\rm Spec}\,\kap^{\rm log}$.
\parno
$2)$ $N=0$ on 
$H^2_{\rm log}({X})$.
\parno
$3)$ If $X$ is of ${\rm Type}$ ${\rm II}$-${\rm a}$, 
then the monodromy operator $N_p$ $($resp.\ $N_l)$
on $H^1_{{\rm log}{\textrm -}{\rm crys}}(X/W)$ $($resp.\ $H^1_{{\rm log}{\textrm -}{\rm 
et}}(\ol{X},{\mab Z}_l))$ is expressed as $N_p=mN'_p$
$($resp.\ $N_l=mN_l')$, where $m$ is the number of the irreducible 
components of the double curves of $X$ and 
$N'_p \col  H^1_{{\rm log}{\textrm -}{\rm crys}}(X/W) \lo 
H^1_{{\rm log}{\textrm -}{\rm crys}}(X/W)(-1)$ 
$($resp.\ $N'_l \col H^1_{{\rm log}{\textrm -}{\rm 
et}}(\ol{X},{\mab Z}_l) \lo 
H^1_{{\rm log}{\textrm -}{\rm 
et}}(\ol{X},{\mab Z}_l)(-1)\,)$ is primitive.
\end{theo}
\begin{proof}The proof of 1) is the same as that of (10.5).
The proofs of  2) and 3) are analogues of those in  (10.5) and (10.13).
\end{proof}

\section{Log Hodge-de Rham spectral sequences of degenerate surfaces}

\begin{prop}Let $Y^{\rm log}$ be a proper NCL surface over ${\rm 
Spec}\,\kap^{\rm log}$ such that 
$H^2(Y,W{\cal O}_Y)$ is finitely generated.  Then the following 
hold$:$
\parno
$1)$ The log slope spectral sequence of $Y^{\rm log}/{\rm 
Spec}\,\kap^{\rm log}$
$$ E^{i,j}_1=H^j(Y, W\Lambda_{Y/\kap}^{\bul \geq i})\Lo 
H^{i+j}_{{\rm log}{\textrm -}{\rm crys}}(Y/W)$$
degenerates at $E_1$.
Hence $Y^{\rm log}/{\rm 
Spec}\,\kap^{\rm log}$ is of log Hodge-Witt type$:$
$$H^{h}_{{\rm log}{\textrm -}{\rm crys}}(Y/W) =\bigoplus_{i+j=h}
H^j(Y,W\Lambda_{Y/\kap}^{i}) \quad (\,h\in {\mab N}\,).$$
\parno
$2)$ The log Hodge-de Rham spectral sequence of $Y^{\rm log}/{\rm 
Spec}\,\kap^{\rm log}$
$$ E^{i,j}_1=H^j(Y, \Lambda_{Y/\kap}^{i})\Lo 
H^{i+j}_{{\rm log}{\textrm -}{\rm 
dR}}(Y/\kap)$$
degenerates at $E_1$.
\end{prop}
\begin{proof} In the proof of [Na1] (4.9) we have shown that
the following is an exact sequence of free $W$-modules:
$$0\lo H^0(Y, W\Lambda_{Y/{\kap}}^{1}) \lo 
H^1_{{\rm log}{\textrm -}{\rm crys}}(Y/W)
\lo H^1(Y, W{\cal O}_Y)\lo 0 .$$
The argument of [Ny1] (2.4), (2.7) or [Il2] II (3.14) shows (12.1). 
\end{proof}

\begin{coro}Assume that $X$ is a proper SNC non-smooth variety.
Let $X^{\rm log}/{\rm 
Spec}\,\kap^{\rm log}$ be a  log $K3$ surface, 
a log Enriques surface, 
a log abelian surface or a log $($quasi-$)$hyperelliptic surface.
Then the log slope spectral sequence of $X^{\rm log}/{\rm 
Spec}\,\kap^{\rm log}$
and the log Hodge-de Rham spectral sequence of $X^{\rm log}/{\rm 
Spec}\,\kap^{\rm log}$ degenerate at $E_1$. $X^{\rm log}/{\rm 
Spec}\,\kap^{\rm log}$ is of log Hodge-Witt type.
\end{coro}
\begin{proof}
By [RZS] Th.1, (10.4) and (11.3) show that $\wh{{\rm Br}}_X$ is a 
$p$-divisible group. (If $X^{\rm log}$ is a log Enriques surface, then 
$\wh{{\rm Br}}_X$ is trivial.
Hence the cohomology group $H^2(X,W{\cal O}_X)=0$.) 
Therefore (12.2) follows from (12.1).
\end{proof}

The following result is a log version of [Ny1] (3.3) and the proof is the 
same as in loc.\ cit.
\begin{theo}
Let $S^{\rm log}$ be an fs log  scheme of 
characteristic $p>0$.
Let $f^{\rm log} \col X^{\rm log} \lo 
S^{\rm log}$ be a projective log smooth flat surface 
such that the higher 
direct images $R^jf_*(\Lambda^{i}_{X/S})$ $(\,\forall i,j\,)$ are 
locally free and the formal Brauer group  
of a geometric special fiber of $f$
is $p$-divisible, and such that the geometric fibers are NCL 
varieties. Then the log Hodge-de Rham spectral sequence
$$ E_1^{i,j}=R^jf_*(\Lambda^{i}_{X/S}) \Lo H^{i+j}_{{\rm log}{\textrm -}{\rm 
dR}}(X/S)$$
\parno
degenerates at $E_1$.
\end{theo}

\section{Log Hodge numbers}
In this section let us assume that the characteristic $p$ of the base 
field $\kap$ is positive.
We investigate the log Hodge numbers of the Type II log surfaces in the 
previous sections by using (3.13.1).
We may assume that $\kap$ is algebraically closed.
In this section, let $E_r^{\bul,\bul}$ be the $E_r$-terms of (3.13.1).
\medskip
\parno
{\bf 1) Log $K3$ surfaces.}
\parno
a) Let $X^{\rm log}/{\rm Spec}\,\kap^{\rm log}$ be a log $K3$ surface of Type II.
Then $E_2^{1,0}=0$. 
Because the morphisms $E_1^{0,1} \lo E_1^{1,1}$ 
is injective, $E_2^{0,1}=0$.
Let $\{X_i\}_{i=1}^{M}$ be the irreducible components with $X_1$ and $X_M$ 
rational and assume that
$C_i:=X_i \cap X_{i+1}\not= \phi$.
Then the image of $\al=(a_1, \ldots, a_{M-1})\in H^0_{\rm dR}(X^{(2)}/k)(-1)$ 
by $d_1^{-1,2}$ in 
$H^2_{\rm dR}(X^{(1)}/k)=\bigoplus_{i=1}^{M}H^2_{\rm dR}(X_i/k)$
is 
$$(a_1c_{1,X_{1}}(C_1), a_2c_{1,X_{2}}(C_2)-a_1c_{1,X_{2}}(C_1), \ldots,
-a_{M-1}c_{1,X_{M}}(C_{M-1})).$$
\parno
Taking a cup product with a general fiber of $X_i$ $(\, 
2 \leq i \leq M-1\,)$, we see that $a_1=a_2=\cdots = a_{M-1}$.
By [Na1] (6.6), (6.7),  there exists an exceptional curve $E$ on some 
$X_i$ meeting only either of $C_i$ or $C_{i-1}$ at one point $(\, 
1 \leq i \leq M\,)$. 
Hence $a_i$ or $a_{i-1}$ is equal to 0 and $E_2^{-1,2}=0$.
Consequently we have $H^1_{{\rm log}{\textrm -}{\rm dR}}(X/\kap)=0$.
By (12.1) 2) we have $H^0(X, \Lambda^{1}_{X/{\kap}})=0$.
By using the Serre duality of Tsuji [TT2, (2.21)],
the log Hodge numbers of a SNCL  $K3$ 
surface $X^{\rm log}/{\rm Spec}\,k^{\rm log}$ are 
determined as follows:
\medskip
\par\noindent
$$\begin{matrix}
1 & 0 &1_{} \\
0 & h^{1,1}(X^{\rm log})  & 0_{} \\
1 & 0 & \,1.
\end{matrix}$$
\medskip
\parno
Moreover, it has been shown in [Na1] (6.11) 2) that
$h^{1,1}(X^{\rm log})=20$ if  $X$ is projective.
\medskip
\parno
{\bf 2) Log classical Enriques surfaces.}
\parno
Let $X^{\rm log}/{\rm Spec}\,\kap^{\rm log}$ 
be a  SNCL classical Enriques surface 
of Type II or III. 
The  log Hodge numbers of $X^{\rm log}/{\rm Spec}\,\kap^{\rm log}$ are 
determined in 
[Na1] (7.1) (it is also easy to see the following by using (3.13.1) or (4.1.1)):
\medskip
\par\noindent
$$\begin{matrix}
0 & 0 &1_{} \\
0 & h^{1,1}(X^{\rm log})   & 0_{} \\
1 & 0 & \,0.
\end{matrix}$$
\medskip
\parno
Moreover $h^{1,1}(X^{\rm log})=10$ 
[Na1] (7.2) if  $X$ is projective.
\medskip
\parno
{\bf 3) Log abelian surfaces.}
\parno
Let $X^{\rm log}/{\rm Spec}\,\kap^{\rm log}$ be a log  abelian 
surface of Type II. 
By  (10.8) 3), ${\rm dim}_{\kap}E_2^{0,1}=2$.
${\rm dim}_{\kap}E_2^{-1,4}={\rm dim}_{\kap}E_2^{1,0}= 1$. 
By (10.9), $H^0(X, \Lambda^{1}_{X/{\kap}})\simeq {\kap}^{\oplus\,2}$.
Tsuji's log Serre duality [TT2, (2.21)] shows that
$H^2(X, \Lambda^{1}_{X/{\kap}})\simeq {\kap}^{\oplus\,2}$. Since 
$H^0(X, \Lambda^{1}_{X/{\kap}})\simeq {\kap}^{\oplus\,2}$ 
and $\Lambda_{X/\kap}^{2}\simeq {\cal O}_X$, we see that
$\Lambda^{1}_{X/{\kap}}
\simeq {\cal O}_X^{\oplus\,2}$, and thus $h^{1,1}(X^{\rm log})=4$. 
Hence the log Hodge numbers are as follows:
\medskip
\par\noindent
$$\begin{matrix}
1 & 2 &1_{} \\
2 & 4   & 2_{} \\
1 & 2 & \,1.
\end{matrix}$$
\medskip
\parno
If $X$ is projective  and of Type III,
then the log Hodge numbers of $X$ seem to be the same as those above.
However the author does not know whether ${\rm 
dim}_{\kap}H^0(X,\Lam^{1}_{X/{\kap}})=2$ or not for a (projective)
log abelian surface 
of Type III over a field of characteristic $p>0$ (cf.\ \S18).
\medskip
\parno
{\bf 4) Log (quasi-)hyperelliptic surfaces.}
\parno
Let $X^{\rm log}/{\rm Spec}\,\kap^{\rm log}$ be a log (quasi-)hyperelliptic 
surface of Type II-a or  II-b.
The log Hodge numbers are as follows by (11.3), (11.4) and 
Tsuji's log Serre duality:
\medskip
\par\noindent
$$\begin{matrix}
0 & 1 &1_{} \\
1 & h^{1,1}(X^{\rm log})   & 1_{} \\
1 & 1 & \,0.
\end{matrix}$$
\medskip
\parno
The author does not know whether $X$ is the special fiber of a proper semistable 
family over a discrete valuation ring of mixed (or equal) characteristics.

\section{Log Betti numbers}
{\bf 1) Log $K3$ surfaces.}
\parno
Let $X^{\rm log}/{\rm Spec}\,\kap^{\rm log}$ be a projective SNCL  
$K3$ surface.
Then $h_*^0(X^{\rm log})=1$, $h_*^1(X^{\rm log})=0$,
$h_*^2(X^{\rm log})=22$, $h_*^3(X^{\rm log})=0$, $h_*^4(X^{\rm log})=1$
$(\,*=p$ or $l\,)$.
These have been proved in [Na1] (3.5), (6.11).
\medskip
\parno
{\bf 2) Log classical Enriques surfaces.}
\parno 
Let $X^{\rm log}/{\rm Spec}\,\kap^{\rm log}$ be a projective SNCL Enriques surface.
Then $h_*^0(X^{\rm log})=1$, $h_*^1(X^{\rm log})=0$,
$h_*^2(X^{\rm log})=10$, $h_*^3(X^{\rm log})=0$, $h_*^4(X^{\rm log})=1$.
These have been proved in [Na1] (7.2).
\medskip
\parno
{\bf 3) Log abelian surfaces.}
\parno
Let $X^{\rm log}/{\rm Spec}\,\kap^{\rm log}$ be a projective 
SNCL abelian surface.
Then it is natural to expect that $h_*^1(X^{\rm log})=4$,
$h_*^2(X^{\rm log})=6$.
In the case of Type II these hold by (10.9).
\medskip
\parno
{\bf 4) Log (quasi-)hyperelliptic surfaces.}
\parno
The author does not know the 2nd Betti number of a  
log (quasi-)hyperelliptic surface except Type II-a. In the Type II-a case 
we see that $h_*^2(X^{\rm log})=2$. Indeed, by the first formula of $h_*^2(X^{\rm 
log})$ in (3.10), (11.4) 2) and (11.5) 1), we have
$h_*^2(X^{\rm log})= 2M+0-2M+2\cdot 0+2\cdot 1+2\cdot 0=2$.

\section{Zeta functions}
Let $A$ be a complete discrete valuation ring of mixed characteristics with 
finite residue field ${\mab F}_q$ and let $K$ be the fraction field 
of $A$. Let ${\mathfrak Y}$ be a proper smooth scheme of dimension $d$ over $K$
and let $I$ be the inertia group 
of the absolute Galois group ${\rm Gal}(\ol{K}/K)$.
Then the zeta function of ${\mathfrak Y}$ is defined as follows:
$$ Z({\mathfrak Y},t):=\Pi_{h=0}^{2d}{\rm det}(1-t\sigma \vert 
H^h_{\rm et}({\mathfrak Y}\us{K}{\otimes} \ol{K}, {\mab Q}_l)^I)^{(-1)^{h+1}},$$
where $\sigma \in {\rm Gal}(\ol{K}/K)$ is a lifting of 
the geometric Frobenius of ${\rm Gal}(\ol{\mab F}_q/{\mab F}_q)$ 
and $l$ is a prime which is prime to $q$. If ${\mathfrak Y}$ is the 
generic fiber of a proper semistable family ${\cal Y}$ over $A$ with 
special fiber $Y$, then the 
following holds by [FK]:
$$Z({\mathfrak Y},t)=\Pi_{h=0}^{2d}{\rm det}(1-t\sigma \vert 
H^h_{{\rm log}{\textrm -}{\rm et}}(\ol{Y}, {\mab Q}_l)^I)^{(-1)^{h+1}},$$
\par 
Let ${\cal X}$ be a proper semistable family of 
surfaces over $A$ with 
special fiber $X$. Then 
[Mok] 6.3.3 says that  $Z({\cal X}_K,t)$
can be described by the log crystalline cohomologies
(as remarked in (3.2) e), 
$(3.0.2;p)$ holds for ${\cal X}$):
$$Z({\cal X}_K,t)=\Pi_{h=0}^{4}{\rm det}
(1-t\Phi^*\vert (H^h_{{\rm log}{\textrm -}{\rm crys}}(X/W)
\otimes 
{K_0})^{N=0})^{(-1)^{h+1}},$$
where $\Phi: X^{\rm log} \lo X^{\rm log}$ is the $q$-th power 
Frobenius and $W:=W({\mab F}_q)$ in this section. In [Na4] it has been 
shown that ${\rm det}
(1-t\Phi^*\vert (H^h_{{\rm log}{\textrm -}{\rm crys}}(Z/W)\otimes 
{K_0})^{N=0})={\rm det}
(1-t\sigma \vert H^h_{{\rm log}{\textrm -}{\rm et}}(\ol{Z},{\mab 
Q}_l)^{N=0})$ for a proper 
SNCL variety $Z^{\rm log}/{\rm Spec}\, {\mab F}_q^{\rm log}$ 
if ${\rm dim}Z\leq 2$ (without assuming  $(3.0.2;p)$ and 
$(3.0.2;l)$).
In this section we calculate the $h$-th zeta function
$Z(H^h(X^{\rm log}),t):= 
{\rm det}(1-t\Phi^*\vert (H^h_{{\rm log}{\textrm -}{\rm crys}}(X/W)\otimes 
{K_0})^{N=0})$ $(\,h=1,2,3\,)$ of a log $K3$ surface, a 
log Enriques surface, 
a log abelian and a log (quasi-)hyper elliptic surface. 
\medskip
\parno
{\bf (1) Log $K3$ surfaces.}
\parno
Let $X^{\rm log}/{\rm Spec}\,{\mab F}_q^{\rm log}$ be a SNCL $K3$ surface. Then
$H^h_{{\rm log}{\textrm -}{\rm crys}}(X/W)=0$ $(\, h=1,3\,)$ [Na1] (3.5) 
and thus $Z(H^h(X^{\rm log}),t)=1$ $(\, h=1,3\,)$.
\begin{prop}
Let $X^{\rm log}/{\rm Spec}\,{\mab F}_q^{\rm log}$ be a projective 
SNCL $K3$ surface. 
Then the following hold$:$
\parno
$1)$ If $X$ is of 
${\rm Type}$ ${\rm II}$  with double curve
$E$, then $Z(H^2(X^{\rm log}),t)={\rm det}(1-t\Phi^* \vert H^1_{\rm 
crys}(E/W)\us{W}{\otimes}K_0)(1-qt)^{18}.$
\parno
$2)$ If $X$ is of 
${\rm Type}$ ${\rm III}$, then $Z(H^2(X^{\rm log}),t)=(1-t)(1-qt)^{19}.$
\end{prop}
\begin{proof}
We first make a 
remark on the 
crystalline cohomologies of a smooth projective
rational surface $S$ over ${\mab F}_q$. Let $\ol{S}_{\rm min}$ 
be a relatively 
minimal model of $S\us{{\mab F}_q}{\otimes}\ol{\mab F}_q$. 
If $\ol{S}_{\rm min}\simeq {\mab P}^2_{\ol{\mab F}_q}$,
we see that the motive $H(S\us{{\mab 
F}_q}{\otimes}\ol{\mab F}_{q})$ is 
as follows by [DMi] (6.12):
$H(S\us{{\mab F}_q}{\otimes}\ol{\mab F}_{q})\simeq 
H({\mab P}^2_{{\ol{\mab F}_{q}}}) \oplus H(D)(-1)$, where $D$ is a sum of 
0-dimensional points. Since $H^2({\mab P}^2_{\ol{\mab F}_q})$ 
is isomorphic to a Tate-twist, if a natural number $n$ is big enough, then 
$(\Phi^*)^n$ on $H^2_{\rm crys}(S\us{{\mab 
F}_q}{\otimes}{{\mab F}}_{q^{n}}/W({{\mab F}}_{q^{n}}))\us
{W({{\mab F}}_{q^{n}})}{\otimes}{\rm Frac}\,W({{\mab F}}_{q^{n}})$ 
is ${\rm diag}(q^n, \ldots, q^n)$.
Hence the eigenvalues of $(\Phi^*)^n$ are $q^n$ $(\, n \gg 0\,)$ and thus 
the eigenvalues of $\Phi^*$ are $q$.
If $S_{\rm min}$ is isomorphic to a geometrically ruled surface,
by using [DMi] (6.10), 
we see that $\Phi^*$ on $H^2_{\rm crys}(S/W)\us{W}{\otimes}K_0$ is 
${\rm diag}(q, \ldots, q)$ as above. 
In order to determine the degree of $Z(H^2(X^{\rm log}),t)$, we must 
recall that
${\rm dim}_{K_{0}}H^2_{{\rm log}{\textrm -}{\rm crys}}(X/W)\otimes 
{K_0}=22$ [Na1] (3.5), (6.11).
\parno
1): In this case, by (8.3), $N\not=0$, $N^2=0$ and
$E_2^{-2,4}=E_2^{2,0}=0$.  
Therefore we have the following exact sequence by (8.3)
$$ 0 \lo E_2^{1,1} \lo {\rm Ker}\,N \lo E_2^{0,2}\lo 0.$$
We have ${\rm det}(1-t\Phi^* \vert E_2^{1,1})=
{\rm det}(1-t\Phi^* \vert H^1_{\rm 
crys}(E/W)\us{W}{\otimes}K_0)$ because $E_2^{1,1}$ 
is isomorphic to $H^1_{\rm 
crys}(E/W)\us{W}{\otimes}K_0$. On the other hand, $E_2^{0,2}$ is a 
subquotient of $H^0_{\rm 
crys}(X^{(2)}/W)(-1)\us{W}{\otimes}K_0 \oplus H^2_{\rm 
crys}(X^{(1)}/W)\us{W}{\otimes}K_0$. Hence $\Phi^*$ on $E_2^{0,2}$ is 
${\rm diag}(q, \ldots, q)$. Therefore we obtain 1).
\parno
2): In this case, by (8.3), $N^2\not=0$, $N^3=0$ and
$E_2^{-1,3}=E_2^{1,1}=0$. 
Because $N^2 \col E_2^{-2,4} {\lo} E_2^{2,0}(-2)$ is an isomorphism by [Mok] 
\S6,
$N \col  E_2^{0,2} {\lo} E_2^{2,0}(-1)$ is surjective and
hence the kernel of $N$ is 
$20$-dimensional.
Obviously $\Phi^*={\rm id}$ on  $E_2^{2,0}$. 
As in 1), $\Phi^*$ on $E_2^{0,2}$ is 
${\rm diag}(q, \ldots, q)$. Hence we obtain 2).
\end{proof}
\medskip
\parno
{\bf (2) Log classical Enriques surfaces.}
\parno
Let $q$ be a power of a prime $\not=2$ and 
let $X^{\rm log}/{\rm Spec}\,{\mab F}_q^{\rm 
log}$ be a  SNCL classical Enriques surface.
Then $H^h_{{\rm log}{\textrm -}{\rm crys}}(X/W)=0$ 
$(\, h=1,3\,)$ [Na1] (7.1) 
and hence $Z(H^h(X^{\rm log}),t)=1$ $(\, h=1,3\,)$.
\begin{prop}
Let $X^{\rm log}/{\rm Spec}\,{\mab F}_q^{\rm log}$ be a projective 
SNCL classical Enriques surface of 
${\rm Type}$ ${\rm II}$ or ${\rm III}$. 
Then $Z(H^2(X^{\rm log}),t)=(1-qt)^{10}.$
\end{prop}
\begin{proof}
The proof is an analogue of the proof of (15.1) by using (9.1).
\end{proof}
\medskip
\parno
{\bf (3) Log abelian surfaces.}
\begin{prop}
Let $X^{\rm log}/{\rm Spec}\,{\mab F}_q^{\rm log}$ be a log abelian 
surface. Then the following hold$:$
\parno
$1)$ 
Let $X$ be of 
${\rm Type}$ ${\rm II}$ and $E/{\mab F}_q$ a double curve of $X$.
Then
\begin{align}
Z(H^1(X^{\rm log}),t) & =(1-t){\rm det}(1-t\Phi^* \vert H^1_{\rm 
crys}(E/W)\us{W}{\otimes}K_0), \notag \\
Z(H^2(X^{\rm log}),t) & =(1-qt)^2{\rm det}(1-t\Phi^* \vert H^1_{\rm 
crys}(E/W)\us{W}{\otimes}K_0),   \notag \\
Z(H^3(X^{\rm log}),t) & =(1-qt){\rm det}(1-qt\Phi^* \vert H^1_{\rm 
crys}(E/W)\us{W}{\otimes}K_0). \notag
\end{align}
\parno
$2)$  Assume that $X$ is of 
${\rm Type}$ ${\rm III}$. Then the following hold$:$
\parno
${\rm a})$ If $X$ is the special fiber 
of a proper
semistable family ${\cal X}$ over a complete discrete valuation ring  
with residue field ${\mab F}_q$, then
$Z(H^2(X^{\rm log}),t) =(1-t)(1-qt)^{3}.$
\parno
${\rm b})$ 
Assume that $X$ is projective or that $X$ is the special fiber 
of a  proper semistable family ${\cal X}$ over a complete discrete valuation ring 
with residue field ${\mab F}_q$. Then
$Z(H^1(X^{\rm log}),t) =(1-t)^2$ and $Z(H^3(X^{\rm log}),t) =(1-qt)^2$.
\end{prop}
\begin{proof}
1): We consider only $Z(H^1(X^{\rm log}),t)$ here. Let $N$ be the $p$-adic 
monodromy operator on $H^1_{{\rm log}{\textrm -}{\rm crys}}(X/W)\otimes K_0$.
By the proof of (10.5) we have the following exact sequence:
$ 0 \lo E_2^{1,0} \lo {\rm Ker}\,N \lo E_2^{0,1}\lo 0.$
Since $h^1(\Gamma)=1$, ${\rm det}(1-t\Phi^*\vert E_2^{1,0})=
1-t$. By (10.8)  we see that ${\rm det}(1-t\Phi^* \vert E_2^{0,1})=
{\rm det}(1-t\Phi^* \vert H^1_{\rm crys}({E}/W)\otimes K_0)$. 
The other zeta functions are calculated in the same way as above
by using (10.5).
\parno
2) a): Because $N^2 \col E_2^{-2,4} {\lo}E_2^{2,0}(-2)$ is an isomorphism,
we see that ${\rm Ker}\,N$ is $4$-dimensional. 
Hence $Z(H^2(X^{\rm log}),t)=(1-t)(1-qt)^{3}$ by the same proof as that of (15.1).
\parno
b): By the assumptions, (10.7) and [RZ] (2.12), $N \col E_2^{-1,2} \lo 
E_2^{1,0}(-1)$ is an 
isomorphism.
Since $h^1(\Gamma)=2$, ${\rm det}(1-t\Phi^*\vert E_2^{1,0})=
(1-t)^2$.
The rest of the proof is an analogue of (15.1).
\end{proof}

\medskip
\parno
{\bf (4) Log (quasi-)hyperelliptic surfaces.}
\begin{prop}
Let $X^{\rm log}/{\rm Spec}\,{\mab F}_q^{\rm log}$ be a 
log $($quasi${\textrm -})$hyperelliptic surface. Put 
$b_2:={\rm dim}_{K_{0}}H^2_{{\rm log}{\textrm -}{\rm 
crys}}(X/W)\us{W}{\otimes} K_0$.
Then the following hold$:$
\parno
$1)$ 
If $X^{\rm log}$ is of 
${\rm Type}$ ${\rm II}$-${\rm a}$, then
$Z(H^1(X^{\rm log}),t) =1-t$, 
$Z(H^2(X^{\rm log}),t) =(1-qt)^{2}$ and
$Z(H^3(X^{\rm log}),t) =1-qt$.
\parno
$2)$ 
Let $X^{\rm log}$ be of 
${\rm Type}$ ${\rm II}$-${\rm b}$ with a double  curve $E$.
Then 
\begin{align}
Z(H^1(X^{\rm log}),t) & ={\rm det}(1-t\Phi^* \vert H^1_{\rm 
crys}(E/W)\us{W}{\otimes}K_0), \notag \\
Z(H^2(X^{\rm log}),t) & =(1-qt)^{b_{2}},   \notag \\
Z(H^3(X^{\rm log}),t) & ={\rm det}(1-qt\Phi^* \vert H^1_{\rm 
crys}(E/W)\us{W}{\otimes}K_0). \notag
\end{align}
\parno
$3)$ Assume that $X$ is of 
${\rm Type}$ ${\rm III}$. Then the following hold$:$
\parno
${\rm a)}$ 
$Z(H^2(X^{\rm log}),t) =(1-qt)^{b_{2}}$. 
\parno
${\rm b)}$
Assume that $X$ is projective or that $X$ is the special fiber 
of a semistable family ${\cal X}$ over a complete discrete valuation ring 
with residue field ${\mab F}_q$. Then
$Z(H^1(X^{\rm log}),t) =1-t$ and 
$Z(H^3(X^{\rm log}),t) =1-qt$. 
\end{prop}
\begin{proof}
The proof is an analogue of the proof of (15.3).
\end{proof}

\begin{rema}Let $Y^{\rm log}$ be a proper SNCL variety of dimension $d$
over ${\rm Spec}\,{\mab F}_q^{\rm log}$.
In [Na4] we  obtain the functional equation: $Z(H^{2d-i}(Y^{\rm log}),t)=
Z(H^{i}(Y^{\rm log}),q^{d-i}t)$ under the following two assumptions:
1): $(3.0.2;p)$ and 2): for all eigenvalue $\al$ of 
$\Phi^*$ on $E_2^{r,s}$ of $(3.0.1;p)$, $q^s/\al$ is also that of $\Phi^*$.
\end{rema}

\section{Conductors}
In this section we list the conductors of the  $l$-adic log etale cohomologies
of the log $K3$ surfaces, the log Enriques surfaces, the log abelian 
surfaces and the log (quasi-)hyperelliptic surfaces.
This list follows from \S15.
First we recall the conductor of an $l$-adic representation briefly.
Let $K$ be a local field of mixed characteristics with perfect residue 
field $\kap$ of characteristic $p>0$ and let $A$ be the integer ring of $K$. 
We denote by $G$ (resp.\  $I$) the absolute Galois 
(resp.\  inertia)
group of $K$. Let $l\not=p$ be a prime and let $M$ be 
a finitely generated free 
${\mab Z}_l$-module with Galois representation $\rho \col G 
\lo {\rm GL}_{{\mab Z}_l}(M)$. Put $V:= M\us{{\mab Z}_l}{\otimes} {\mab Q}_l$. 
The exponent $f(M/K)$ of the conductor 
is the sum of the tame part 
$\eps (V/K):={\rm dim}_{{\mab Q}_l}(V) -{\rm dim}_{{\mab Q}_l}(V^I)$ and 
the wild part $\delta(M/K)$ (cf.\ [Sil] p.\ 380). 
Let $X^{\rm log}$ be a proper 
SNCL variety over ${\rm Spec}\,\kap^{\rm log}$ of pure dimension $d$.
Put $M^i(X^{\rm log}):= 
H^i_{{\rm log}{\textrm -}{\rm et}}(\ol{X}, {\mab Z}_l)/{\rm torsion}$ 
$(\, i \in {\mab Z}\,)$.
$G$ acts on $M^i(X^{\rm log})$. Indeed, $M^i(X^{\rm log})$ is isomorphic 
to $(\us{n}{\vpl}(\us{L/K}{\vil}H^i(X\us{{\rm 
Spec}\,\kap^{\rm log}}{\times}{\rm Spec}\,\kap_L^{\rm log}, {\mab Z}/l^n)))
/{\rm torsion}$, 
where $L$ is a finite tame Galois extension of $K$ and $\kap_L$ is the residue field 
of the integer ring of $L$. (The author has learned this from 
C.\ Nakayama (cf.\ [NC2] \S3).)
The Galois representation $M^i(X^{\rm log})$ is tame 
and hence $\delta(M^i(X^{\rm log})/K)=0$ and we have only to calculate 
$\eps(M^i(X^{\rm log})/K)$.
The 
value  $\eps^i(X^{\rm log}):=\eps(M^i(X^{\rm log})/K)$ 
has been essentially calculated in \S15.
That is to say,  if $\kap$ is a finite field,
$$\eps^i(X^{\rm log})=h^i_l(X^{\rm log})-{\rm deg}Z(H^i(X^{\rm log}),t).$$
\parno
The proof in \S15 shows that $\eps^i$ are  as follows for a general perfect 
field $\kap$.
\medskip
\parno
{\bf (1)  Log $K3$ surfaces.}
\parno
(a) Type II: $\eps^1(X^{\rm log})=0=\eps^3(X^{\rm log}),  
\eps^2(X^{\rm log})=2.$
\parno
(b) Type III: $\eps^1(X^{\rm log})=0=\eps^3(X^{\rm log})=0,
\eps^2(X^{\rm log})=2.$
\bigskip
\parno
{\bf (2) Log classical Enriques surfaces.}
$\eps^1(X^{\rm log})=\eps^2(X^{\rm log})=\eps^3(X^{\rm log})=0.$

\medskip
\parno
{\bf (3) Log abelian surfaces.}
\parno
(a) Type II: $\eps^1(X^{\rm log})=1=\eps^3(X^{\rm log}),  
\eps^2(X^{\rm log})=2.$
\parno
(b) Type III: $\eps^1(X^{\rm log})=\eps^2(X^{\rm log})=\eps^3(X^{\rm log})=2$
under the assumption $(3.0.3;l)$.
\parno
In particular, the exponents of 
the conductors of the log abelian surfaces over 
a perfect field of 
finite characteristic determine the types of the special fiber.

\medskip
\parno
{\bf (4) Log (quasi-)hyperelliptic surfaces.}
\parno
(a) Type II-a: $\eps^1(X^{\rm log})=1=\eps^3(X^{\rm log}), 
\eps^2(X^{\rm log})=0.$
\parno
(b) Type II-b:
$\eps^1(X^{\rm log})=\eps^2(X^{\rm log})=\eps^3(X^{\rm log})=0.$
\parno
(c) Type III:
$\eps^1(X^{\rm log})=1=\eps^3(X^{\rm log}), \eps^2(X^{\rm log})=0$
under the assumption $(3.0.3;l)$.

\begin{rema}
In [Na4] the equality $\eps^{2d-i}(X^{\rm log})=\eps^i(X^{\rm log})$ 
has been shown under the assumption $(3.0.2;l)$.
\end{rema}

\section{The numbers of triple points and  exceptional curves}
In this section we make a remark on the numbers of triple points and 
exceptional curves of a proper SNCL surface.
We assume that the base field 
$\kap$ is an algebraically closed field of finite characteristic $p> 0$, though 
the analogous formulas in this section hold in the case where the base 
field is of characteristic $0$.
Let the notation be as in (3.10). Let $c$ be 
the number of processes of the blowing downs 
which make all irreducible components of a proper SNCL surface $X$ minimal. 
Assume that all irreducible components of  $X$ are rational.
Let $M_1$ (resp.\ $M_2$) 
be the number of the irreducible components of $X$
whose relatively minimal models 
are ${\mab P}^2_{\kap}$ (resp.\  Hirzeburch surfaces).
\medskip
\parno
{\bf 1) Log $K3$ surfaces.}
\parno
Let $X^{\rm log}/{\rm Spec}\,\kap^{\rm log}$ be a projective 
log $K3$ surface.
\parno
a) Assume that $X$ is of Type II. In [Na1] (6.11) it has been shown that 
$h^{2}(X^{\rm log})=22$.
Because $(3.0.2;p)$  (and $(3.0.2;l)$) holds by (8.3), 
we see that $c=18$, $17$, $16$ by (3.10)
if two, one, none, respectively of the minimal model 
of the rational components of $X$ are ${\mab P}^2_{{\kap}}$.
\parno
b) Assume that $X$ is of Type III.
As in a) the following formula holds 
by (3.10) and (8.3):
$$M_1+2M_2+c+t-2d=20.$$ 
\parno
It has been shown in [Na2] that $t$ is an  even integer
(cf.\  [FS] (1.2), (1.10)).
\medskip
\parno
{\bf 2) Log classical Enriques surfaces.}
\parno
Let $X^{\rm log}/{\rm Spec}\,\kap^{\rm log}$ be a projective 
SNCL classical Enriques surface.
\parno
a) Assume that $X$ is of Type II. By [Na1] (7.2), $h^{2}(X^{\rm log})=10$.  We 
see that $c=9$, (resp.\ $8$) if 
the minimal model 
of rational component are ${\mab P}^2_{{\kap}}$ (resp.\ not 
${\mab P}^2_{{\kap}}$).
\parno
b) Assume that $X$ is of Type III.
The following formula holds by (3.10) and (9.1).
$$M_1+2M_2+c+t-2d=10.$$
\medskip
\parno
{\bf 3) Log abelian surfaces.}
\parno
Let $X^{\rm log}$ be a log abelian surface of Type III.
If $X$ is the special fiber of a semistable family over a complete discrete 
valuation ring of mixed characteristics with residue field $\kap$,
then the following formula holds by (3.10) and (10.5):
$$M_1+2M_2+c+t -2d =0.$$
It has been shown  that $t$ is an even integer [Na2] if ${\rm 
ch}\,\kap\not=2$ and if $X$ is the special fiber as above.
\medskip
\parno
{\bf 4) Log (quasi-)hyperelliptic surfaces.}
\parno
 Let $X^{\rm log}$ be a log (quasi-)hyperelliptic surface of   Type III.
If $X$ is the special fiber of a semistable family over a complete discrete 
valuation ring of mixed characteristics with residue field $\kap$,
then the following formula holds:
$$ M_1+2M_2+c +t -2d=0.$$

\begin{rema}
The evenness in 1) and 3) above is generalized in [Na2] for certain even 
dimensional varieties.
\end{rema}

\bigskip
\parno
{\bf \LARGE Chapter 3. Over the complex number field}
\section{Over the complex number field}
In this section we consider log schemes over the complex number field.
The proofs are sketched or omitted because they are simpler than those in
the previous sections. Though many theorems and propositions in this section hold 
in the category of log analytic spaces, we state them only in the category 
of log algebraic schemes.
Let $Y^{\rm log}$ be a proper NCL variety over a log 
point ${\rm Spec}\,{\mab C}^{\rm log}$ (see \S2 for the definition).
Then the following has been shown in [St2] \S5 (see also [KwN] pp.\ 404-406 and 
[KtN] (4.10)): the complex $\Lambda^{\bullet}_{Y/{\mab C}}$ admits a structure 
of a cohomological mixed ${\mab Z}$-Hodge complex $A_{\mab Z}^{\bullet}, (A_{\mab 
Q}^{\bullet}, P), (A_{\mab C}^{\bullet}, F, P)$ [St1] (3.6), where  $P$ is
the weight filtration as in [Mok].
Therefore
the Hodge-de Rham spectral sequence 
$$E_1^{i,j}=H^j(Y,\Lambda^{i}_{Y/{\mab C}}) \Lo H^{i+j}_{{\rm log}{\textrm -}{\rm 
dR}}(Y/{\mab C}) \leqno{(18.0.1)}$$
\parno
degenerates at $E_1$
and the weight spectral sequence 
$$E_1^{-k,i+k}=H^i(Y,{\rm gr}_k^PA_{\mab Q}^{\bullet}) \Lo H^{i}(Y, 
A_{\mab Q}^{\bullet}) \leqno{(18.0.2)}$$
\parno
degenerates at $E_2$. Here we omit the notation ``${\rm an}$'' 
of the associated analytic space $Y^{\rm an}$ in 
$H^i(Y,{\rm gr}_k^PA_{\mab Q}^{\bullet})$ and
$H^{i}(Y, A_{\mab Q}^{\bullet})$. If $Y$ is a SNC variety, then 
${\rm gr}_k^PA_{\mab Q}^{\bullet}=\us{j\geq 0,\, j\geq -k}{\oplus}{\mab 
Q}_{Y^{(2j+k+1)}}[-2j-k](-k-j)$, where $Y^{(j)}$ 
is the disjoint union of  all $j$-fold intersections  
of the different irreducible components of $Y$ $(\, j\in{\mab Z}_{\geq 1}\,)$.
Let $N$ be the monodromy operator 
on $H^{\bullet}(Y,A_{\mab Q})$ defined in [St2] p.\ 117.
Steenbrink has shown in loc.\ cit.\ (the argument is due to M.\ Saito 
[SaM] \S4) that, 
if $Y$ is projective, the monodromy filtration 
and  the weight one on $H^{\bullet}(Y, 
A_{\mab Q}^{\bullet})$ coincide, i.e., $N$ induces an isomorphism
$$N^r \col {\rm gr}_{i+r}^P H^{i}(Y, 
A_{\mab Q}^{\bullet}) \os{\simeq}{\lo} {\rm gr}_{i-r}^P H^{i}(Y, 
A_{\mab Q}^{\bullet})(-r)\quad (\,\forall i, r \in {\mab N}\,). \leqno{(18.0.3)}$$
\parno
Especially $N \col E_2^{-1,2} \lo E_2^{1,0}(-1)$ is an isomorphism by 
(18.0.2) and (18.0.3).
Put $h^i(Y^{\rm log})
={\rm dim}_{\mab C}H^i_{{\rm log}{\textrm -}{\rm 
dR}}(Y^{}/{\mab C})$ and put $h^i(Z)=
{\rm dim}_{{\mab C}}H^i_{\rm dR}(Z/{\mab C})$ for a proper smooth  variety 
$Z$ over ${\mab C}$.

\begin{rema}
By the argument of [DI3] the degeneration of the spectral sequence (18.1) is 
obtained algebraically by [KK1] (4.12).  ($Y^{\rm log}$  has a model 
over a finitely generated ${\mab Z}$-algebra which has a reduction mod $p>0$ 
of Cartier type (cf.\ [NC3] (2.2)) and [KK1] p.\ 210.)
\end{rema}

By the same argument as in (3.9) and (3.10) we obtain the following, 
which is a  generalization of [P] II (2.7.3) and which is a different  
simple proof of loc.\ cit:
\begin{prop}[{cf. Persson [P] II (2.7.3)}] \label{th:h12p}
Let $Y^{\rm log}/{\rm Spec}\,{\mab C}^{\rm log}$ be a 
projective SNCL variety 
of dimension $2$. 
Let $\Phi^1(Y)$  be the dimension
$${\rm dim}_{{\mab C}}{\rm Coker}\,(H^1_{\rm dR}(Y^{(1)}/{\mab C})\lo 
H^1_{\rm dR}(Y^{(2)}/{\mab C}))$$
\parno
and let $M$, $d$, $t$ be the 
number of the irreducible components, the double curves, the triple 
points on $Y$, respectively. 
Put $h^{i}(\Gamma(Y))={\rm dim}_{\mab Q}H^i(\Gamma(Y),{\mab Q})$. 
Then the following formulas hold$:$
\begin{align}
h^1(Y^{\rm log}) &= h^1(Y^{(1)})-h^1(Y^{(2)})+\Phi^1(Y) +2h^1(\Gamma(Y)), 
\notag \\
h^2(Y^{\rm log}) &= h^2(Y^{(1)})+t-2D+2\Phi^1(Y)+2h^1(\Gamma(Y))+2h^2(\Gamma(Y))
\notag \\
{} &= h^2(Y^{(1)})+1-M-D+2\Phi^1(Y)+h^1(\Gamma(Y))+3h^2(\Gamma(Y))\notag \\
{} &= h^2(Y^{(1)})-2(M-1)-t+2\Phi^1(Y)+4h^2(\Gamma(Y))\notag \\
{} & =h^2(Y^{(1)})-2+2M-4D+3t+2\Phi^1(Y)+4h^1(\Gamma(Y)), \notag
\end{align}
\parno
and ${\rm dim}_{{\mab C}}E_2^{1,2}=h^1(\Gamma(Y))$. 
Here $E_2^{1,2}$ is the $E_2$-term of $(18.0.2)$.
\end{prop}

Using (18.2) we can determine some log Hodge numbers of the log 
$K3$ surfaces, the log Enriques ones, the log 
abelian ones, and the log hyperelliptic ones 
over ${\mab C}$.
Put $h^{i,j}(Y^{\rm log})={\rm dim}_{\mab C}H^j(Y,\Lambda_{Y/{\mab 
C}}^{i})$. 
\medskip
\parno
{\bf 1) Log $K3$ surfaces.}
\parno
a) Let $X^{\rm log}/{\rm Spec}\,{\mab C}^{\rm log}$ 
be a projective SNCL $K3$ surface of Type II.
Then we have $h^1(\Gamma(X))=0$,  $h^1(X^{(1)})-h^1(X^{(2)})=-2$ and 
$\Phi^1(X)=2$, and hence $h^1(X^{\rm log})=0$. By (18.0.1) and (18.2) we have
$H^0(X, \Lambda^{1}_{X/{\mab C}})=0$ (cf.\ \S13 1)).
\parno
b) Let $X^{\rm log}/{\rm Spec}\,{\mab C}^{\rm log}$ 
be a  projective SNCL $K3$ surface of Type III.
Then $h^1(\Gamma(X))=0$,  $h^1(X^{(1)})=h^1(X^{(2)})=0$ and 
$\Phi^1(X)=0$, and hence $h^1(X^{\rm log})=0$. As above, 
$H^0(X, \Lambda^{1}_{X/{\mab C}})=0$.
\parno
Consequently we have an another proof of [Fr] p.\ 108 for a projective SNCL 
$K3$ surface without using the minus 
one theorem of Miranda-Morrison [MM]. The log Hodge 
number $h^{1,1}(X^{\rm log})$ is 
determined by the existence of a smoothing of $X$ [Fr] (5.10), [KwN] (2.5), 
that is, 
$h^{1,1}(X^{\rm log})=20$.
\medskip
\parno
{\bf 2) Log classical Enriques surfaces.}
\parno
Let $X^{\rm log}/{\rm Spec}\,{\mab C}^{\rm log}$ 
be a projective SNCL classical  Enriques surface, i.e., 
$(\Lambda_{X/{\mab C}}^{2})^{{\otimes}\,2}\simeq {\cal O}_X$ and the 
associated etale covering to $\Lambda_{X/{\mab C}}^{2}$ is a log $K3$ 
surface. The  log Hodge numbers of $X^{\rm log}$ is determined in 
[Na1] (7.2) (e.g.,\ $h^{1,1}(X^{\rm log})=10$ (cf.\ \S12 2))). 
\medskip
\parno
{\bf 3) Log abelian surfaces.}
\parno
Let $X^{\rm log}/{\rm Spec}\,{\mab C}^{\rm log}$ 
be a projective SNCL abelian surface, i.e., 
a projective SNCL surface such that 
$\Lambda_{X/{\mab C}}^{2}\simeq {\cal O}_X$, the Euler 
characteristic $\chi({\cal O}_X)$ is equal to $0$
and the dimension of the log de Rham cohomology $H^1_{{\rm log}{\textrm -}{\rm 
dR}}(X/{\mab C})$ 
is $4$.
Then, as in 1), we see that $H^0(X, \Lambda^{1}_{X/{\mab C}})\simeq {\mab 
C}^{\oplus\,2}$.
Tsuji's log Serre duality [TT2, (2.21)] shows that
$H^2(X, \Lambda^{1}_{X/{\mab C}})\simeq {\mab 
C}^{\oplus\,2}$. Since $H^0(X, \Lambda^{1}_{X/{\mab C}})\simeq {\mab 
C}^{\oplus\,2}$ and $\Lambda_{X/{\mab C}}^{2}\simeq {\cal O}_X$, we see 
that  
$\Lambda^{1}_{X/{\mab C}}
\simeq {\cal O}_X^{\oplus\,2}$ and hence $h^{1,1}
(X^{\rm log})=4$. 
\medskip
\parno
{\bf 4) Log hyperelliptic surfaces.}
\parno
Let $X^{\rm log}/{\rm Spec}\,{\mab C}^{\rm log}$ 
be a projective SNCL  hyperelliptic 
surface, i.e., a
projective SNCL surface such that 
$\Lambda^{2}_{X/{\mab C}}$ is
torsion in ${\rm Pic}\,X$,
the Euler characteristic $\chi({\cal O}_X)$ is 0
and the dimension of the log de Rham cohomology $H^1_{{\rm log}{\textrm -}{\rm 
dR}}(X/{\mab C})$ 
is $2$. By  the argument above we see that 
$H^0(X, \Lambda^{1}_{X/{\mab C}})\simeq {\mab C}$. 

\begin{rema}
In [Na6] the log Hodge symmetry for a projective SNCL variety $Y^{\rm 
log}/{\rm Spec}\,{\mab C}^{\rm log}$ has been shown: $h^{i,j}(Y^{\rm log})=
h^{j,i}(Y^{\rm log})$ $(\,i,j\in {\mab N}\,)$. Hence
the fact $H^0(X,\Lambda^{1}_{X/{\mab C}})=0$ (resp.\ $=2$) for a projective SNCL 
$K3$ (resp.\ abelian) surface
$X^{\rm log}/{\rm Spec}\,{\mab C}^{\rm log}$ can be shown again. On the 
other hand there is a proper SNCL surface $Y^{\rm 
log}/{\rm Spec}\,{\mab C}^{\rm log}$ such that $h^{0,1}(Y^{\rm log})-
h^{1,0}(Y^{\rm log})=1$ [Cl] p.\ 229 (cf.\ [Na6]).
\end{rema}

\begin{theo}[{cf. [Ku] Th. II}] \label{th:ku123}
$1)$ Let $X^{\rm log}/{\rm Spec}\,{\mab C}^{\rm log}$ 
be a $($not necessarily projective$)$  SNCL $K3$ 
surface or a SNCL  abelian surface.
Then the following hold$:$
\parno
${\rm a})$ $X$ is of ${\rm Type}$  ${\rm I}$  if and only if $N=0$ on 
$H^2_{{\rm log}{\textrm -}{\rm 
dR}}(X/{\mab C})$.
\parno
${\rm b)}$ $X$ is of ${\rm Type}$ ${\rm II}$ if and only if $N\not=0$ and 
$N^2=0$ on $H^2_{{\rm log}{\textrm -}{\rm 
dR}}(X/{\mab C})$.
\parno
${\rm c)}$ $X$ is of ${\rm Type}$ ${\rm III}$ if and only if $N^2\not=0$  
on $H^2_{{\rm log}{\textrm -}{\rm 
dR}}(X/{\mab C})$.
\parno
$2)$
Let $X^{\rm log}/{\rm Spec}\,{\mab C}^{\rm log}$ be a SNCL classical  
Enriques surface or a SNCL hyperelliptic surface over ${\mab C}$. Then 
$N=0$ on 
$H^2_{{\rm log}{\textrm -}{\rm 
dR}}(X/{\mab C})$.
\parno
$3)$
Let $X^{\rm log}/{\rm Spec}\,{\mab C}^{\rm log}$ be a SNCL $K3$ 
surface, a SNCL  abelian surface of Type ${\rm II}$, a SNCL classical 
Enriques surface or a SNCL hyperelliptic surface of Type ${\rm 
II}{\textrm -}{\rm a}$ or Type ${\rm 
II}{\textrm -}{\rm b}$. 
Then the monodromy filtration and the weight one on 
$H^i(X,A_{\mab Q}^{\bul})$ $(\, i\in {\mab N}\,)$ coincide.
\end{theo}
\begin{proof}
The proof is an analogue of (8.3), (9.1), (10.5) and (11.5).
\end{proof}

Let $Y^{\rm log}/{\rm Spec}\,{\mab C}^{\rm log}$ be a proper SNCL 
variety of pure dimension $d$. 
Put $p_g^{\rm log}(Y)={\rm dim}_{\mab C}H^0(Y,\Lambda^{d}_
{Y/{\mab C}})$. Denote by $p_g(Z)$ the geometric genus of a proper smooth  
variety $Z$ over ${\mab C}$.
The following is a generalization of  geometric genus criterion in [Morr] \S6:
\begin{theo}
[{cf. [Ku] (2.7), [Morr] 6, [Cl] (4.2)}] 
\label{th:cf. [Ku] (2.7), [Morr] 6,[Cl] (4.2)}
Let $Y^{\rm log}/{\rm Spec}\,{\mab C}^{\rm log}$ be a proper SNCL variety of 
pure dimension $d$. Then the following hold$:$
\parno
$1)$ $$p_g^{\rm log}(Y) = p_g(Y^{(1)})+ 
\sum_{i=1}^{d}{\rm dim}_{\mab C}{\rm Ker}(H^0(Y^{(i+1)},
\Om_{Y^{(i+1)}/{\mab C}}^{d-i})(-i) \leqno{(18.5.1)}$$
$$ \lo 
H^1(Y^{(i)},\Om_{Y^{(i)}/{\mab C}}^{d-i+1})(-i+1)) .$$
 In particular,
$p_g(Y^{(1)}) \leq p_g^{\rm log}(Y) \leq \sum_{s=1}^{d+1}p_g(Y^{(s)})$. 
\parno
$2)$ If ${\rm dim}\,Y=1$, then 
$p_g^{\rm log}(Y)=p_g(Y^{(1)})+h^1(\Gamma(Y))$.
\parno
$3)$ If ${\rm dim}\,Y=2$, then 
$p_g^{\rm log}(Y)=p_g(Y^{(1)})+2^{-1}\Phi^1(Y)+h^1(\Gamma(Y))$.
\parno
$4)$ If $Y$ is projective and 
$N=0$ on $H^d_{{\rm log}{\textrm -}{\rm 
dR}}(Y/{\mab C})$,  
 then $p_g^{\rm log}(Y) = p_g(Y^{(1)})$.
\parno
$5)$ If the equality in $4)$ holds and if $d\geq 2$ $($resp.\ $d=1\,)$, then 
$N^{d-1}=0$ $($resp.\ $N=0\,)$ on 
$H^d_{{\rm log}{\textrm -}{\rm 
dR}}(Y/{\mab C})$.
\parno
$6)$ If ${\rm dim}_{\mab C}H^1(Y,{\cal O}_Y)={\rm dim}_{\mab C}{\rm Ker}
(H^1(Y^{(1)},
{\cal O}_{Y^{(1)}}) \lo H^1(Y^{(2)},
{\cal O}_{Y^{(2)}}))$, then $N=0$ on $H^1_{{\rm log}{\textrm -}{\rm 
dR}}(Y/{\mab C})$ and $H^{2d-1}_{{\rm log}{\textrm -}{\rm 
dR}}(Y/{\mab C})$.
The converse holds if $Y$ is projective.
\parno
$7)$ Let $i$ be a natural number.
$N^i=0$ on $H^i_{{\rm log}{\textrm -}{\rm dR}}(Y/{\mab C})$ if and 
only if $h^i(\Gamma(X))=0$.
\parno
$8)$ Assume that $i\geq 2$. 
$N^{i-1}=0$ on $H^i_{{\rm log}{\textrm -}{\rm dR}}(Y/{\mab C})$ if and 
only if 
$h^i(\Gamma(X))=0$ and ${\rm Ker}(H^1(X^{(i)})\lo H^1(X^{(i+1)}))/{\rm Im}
(H^1(X^{(i-1)})\lo H^1(X^{(i)}))=0$.
\end{theo}
\begin{proof}
The proofs are essentially the same as those of (7.2), (7.3), (7.4)  and 
(3.7).
\parno
1): Consider the weight spectral sequence 
$$ E_1^{-k, i+k}= \us{\us{j\geq -k}{j\geq 0}}{\oplus}
H_{\rm dR}^{i-2j-k}(Y^{(2j+k+1)}/{\mab C})(-j-k) \Lo H^i_{{\rm log}{\textrm -}{\rm 
dR}}(Y/{\mab 
C}).
\leqno{(18.5.2)}$$
\parno
Then the degree of the highest (possibly zero) Hodge filtration of
$H_{\rm dR}^{i-2j-k}(Y^{(2j+k+1)}/{\mab C})(-j-k)$ is $(i-2j-k)+(j+k)=
i-j$. If $i=d$, $i=d-1$, $d+1$, the degree is equal to $d$ if 
and only if $j=0$, no $j$, $j=1$, respectively.
Because (18.5.2) degenerates at $E_2$,
the desired equality in 1) follows from (18.5.2) and 
[EZ] (1.3.6).
\par
The proof of 2) is easier than that of 3).
3) follows from (18.0.2) and (18.0.3) by 
noting that $E_2^{d-1,1}$ has the Hodge decomposition
${\rm Coker}(H^1_{\rm dR}(Y^{(1)}/{\mab C}) \lo H^1_{\rm dR}(Y^{(2)}/{\mab C}))
=H^{1,0} \oplus H^{0,1}.$
\parno
4): If $N=0$, then $E_2^{i,2d-i}=0$ $(\,i\not=0\,)$
by (18.0.2), (18.0.3)  and a Hodge analogue of (3.6).
Thus $H^d_{{\rm log}{\textrm -}{\rm 
dR}}(Y/{\mab C})=E_2^{0,d}$.
Taking  ${\rm Fil}_H^d$ of the both sides, we have the desired equality.
\parno
5): We treat here only the case $d\geq 2$.
The case $d=1$ is easier to prove.
It suffices to show that, if the equality holds, 
$E_2^{-d,2d}=E_2^{-(d-1),2d-1}=0$.
Since $E_1^{-d,2d}=H^0_{\rm dR}(Y^{(d+1)}/{\mab C})(-d)$, 
${\rm Fil}_H^dE_2^{-d,2d}=E_2^{-d,2d}$. By the assumption and  [EZ] loc.\ 
cit.,
we have $E_2^{-d,2d}=0$.
On the other hand we have an exact sequence
$$E_1^{d-2,1}\lo E_1^{d-1,1} \lo E_2^{d-1,1} \lo 0.$$
Put $A={\rm Ker}
({\rm Alb}\,\ol{Y}^{(d)} \lo {\rm Alb}\,\ol{Y}^{(d-1)})^o$, where $o$ 
means the connected component of the identity. Then 
$E_2^{-(d-1),2d-1}$ is isomorphic to $H^1_{\rm dR}(A/{\mab C})(-(d-1))$.
If $A$ were not trivial,
${\rm Fil}_H^dH^1_{\rm dR}(A/{\mab C})(-(d-1))$ would be not zero
and thus we obtain
$p_g^{\rm log}(Y) > p_g(Y^{(1)})$, which contradicts the 
assumption. Therefore $E_2^{-(d-1),2d-1}=0$.
\parno
6): By the Hodge decomposition of the $E_1$-terms of (18.0.2) or the spectral 
sequence (18.7) 1) below for $h=1$ and $i=0$, we see that $E_2^{1,0}=0$ by the 
degeneration at $E_2$ of (18.0.2)  or (18.7.1) below. Hence $N=0$ on 
$H^1_{{\rm log}{\textrm -}{\rm 
dR}}(Y/{\mab C})$. By taking the dual, we have $E_2^{-1,2d}=0$ and hence 
$N=0$ on $H^{2d-1}_{{\rm log}{\textrm -}{\rm 
dR}}(Y/{\mab C})$.
The converse is obtained by the argument of 4).
\par
7) and 8) follows from the proof of (3.7).
\end{proof}

\begin{rema}
If $Y^{\rm log}/{\rm Spec}\,{\mab C}^{\rm log}$ is the special fiber of a 
projective analytic  semistable family ${\cal Y}/\Delta$, 
where $\Delta$ is an open disk, 
then ${\rm dim}_{\mab C}H^j(Y,\Lambda^{i}_{Y/{\mab C}})= 
{\rm dim}_{\mab C}H^j({\cal Y}_t,\Om^{i}_{{\cal Y}_{t}/{\mab C}})$ $(\, 
t\in \Delta \setminus \{0\}\,)$ ([Il4] (2.3.11)).
Especially $p_g^{\rm log}(Y)=p_g({\cal Y}_t)$. 
\end{rema}

\parno
Another  proof $($essentially, the same in the case where the base field 
is ${\mab C})$ of the formula of the log geometric genus $(18.5.1)$
is possible by the proof of (4.6) by using $(18.7.1)$ below.
\par
The definitions of the log 
plurigenus and the log Iitaka-Kodaira dimension are as follows:
$$p_g(Y;r):={\rm dim}_{\mab C}H^0(Y, \os{r}{\us{{\cal O}_{Y}}{\otimes}}
\Lambda^{d}_{Y/{\mab C}}), \;(\,r\in {\mab Z}_{>0}\,) \quad \kap^{\rm log}(Y):=
\us{r\lo \infty}{\varlimsup}\dfrac{\log p_g^{\rm log}(Y;r)}{{\log r}}.$$

\begin{theo}
$1)$ There is a spectral sequence
$$ E_1^{-k, h+k}=\us{0\leq j \leq d-i,\;j\geq -k}{\bigoplus}
H^{h-j-i}(Y^{(2j+k+1)},\Om^{i-j-k}_{Y^{(2j+k+1)}/{\mab C}})(-j-k) \Lo
H^{h-i}(Y,\Lambda_{Y/{\mab C}}^{i}) \leqno{(18.7.1)}$$
and this degenerates at $E_2$.
In particular there is the following spectral sequence
$$ E_1^{-k, h+k}=H^{h-d}(Y^{(k+1)},\Om^{d-k}_{Y^{(k+1)}/{\mab C}})(-k) \Lo
H^{h-d}(Y,\Lambda_{Y/{\mab C}}^{d}). $$
and  this degenerates at $E_2$.
\parno
$2)$ $($cf.\ $[{\rm NN}]$ ${\rm Th}.$\ $11$, $[{\rm U}1]$, $[{\rm Ni}])$ 
$p_g^{\rm log}(Y;r) \geq p_g(Y^{(1)};r).$
Consequently there is the following inequality of log Iitaka-Kodaira 
dimensions$:$
$\kap^{\rm log}(Y)\geq {\rm max}\{\kap(Y_i) \vert Y_i :
\,{\rm an}\; {\rm irreducible}\; {\rm component}\;{\rm of}\; Y\}$
$($cf.\ 
$[{\rm U}1])$.
\end{theo}
\begin{proof}
1) (resp.\ 2)) is obtained  as in (4.1) (resp.\ (4.6) 4)).
The degeneration follows from the yoga of the weight.
(The spectral sequence (18.7.1) is, as to say, the Hodge decomposition of 
(18.0.1).)
\end{proof}

\begin{rema}
There is another filtration on $H^{h}(Y,\Lambda_{Y/{\mab C}}^{i})$ [Fr] \S3.
However the author will not investigate the relationship between the 
filtration of (18.7) and that of loc.\ cit.
\end{rema}

\parno
{\bf Problem.}\quad It is a very important  problem to 
determine whether the log plurigenera 
are equal to those of the generic fibers when the log varieties  are the 
special fibers of  semistable families over a disk.
We can also raise a weaker problem than this:
let $\Delta$ be an open disk. Let  $\pi \col {\cal Y} \lo \Delta$ be an 
analytic projective semistable family and let 
$Y^{\rm log}/{\rm Spec}\,{\mab C}^{\rm log}$ be the special fiber of  
${\cal Y}/\Delta$.
Let $t\in \Delta \setminus {0}$ be a general point.
Then, does the equality  
$\kap^{\rm log}(Y)=\kap({\cal Y}_t)$ hold?
The affirmative results for these problems have been already obtained in [Ii1],
[NN1] Th.\ 13, [Mori] (2.2), (2.3) and [NN2] (6.3), (6.4) 
(cf.\ loc.\ cit.\ (7.3)), [Siu], [Kaw3], [NN3], etc. The obvious rigid analytic 
analogue of the above is also very interesting (cf.\ [U2] \S5).

\begin{theo}
$1)$ 
$$P_kH^j_{{\rm log}{\textrm -}{\rm dR}}({Y}/{\mab C})^{\perp}=
P_{2d-k-1}H^{2d-j}_{{\rm log}{\textrm -}{\rm dR}}({Y}/{\mab C})(d).$$
\parno
$2)$  There is a perfect pairing of ${\mab C}$-modules$:$
$$
{\rm gr}^P_kH^j_{{\rm log}{\textrm -}{\rm dR}}({Y}/{\mab C})\times
{\rm gr}^P_{2d-k}H^{2d-j}_{{\rm log}{\textrm -}{\rm dR}}({Y}/{\mab C}) \lo 
{\mab C}(-d).$$
\parno
$3)$ Let $P$ be  the weight filtration such that 
${\rm gr}^P_kH^{h-i}(Y,\Lambda_{Y/{\mab C}}^{i})=E_{\infty}^{h-k, k}$ in 
$(18.7.1)$. Then
$$(P_{k}H^h(Y,\Lam_{Y/{\mab C}}^{i}))^{\perp}=
P_{2d-k}H^{d-h}(Y,\Lam_{Y/{\mab C}}^{d-i})(d).$$
\end{theo}
\begin{proof}1), 2): The proof is an analogue of (5.10). Note that there are 
perfect pairings 
$$H^j_{{\rm log}{\textrm -}{\rm dR}}({Y}/{\mab C})\times
H^{2d-j}_{{\rm log}{\textrm -}{\rm dR}}({Y}/{\mab C})
\lo H^{2d}_{{\rm log}{\textrm -}{\rm dR}}({Y}/{\mab C})={\mab C}(-d),$$
$$H^j_{{\rm log}{\textrm -}{\rm dR}}({Y}/{\mab C})\times
H^{2d-j}_{{\rm log}{\textrm -}{\rm dR}}({Y}/{\mab C}) \lo {\mab C}(-d)$$
by [TT2]. The proof of 3) is the same by using Tsuji's Serre duality 
[TT2, (2.21)].
\end{proof}

\parno
The following is a generalized Clemens-Schmid exact sequence:
\begin{theo}
Let $Y^{\rm log}$ be a projective SNCL variety over ${\rm Spec}\,{\mab 
C}^{\rm log}$ of pure dimension $d$. Let $e$ be a positive integer.
Then there is the following exact sequence which is strictly 
compatible with weight filtrations and Hodge filtrations 
$$\cdots \lo H^h(Y, {\rm Ker}\,N^e) \lo H^h(Y, A_{{\mab 
Q}}^{\bul}) \os{N^{e}}{\lo}  H^h(Y, A_{{\mab 
Q}}^{\bul})(-e) $$
$$\lo H^h(Y, {\rm Coker}\,N^e)(-e)\lo 
H^{h+2}(Y, {\rm Ker}\,N^e) \lo \cdots.$$
\parno
$H^{h}(Y,{\rm Ker}\, N^e)$ and $H^{h}(Y,{\rm Coker}\, N^e)$ 
have the following exact sequence.
$$ E_1^{-k, h+k}=
\us{-k \leq j\leq-k+e-1, \,j\geq 0}{\bigoplus}
H^{h-2j-k}(Y^{(2j+k+1)}, {\mab Q})(-j-k) 
\Lo
H^{h}(Y,{\rm Ker}\, N^e),$$
$$ E_1^{-k, h+k}=
\us{0\leq j \leq e-1,\, j\geq -k}{\bigoplus}
H^{h-2j-k}(Y^{(2j+k+1)},{\mab Q})(-j-k) 
\Lo
H^{h}(Y,{\rm Coker}\, N^e). $$
\end{theo}
\begin{proof}(cf.\ \S6)
By (18.0.2) and (18.0.3) and the well-known argument [Z] (7.5), (7.6),
we have (18.10).
\end{proof}

As in \S6, we conjecture the following:

\parno
{\bf Conjecture.} 
\parno
$H^{2d-h}(X,{\rm Ker}\, N^e)(d)$
and $H^{h}(X,{\rm Coker}\, N^e)$ are dual.

\section{Appendix}
First we prove (2.0.3), following the suggestion of C.\ Nakayama:
\begin{theo}
$$\us{h}{\vil}\,H^i
((\ol{X}\us{{\mab Z}[{\mab N}^m]}{\otimes}{\mab Z}
[({\mab N}^m)^{\frac{1}{h}}])^{\rm log}_{\rm et}, \Lambda)
\os{\simeq}{\lo} \us{h}{\vil}\,H^i
((\ol{X}'\us{{\mab Z}[{\mab N}]}{\otimes}{\mab Z}
[{\mab N}^{\frac{1}{h}}])^{\rm log}_{\rm et}, \Lambda).$$
\end{theo}
\begin{proof}
Let us put $N:={\mab N}$, $N_h:={\mab N}^{\frac{1}{h}}$,
$\ol{X}_h^{\rm log} := (\ol{X}\us{{\mab Z}[N^m]}{\otimes}{\mab Z}
[N_h^m])^{\rm log}$ and $\ol{X}_h^{'{\rm log}}:= (\ol{X}\us{{\mab Z}[N]}{\otimes}
{\mab Z}
[N_h])^{\rm log}$. The underlying scheme of $\ol{X}_h^{'{\rm log}}$ 
(resp.\ $\ol{X}_h^{{\rm log}}$)
is a nilpotent thickening of 
$\ol{X}'$ (resp.\ $\ol{X}$). 
Let $\iota_{h} \col \ol{X}_h^{'{\rm log}} \lo \ol{X}_h^{{\rm log}}$  
be the closed immersion.
Since  the underlying scheme of 
$\ol{X}_h^{'{\rm log}}$ is connected,
$H^0((\ol{X}_h)^{\rm log}_{\rm et},\iota_{h*}\Lambda)=
\Lambda$.
To show (19.1) we use the following Leray spectral sequence
$$E_2^{i,j}=H^i
((\ol{X}_h)^{\rm log}_{\rm et}, R^j\iota_{h*}
\Lambda)
 \Lo H^{i+j}
((\ol{X}_h')^{{\rm log}}_{\rm et}, \Lambda).$$
\par
We  claim that 
$(R^j\iota_{h*}\Lambda)_{{\ol{y}}^{\rm log}}=0$ $(\,j >0\,)$, where 
$\ol{y}^{\rm log}$ is a log geometric point of $\ol{X}_h^{\rm log}$ [NC1] (2.5).
Let us consider $\ol{X}_h^{{\rm log}}$ etale locally such that the chart of 
$\ol{X}^{\rm 
log}$ is given as in (2.0.1).
Let $T^{\rm log}=({\rm Spec}({\mab Z}[\us{(n,{\rm 
ch}\,\kap(y))=1}{\bigcup}N_h^{\frac{1}{n}}]
\us{{\mab Z}[N_h^m]}{\otimes}{\cal O}_{\ol{X}_h,\ol{y}}))^{\rm log}$ 
be a strictly 
local log  scheme loc.\ cit.\  (2.8) 6.  
Put 
$$T^{'\rm log}={\rm Spec}(\kap[N_h]/(N))^{\rm log}
\us{{\rm Spec}(\kap[N^m_h]/(N^m))^{\rm log}}{\times}T^{\rm log}.$$ 
Then $T^{'\rm log}$ is also a strictly local log scheme.
Put ${\cal P}:=\us{(n,{\rm ch}\kap(y))=1}{\bigcup}{N_h}
^{\frac{1}{n}}\us{N_{h}^{m}}{\oplus}{N_h}$. 
It is clear that 
$\Gamma:=\us{c}{\vpl}\,{\rm Hom}({\cal P},{\mab Z}/l^{c}{\mab Z}(1))$ is 
trivial.
By  loc.\ cit.\  (4.1), (5.1), 
$(R^j\iota_{h*}\Lambda)_{\ol{y}^{\rm log}}$ is isomorphic to
$H^j((T^{'{\rm log}})^{\rm log}_{\rm et},\Lambda)=
H^j(\Gamma,\Lambda)=0$ if $j\geq1$.
Hence we obtain an isomorphism
$$H^i
((\ol{X}_h)^{\rm log}_{\rm et}, \iota_{h*}
\Lambda) \os{\simeq}{\lo} H^{i}
((\ol{X}_h')^{{\rm log}}_{\rm et}, \Lambda).$$
Next we show that
$$\us{h}{\vil}\, H^i((\ol{X}_{h})^{\rm log}_{\rm et}, \iota_{h*}\Lambda)=
 H^i(\us{h}{\vpl}(\ol{X}_{h})^{\rm log}_{\rm et}, \us{h}{\vil}\,\iota_{h*}\Lambda)
\os{\simeq}{\lo} H^i(\us{h}{\vpl}(\ol{X}_{h})^{\rm log}_{\rm et}, \Lambda).$$ 
Since $H^0((\ol{X}_h)^{\rm log}_{\rm et},\iota_{h*}\Lambda)=
\Lambda$, we have a canonical morphism
$\Lambda\lo \iota_{h*}\Lambda$. We claim that 
$\us{h}{\vil}\,\iota_{h*}\Lambda=\Lambda$. By considering the stalks we 
may assume that $X^{\rm log}$ is the log point $({\rm Spec}\,{\kap}_{\rm sep},{\mab 
N}^m)$.
Let us put $I_h:=h\hat{\mab Z}'(1)\subset \hat{\mab Z}'(1)$.
Then $\iota_{h*}\Lambda={\rm 
Map}_{{\rm cont.} \, I_h}(I_h^m,\Lambda)$ (see (19.2)).
Here ${\rm Map}_{\rm cont.}$ means the continuous map of topological spaces.
Hence $\us{h}{\vil}\,\iota_{h*}\Lambda={\rm 
Map}_{{\rm cont.} \, 0}(0,\Lambda)=\Lambda$.
Therefore we have (19.1).
\end{proof}
\begin{rema} 
C.\ Nakayama has pointed out that the morphism 
$$H^i
((\ol{X}\us{{\mab Z}[{\mab N}^m]}{\otimes}{\mab Z}
[({\mab N}^m)^{\frac{1}{h}}])^{\rm log}_{\rm et}, \Lambda)
{\lo} H^i
((\ol{X}'\us{{\mab Z}[{\mab N}]}{\otimes}{\mab Z}
[{\mab N}^{\frac{1}{h}}])^{\rm log}_{\rm et}, \Lambda) \leqno{(19.2.1)}$$
is not necessarily an isomorphism and he has given the following example.
We consider the case $h=1$. Let the underlying scheme $X$ be a geometric 
point ${\rm Spec}\,{\kap}_{\rm sep}$. Put ${\mab Z}'(1):=\us{l^{'}\not=p}{\prod}
{\mab Z}_{l^{'}}(1)$.
Then the category of the ${\mab Z}/l^c$-modules on 
$({\rm Spec}\,{\kap}_{\rm sep}, {\mab N}^m)^{\rm log}_{\rm et}$ 
is equivalent to the category of the 
$\hat{\mab Z}'(1)^m$-${\mab Z}/l^c$-modules. 
The equivalence is given by taking the 
log geometric point of $({\rm Spec}\,{\kap}_{\rm sep}, {\mab 
N}^m)$ and the global section is given by the $\hat{\mab 
Z}'(1)^m$-invariant part.
Note that $\pi_1(({\rm Spec}\,{\kap}_{\rm sep}, {\mab 
N}^m))=\hat{\mab 
Z}'(1)^m$.
(By this equivalence the direct image $\iota_1$ is given by the following
$$\{\,\hat{\mab Z}'(1){\textrm -}{\mab Z}/l^c{\textrm -}{\rm modules}\,\}
\owns M \lom {\rm 
Map}_{{\rm cont.} \, \hat{\mab Z}'(1)}(\hat{\mab Z}'(1)^m, M)\in 
\{\,\hat{\mab Z}'(1)^m{\textrm -}{\mab Z}/l^c{\textrm -}{\rm modules}\,\}.)$$
Therefore we have isomorphisms
$$H^i(({\rm Spec}\,{\kap}_{\rm sep},{\mab N}^m)^{\rm log}_{\rm et},\Lambda)=
H^i({\mab Z}_l(1)^m,\Lambda)$$ 
and 
$$H^i(({\rm Spec}\,{\kap}_{\rm sep},{\mab N})^{\rm log}_{\rm et},\Lambda)=
H^i({\mab Z}_l(1),\Lambda).$$
The latter cohomologies are Galois cohomologies. 
Because
${\mab Z}_l(1)$ is of cohomological dimension 1 [Se] I-25, we have
$H^m({\mab Z}_l(1)^m,\Lambda)\simeq \Lambda$ by
a spectral sequence of Galois cohomologies loc.\ cit.\ I-14 
and induction on $m$.  
Hence (19.2.1) for $h=1$ and $i=m$ is not an isomorphism if 
$\Lambda\not=0$ and $m\geq 2$.
\end{rema}

Secondly we make easy observations on  $F$-crystals. The following 2) and 3) show 
that a generalization of (7.2) 2) without the assumption ``ordinariness" 
is quite hopeless.
\parno
1): An $F$-subcrystal of an ordinary $F$-crystal $M$ over $\ol{{\mab F}}_p$ of 
level $\leq 1$ is ordinary.
Indeed, let $M=U_0{\oplus}U_1(-1)$ be the unique 
decomposition of $F$-crystals, where $U_j$ is a unit root $F$-crystal
[Kat2] (1.6.1), [DI2] (1.3.4).
Let $L$ be an $F$-subcrystal of $M$.
Then $L=L\cap U_0{\oplus}L\cap U_1(-1)$. Indeed,
let $x=x_0+x_1$ be an element of $L$, where $x_j\in U_j(-j)$.
There is a positive integer $e_j$ such that $F^{e_{j}}(x_j)=p^{je_{j}}x_j$ 
because there exists a basis of $U_j$ which is fixed by the Frobenius 
[Kat1] (2.1.1), [DI2] (1.2.2)
and because the base field is $\ol{{\mab F}}_p$.
Thus there is a positive integer $e$ such that $F^e(x_j)=p^{ej}x_j$ for $j=0, 1$.
Since $x-F^e(x)=(1-p^e)x_1$, we see that $x_1\in L$ and thus $x_0\in L$.
It is easy to see that $L$ is ordinary by the decomposition of $L$.
\parno
2): If one drops the assumption of level $1$,
a simple example shows that the $F$-subcrystal of an ordinary $F$-crystal 
is not necessarily so;
ex. [Kat2] p.\ 123: $M={\mab Z}_p(-1)\oplus {\mab Z}_p(-2)$ with basis $e_1$, $e_2$
such that $F(e_1)=pe_1$, $F(e_2)=p^2e_2$.
Let $L={\mab Z}_p(e_1+e_2)\oplus{\mab Z}_pp(p-1)e_2$ be an $F$-crystal.
Then an elementary calculation shows that the Hodge 
polygon of $L$ is one determined by Hodge numbers $(1,0,0,1)$ and the Newton
slopes are $1$ and $2$ with each multiplicity $1$.
\parno
3):  Extensions of ordinary $F$-crystals are not necessarily ordinary. 
Indeed, let $L$ be as in 2) and put $x=e_1+e_2$, $y=p(p-1)e_2$.  Let $\ol{x}$ 
be an element of the image of $x$ in 
${\rm Coker}({\mab Z}_py {\lo} L)$.
Then the sequence
$$0 \lo {\mab Z}_py \os{\subset}{\lo} L \lo {\mab Z}_p\ol{x} \lo 0$$
\parno
is exact, ${\mab Z}_py\simeq  {\mab Z}_p(-2)$ and 
${\mab Z}_p\ol{x}\simeq  {\mab Z}_p(-1)$.
\bigskip
\medskip
\parno
Thirdly we give an easy lemma on abelian varieties, which was used in 
the proof of (7.4).

\begin{lemm} Let $f \col A \lo B$ be a morphism between
abelian varieties over a field $\kap$. Let $T_o(A)$ $($resp.\ $T_o(B)\,)$ 
be the tangent space of $A$ $($resp.\ $B\,)$ at the origin.
\parno
$1)$ If $f$  induces a 
surjection from $T_o(A)$ to $T_o(B)$, then $f$ is surjective.
\parno
$2)$ If $f$ is a surjection, then the dual morphism 
$f^{\vee} \col B^{\vee} \lo A^{\vee}$ 
has a finite kernel.
\end{lemm}
\begin{proof}
1): Let $C$ be the image of $f$. 
Because the morphism $T_o(f) \col T_o(A) \lo T_o(B)$ factors through
$T_o(A) \lo T_o(C) \lo T_o(B)$, we have ${\rm dim}\,C= {\rm dim}\,B$.
Therefore $C=B$ by [Mi] (8.1).
\parno
2): Let $K$ be the connected component of the identity of ${\rm Ker}\,f$.
Then, by loc.\ cit.\ (13.1), there exists a sub-abelian variety $C'$ of 
$A$ such that the morphism $C'\us{\kap}{\times}K \lo A$ is an isogeny.
Hence the natural morphism $C' \lo B$ is an isogeny.
Let us consider the exact sequence
$$ 0\lo N \lo C' \lo B\lo 0,$$
\parno
where $N$ is a finite commutative group scheme.
By taking the dual, we have an exact sequence
$$ 0\lo  N^{\vee} \lo B^{\vee} \lo C^{' \vee}\lo 0$$
\parno
by [Mu] p.\ 143 Th.\ 1.
Hence the kernel of $B^{\vee} \lo A^{\vee}$ is contained in $N^{\vee}$ and 
it is finite.
\end{proof}

\bigskip
\medskip
\parno
Lastly we give an observation on Hodge slopes.
The following lemma is probably well-known:
\begin{lemm}
Let $i$ be an integer. Let $\kap$ be a perfect field of characteristic $p>0$
and $W$ the Witt ring of $\kap$.
Let $f \col Y^{\rm log}\lo {\rm Spec}\,\kap^{\rm log}$ be a 
proper log smooth morphism of Cartier type of fine log schemes of dimension $g$. 
Then the Hodge slopes of an $F$-crystal $H^i_{{\rm log}{\textrm -}{\rm crys}}
(Y/W)/{\rm torsion}$ are less than or equal to $i$.
\end{lemm}
\begin{proof}
Recall the twisted log de Rham-Witt complex (cf.\ [Ny2] (1.1)): 
$$W\Lam_{Y}^{\bul}(r,n) \col 0\lo W{\cal O}_Y \os{d}{\lo} \cdots \os{d}{\lo}
W\Lam_{Y}^{r-1}
\os{dV^n}\lo W\Lam_{Y}^{r} \os{d}{\lo} \cdots \os{d}{\lo} W\Lam_{Y}^{g} \lo 0.$$
Let $\tilde{F} \col W\Lam_{Y}^{\bul}(r,n) \lo W\Lam_{Y}^{\bul}(r+1,n)$ 
(resp.\ 
$\tilde{V} \col W\Lam_{Y}^{\bul}(r,n) \lo W\Lam_{Y}^{\bul}(r-1,n)$) be a 
morphism of complexes defined by 
$(\tilde{F}_i \col W\Lam_{Y}^{i} \lo  W\Lam_{Y}^{i}) ={\rm id}, \;F^n,\; p^n$ for 
$i\leq r-1$, $i=r$, $i\geq r+1$ (resp.\  
$(\tilde{V}_i \col W\Lam_{Y}^{i} \lo  W\Lam_{Y}^{i}) = p^n, \;V^n,\;{\rm id}$ for 
$i\leq r-2$, $i=r-1$, $i\geq r$).
By loc.\ cit.\ (1.5) there is a canonical quasi-isomorphism
$W\Lam_{Y}^{\bul}(r,n) /\tilde{F}W\Lam_{Y}^{\bul}(r-1,n) \lo W_n\Lam_{Y}^{\bul 
\geq r}$ and hence we have a commutative diagram below:
\def\spmapright#1{\smash{%
\mathop{\hbox to 1.3cm{\rightarrowfill}}
\limits^{#1}}}
\def\sbmapright#1{\smash{%
\mathop{\hbox to 1.3cm{\rightarrowfill}}
\limits_{#1}}}
\def\lmapdown#1{\Big\downarrow
\llap{$\vcenter{\hbox{$\scriptstyle#1\,$}}$ }}
\def\rmapdown#1{\Big\downarrow
\rlap{$\vcenter{\hbox{$\scriptstyle#1$}}$ }}
\[ \begin{array}{cccc}
  \cdots & \spmapright{} & H^i(Y,W\Lam_{Y}^{\bul}(r-1,n)) & 
  \spmapright{\tilde{F}} 
  \\
  {} & {} & \lmapdown{\tilde{V}^{r-1}}& {} \\
 \cdots & \spmapright{} & H^i_{{\rm log}{\textrm -}{\rm crys}}(Y/W) & 
  \spmapright{p^{n}} 
   \end{array} \]

\def\spmapright#1{\smash{%
\mathop{\hbox to 1.3cm{\rightarrowfill}}
\limits^{#1}}}
\def\sbmapright#1{\smash{%
\mathop{\hbox to 1.3cm{\rightarrowfill}}
\limits_{#1}}}
\def\lmapdown#1{\Big\downarrow
\llap{$\vcenter{\hbox{$\scriptstyle#1\,$}}$ }}
\def\rmapdown#1{\Big\downarrow
\rlap{$\vcenter{\hbox{$\scriptstyle#1$}}$ }}
\[ \begin{array}{ccccc}
 H^i (Y,W\Lam_{Y}^{\bul}(r,n)) & \spmapright{} & H^i(Y,W_n\Lam_{Y}^{\bul 
\geq r}) & \spmapright{} & \cdots \\
  \rmapdown{\tilde{V}^{r}}& {} & 
  \rmapdown {} & {} & {}\\
  H^i_{{\rm log}{\textrm -}{\rm crys}}(Y/W)  &
  \spmapright{} & H^i_{{\rm log}{\textrm -}{\rm crys}}(Y/W_n)  & \spmapright{} & \cdots 
   \end{array} \]
\parno
If $r > i$, then $\tilde{F} \col  H^i(Y,W\Lam_{Y}^{\bul}(r-1,n)) \lo
H^i(Y,W\Lam_{Y}^{\bul}(r,n))$ is a surjection. Therefore the image of 
$\tilde{V}^r=\tilde{V}^{r-1}\circ \tilde{V}$ in 
$H^i_{{\rm log}{\textrm -}{\rm crys}}(Y/W)$ is 
divisible by $p^{n}$.
On the other hand 
the following holds by loc.\ cit. (3.3):
$$\Phi^{-n}(p^{rn} H^i_{{\rm log}{\textrm -}{\rm crys}}(Y/W)/{\rm torsion}) 
=\tilde{V}^rH^i(Y,W\Lam_{Y}^{\bul}(r,n))/{\rm torsion}. \leqno{(19.4.1)}$$
\parno
Indeed the key point of the proof of (19.4.1) is the injectivity of 
$H^i(Y,\tau_{\leq r-1}W_n\Lam_Y^{\bul}) \lo H^i(Y,W_n\Lam_Y^{\bul})$ loc.\ cit.
Since $r>i$, we easily  have $H^i(Y,\tau_{\leq r-1}W_n\Lam_Y^{\bul}) =
H^i(Y,W_n\Lam_Y^{\bul})$ by a long exact sequence.
Hence (19.4) follows by putting $n=1$ in (19.4.1).
\end{proof}

\parno
Department of Mathematics, Tokyo Denki University,
2-2 Kanda Nishiki-cho Chiyoda-ku, Tokyo 101-8457, Japan. 
\parno
{\it E-mail address\/}: nakayuki{\char'100}chiba.dendai.ac.jp

\end{document}